\documentclass{article}

\makeatletter
\def\input@path{{styles/}}
\makeatother

\usepackage[T1]{fontenc}
\usepackage{lmodern}
\usepackage{textcomp}

\usepackage{amsmath}%
\usepackage{amssymb}%
\usepackage[table]{xcolor}%
\usepackage{mathtools}

\usepackage{todonotes}
\usepackage[in]{fullpage}%

\usepackage[amsmath,thmmarks]{ntheorem}%
\theoremseparator{.}%

\usepackage{titlesec}%
\titlelabel{\thetitle. }%
\usepackage{xcolor}%
\usepackage{mleftright}%
\usepackage{xspace}%
\usepackage{graphicx}
\usepackage{hyperref}%
\usepackage{bbm}
\usepackage{tikz}
\usepackage{pgfplots}
\usepgfplotslibrary{groupplots}
\pgfplotsset{compat=1.18}
\usetikzlibrary{arrows.meta, positioning}
\usepackage{cleveref}

\usepackage{hyperref}%
\hypersetup{%
      unicode,
      breaklinks,%
      colorlinks=true,%
      urlcolor=[rgb]{0.25,0.0,0.0},%
      linkcolor=[rgb]{0.5,0.0,0.0},%
      citecolor=[rgb]{0,0.2,0.445},%
      filecolor=[rgb]{0,0,0.4},
      anchorcolor=[rgb]={0.0,0.1,0.2}%
}
\usepackage[ocgcolorlinks]{ocgx2}

\theoremseparator{.}%

\theoremstyle{plain}%
\newtheorem{theorem}{Theorem}[section]

\newtheorem{lemma}[theorem]{Lemma}
\newtheorem{definition}[theorem]{Definition}

\newtheorem{fact}[theorem]{Fact}

\newtheorem{proposition}[theorem]{Proposition}

\newtheorem{remark}[theorem]{Remark}%
\newtheorem{example}[theorem]{Example}

\theoremstyle{plain}%
\theoremheaderfont{\sf} \theorembodyfont{\upshape}%
\newtheorem*{remark:unnumbered}[theorem]{Remark}%
\newcommand{\myqedsymbol}{\rule{2mm}{2mm}}

\makeatletter
\newtheoremstyle{nonumberproof}%
  {\item[\theorem@headerfont\hskip\labelsep ##1:]}%
  {\item[\theorem@headerfont\hskip\labelsep ##1 ##3:]}
\makeatother
\theoremheaderfont{\em}%
\theorembodyfont{\upshape}%
\theoremstyle{nonumberproof}%
\theoremseparator{}%
\theoremsymbol{\myqedsymbol}%
\newtheorem{proof}{Proof}%

\providecommand{\emphind}[1]{}%
\renewcommand{\emphind}[1]{\emph{#1}\index{#1}}

\definecolor{blue25emph}{rgb}{0, 0, 11}

\providecommand{\emphic}[2]{}
\renewcommand{\emphic}[2]{\textcolor{blue25emph}{%
      \textbf{\emph{#1}}}\index{#2}}

\providecommand{\emphi}[1]{}%
\renewcommand{\emphi}[1]{\emphic{#1}{#1}}

\definecolor{almostblack}{rgb}{0, 0, 0.3}

\providecommand{\emphw}[1]{}%
\renewcommand{\emphw}[1]{{\textcolor{almostblack}{\emph{#1}}}}%

\providecommand{\emphOnly}[1]{}%
\renewcommand{\emphOnly}[1]{\emph{\textcolor{blue25}{\textbf{#1}}}}

\newcommand{\HLink}[2]{\hyperref[#2]{#1~\ref*{#2}}}
\newcommand{\HLinkSuffix}[3]{\hyperref[#2]{#1\ref*{#2}{#3}}}

\providecommand{\deflab}[1]{}
\renewcommand{\deflab}[1]{\label{def:#1}}

\providecommand{\eqlab}[1]{}%
\renewcommand{\eqlab}[1]{\label{equation:#1}}

\definecolor{AfonsoBlue}{RGB}{30,65,123}

\definecolor{YuansiRed}{RGB}{255,36,0}

\newcommand{\CCC}{\mathcal{C}}
\newcommand{\ZZ}{\mathbb{Z}}
\newcommand{\PP}{\mathbb{P}}
\newcommand{\var}{\mathrm{Var}}
\newcommand{\1}{\mathbf{1}}
\usepackage[shortlabels]{enumitem}

\newcommand{\remove}[1]{}%

\newcommand{\ProbC}{{\mathbb{P}}}
\newcommand{\E}{{\mathbb{E}}}
\newcommand{\EEE}{{\mathcal{E}}}

\newcommand{\R}{\mathbb{R}}
\newcommand{\Z}{\mathbb{Z}}
\newcommand{\Cov}{\mathrm{Cov}}

\newcommand{\EE}[1]{\E\mleft[ #1 \mright]}

\newcommand{\ip}[1]{\langle{#1} \rangle}

\newcommand{\SSS}{\mathcal{S}}

\newcommand{\lr}[1]{\left({#1}\right)}%

\newcommand{\abs}[1]{\left\lvert#1\right\rvert}

\newcommand{\op}{\mathrm{op}}
\newcommand{\diam}{\mathrm{diam}}
\newcommand{\ran}{\mathrm{ran}}
\newcommand{\rk}{\mathrm{rk}}
\newcommand{\sech}{\mathrm{sech}}

\newlist{compactenumA}{enumerate}{5}%
\setlist[compactenumA]{topsep=0pt,itemsep=-1ex,partopsep=1ex,parsep=1ex,%
   label=(\Alph*)}%

\newlist{compactenuma}{enumerate}{5}%
\setlist[compactenuma]{topsep=0pt,itemsep=-1ex,partopsep=1ex,parsep=1ex,%
   label=(\alph*)}%

\newlist{compactenumI}{enumerate}{5}%
\setlist[compactenumI]{topsep=0pt,itemsep=-1ex,partopsep=1ex,parsep=1ex,%
   label=(\Roman*)}%

\newlist{compactenumi}{enumerate}{5}%
\setlist[compactenumi]{topsep=0pt,itemsep=-1ex,partopsep=1ex,parsep=1ex,%
   label=(\roman*)}%

\newlist{compactitem}{itemize}{5}%
\setlist[compactitem]{topsep=0pt,itemsep=-1ex,partopsep=1ex,parsep=1ex,%
   label=\ensuremath{\bullet}}%

\numberwithin{figure}{section}%
\numberwithin{table}{section}%
\numberwithin{equation}{section}%

\newcommand{\RR}{\mathbb{R}}

\newcommand{\NN}{\mathbb{N}}
\newcommand{\XXX}{\mathcal{X}}
\newcommand{\GGG}{\mathcal{G}}

\newcommand{\eps}{\varepsilon}

\usepackage[utf8]{inputenc}
\usepackage{enumitem}
\usepackage{dsfont}
\usepackage{graphicx}
\usepackage{xurl}

\title{Mixing of Symmetry-Aware Markov Chains}
\author{
  Afonso S. Bandeira\thanks{ASB: Department of Mathematics, ETH Zürich, Rämistrasse 101, 8092 Zurich, Switzerland. \texttt{bandeira@math.ethz.ch}} \and 
  Yuansi Chen \thanks{YC:  Department of Mathematics, ETH Zürich, Rämistrasse 101, 8092 Zurich, Switzerland. \texttt{yuansi.chen@stat.math.ethz.ch}} \and
  Almut Rödder
\thanks{AR: Department of Mathematics, ETH Zürich, Rämistrasse 101, 8092 Zurich, Switzerland. \texttt{almutmagdalena.roedder@ifor.math.ethz.ch}}
}

\date{}

\begin{document}

\maketitle

\begin{abstract}
We develop a framework for bounding spectral gaps of orbit-symmetrized Markov chains under compact group actions.
This is of particular interest for Markov chains with metastable behavior arising through symmetries, such as Ising models at low temperatures.

Based on the idea of measure decomposition via stochastic localization, we derive a general criterion to lower bound the spectral gap by decomposing the measure into localized measures via a noisy observable.
We combine spectral-gap bounds for the localized dynamics with a symmetric Poincaré inequality for the law of the observable to obtain a lower bound on the spectral gap of the orbit-symmetrized dynamics.
This framework can be applied to a large class of
dynamics, including heat-bath Glauber dynamics.

As applications of this framework, we focus on quadratic Gibbs measures that exhibit symmetries: Ising models, Potts models, and the $O(N)$ model.  
For rank-one perturbations of Ising models, we formulate sufficient conditions in terms of the free energy of the residual model.
This yields a short proof of the spectral gap bounds for censored dynamics in the Curie-Weiss model, including the critical scaling, and a polynomial-time sampling guarantee for a tempered posterior of $\ZZ_2$ synchronization at high temperature. Beyond~$\ZZ_2$, we obtain polynomial spectral gaps for the symmetry-aware Gibbs sampler of the mean-field $O(N)$ model outside the critical window and of the mean-field Potts model at low temperature $\beta > k$.
\end{abstract}

\section{Introduction}\label{sec:introduction}
Markov Chain Monte Carlo (MCMC) methods provide a general framework for sampling from probability distributions and approximating statistics such as expectations of observables.
A key question in the analysis of these algorithms is how quickly the Markov chain mixes, i.e. converges to its stationary distribution.
In recent years, there has been substantial progress in developing sharper techniques for proving rapid mixing, in particular for Ising models. The aim of this paper is to adapt these techniques to sampling problems with global symmetries. For some of these problems, the symmetries create bottlenecks to mixing, while sampling modulo the symmetry is expected to be efficient.

A motivating setting is posterior sampling in Bayesian statistics. In problems such as $\mathbb Z_2$-synchronization or community detection, one observes noisy data generated from an unknown latent signal and wishes to sample from the posterior distribution of that signal. However, these posterior distributions have global symmetries. For example, in $\ZZ_2$ synchronization, the configurations $x$ and $-x$ are indistinguishable. Thus, in high signal-to-noise regimes, the posterior is bimodal, with the two modes separated by a low-probability bottleneck. 

This phenomenon is not restricted to posterior distributions. We consider Gibbs measures of the form
\begin{align}\label{eq:measure:intro}
    \nu(x) \propto \exp\lr{\frac{\beta}{2}x^\top J x}
\end{align}
on a state space $\XXX$. This definition captures several different models: For Ising spins, $\XXX = \{\pm 1\}^n$, and indeed $\nu(x) = \nu(-x)$. In the $k$-Potts model with $k \geq 2$, $\XXX = \{e_1,\cdots, e_k\}^n$ and in many situations $\nu$ will be invariant to any permutation of $x$ that is applied to all spins simultaneously. Analogously, in the $O(N)$ model, $\XXX = \{\mathcal{S}^{N-1}\}^n$ and $\nu$ is invariant to any simultaneous action of the orthogonal group $O(N)$\footnote{Note that Ising spins can be equivalently represented in the Potts model with $k=2$ and in the $O(N)$ model with $N=1$}.

The sampling algorithm of interest in this paper is Glauber dynamics, also known in this context as heat-bath dynamics or the Gibbs sampler. 
At each time $t$, one coordinate is chosen uniformly at random and resampled from its conditional distribution given the remaining coordinates. For the Gibbs measures~\eqref{eq:measure:intro} considered here, this single-site conditional distribution is low dimensional and therefore easy to compute, so each update is efficient. 
The resulting dynamics is local: it changes only one spin at a time and could in principle take exponentially long to move between well-separated modes.

From a statistical perspective, however, the two modes are equivalent. What matters instead is mixing modulo the global symmetry.
The same issue appears in classical spin systems.
In the low-temperature Curie-Weiss model, ordinary Glauber dynamics is slow because it must cross the bottleneck between the two phases that are related through a global spin flip. Levin, Luczak, and Peres~\cite{levin2010glauber} proved rapid mixing for the censored dynamics, restricted to nonnegative magnetization. 

Going beyond censored dynamics, there are several equivalent ways to formalize mixing modulo symmetry. One may run the Markov chain on the quotient space, or add a random group action after each step, or simply measure total variation distance only after identifying points in the same orbit. We introduce the latter as the formal definition of quotient mixing (\Cref{def:quotientmixing}) and show that all notions agree for symmetric Markov chains, after orbit-averaging (\Cref{prop:symmetricMC}).
For finite state spaces, this chain corresponds to the orbital Markov chains introduced by Niepert~\cite{niepert12}.
We will show fast quotient mixing by bounding the spectral gap of the orbit-symmetrized chain. This corresponds to proving a restricted spectral gap over a function class that is invariant under the respective group action (\Cref{lem:specgap}). We call these functions $\GGG$-symmetric.
To do this, we decompose, following the framework of Chen and Eldan~\cite{chen2022localizationschemesframeworkproving}, the spectral gap for symmetric test functions into two parts: A spectral gap on a localized measure, and approximate conservation of variance between the original and the localized measure (the latter specialized to symmetric functions), see~\eqref{eq:chainofinequalities}. 

For Glauber dynamics on symmetric Gibbs measures $\nu$ with quadratic interactions, the localized measures considered correspond to posteriors after observing a perturbed sample
\begin{align}
    Y= \Sigma  X + \Sigma^{1/2}G,
\end{align}
with  $X \sim \nu$ and $G \sim \mathcal{N}(0,I)$.
The matrix $\Sigma \in \R^{n \times n}$ is chosen so that the law of $X \mid Y=y$ enjoys (i) a sufficiently large spectral gap (for Glauber Dynamics); and (ii) an approximate conservation of variance over symmetric functions. For a rank-one spiked model, $\Sigma$ will be chosen as to remove the spike on the localized measure.
The main technical challenge will be to establish (ii), which we note is a property of the observable $Y$, and is independent of the dynamics whose mixing times we are studying.

In \Cref{lemma:symmetricPoincareimpliesspectralgap} we show that the variance decay can be bounded via a restricted Poincar\'e inequality over symmetric functions on the law of the observable. 
Such restricted Poincar\'e inequalities can be established by truncating the measure into several symmetric parts with each satisfying unrestricted Poincar\'e inequalities. We illustrate this new technique to bound Poincar\'e inequalities with examples over different groups in \Cref{lemma:PoincaresymmetricZ2,lemma:Poincaresymmetric:ON} and \Cref{prop:fastmixing:Potts}.

As applications, we establish spectral gap for sampling several quadratic Gibbs measures at low temperature: Ising spins $x \in \{\pm 1\}^n$ examples such as a tempered posterior of $\ZZ_2$-Synchronization (Theorem~\ref{thm:Z2}), the Curie-Weiss model (Theorem~\ref{thm:CW}); the mean-field Potts model for $k \geq 2$ (Theorem~\ref{thm:potts}); and the mean-field $O(N)$ model for $N \geq 1$ (Theorem~\ref{thm:MeanFieldON}).
In particular, the framework recovers the asymptotic results from~\cite{levin2010glauber, ding2009censored} for the spectral gap in the Curie-Weiss model with a non-asymptotic analysis.
We reiterate that approximate conservation of variance does not depend on the dynamics. Therefore, the spectral gap holds for several dynamics, as long as the localized measures have a spectral gap.

\subsection{Related Work}\label{sec:relatedwork}

For Glauber dynamics on quadratic Gibbs measures with Ising spins ($ \XXX = \{\pm1\}^n$) fast mixing guarantees for Glauber dynamics date back to the 1960s work of Dobrushin~\cite{dobruschin1968description}. Dobrushin's condition is tight for rank-one models, but far from the optimal threshold in the SK model. The framework of spectral independence \cite{anari2021spectral}, combined with the renormalization approach from \cite{bb19}, partially resolved this issue and proved polynomial time mixing via spectral conditions on the interaction matrix. This condition has been independently established in~\cite{eldan2022spectral} via stochastic localization.
These approaches share one mechanism: the measure is decomposed into a mixture over simpler measures, and the variance is controlled with the law of total variance. The Hubbard-Stratonovich~\cite{PhysRevLett.3.77} transform admits a decomposition into product measures, which is the decomposition underlying~\cite{bb19}. More generally, each stochastic localization process induces a family measure decompositions which has been exploited, among others, in~\cite{eldan2022spectral, chen2022localizationschemesframeworkproving, anari24trickle}.

While the previous methods guarantee polynomial-time mixing via a spectral gap, entropic independence~\cite{anarientropic} and
the stochastic localization approach~\cite{chen2022localizationschemesframeworkproving} independently recover mixing in time $O(n \log(n))$ under the same spectral condition. 
Furthermore, \cite{anari24trickle} tighten this condition via a trickle-down equation along the localization process. This establishes mixing in the SK model for $\beta < 0.295$ via approximate tensorization of entropy. This approach has been extended to other spin models, like the $O(N)$ model.
Recently, \cite{wang2026optimalmixingglauberdynamics, boban2026rank1perturbedtrickledowntheoremsmixing} improved over the spectral conditions, establishing fast mixing of Glauber dynamics for $\beta < \frac{1}{2}$ and $\beta < \frac{1}{2} + \eps$ for a small value of $\eps$ respectively, and the results cover the case of an additional external field in \eqref{eq:measure:intro} as well. Without an external field, recent results \cite{OpenAI2026SKCriticalMixing, OpenAI2026SKCutoff, OpenAI2026SKSpectralGap} prove fast mixing up to the replica-symmetric threshold $\beta =1$.

In general, one cannot expect to improve over the previously established spectral conditions: In the Curie-Weiss model at low temperature, there is a spectral phase transition at which a bottleneck appears and Glauber dynamics can be exponentially slow from a worst-case perspective.
If however symmetry is the only obstacle to fast mixing, \cite{levin2010glauber} introduced \textit{censored} dynamics, which can be understood as dynamics on the quotient space, for which \cite{ding2009censored} established a tight spectral gap estimate in the Curie-Weiss model.
A related approach is to leave the dynamics unchanged and study mixing under an initialization that balances the symmetric phases \cite{gheissari2022low, koehler2024efficiently}. 
In the problem of $\ZZ_2$ synchronization~\cite{paliy2026rapid} recently proved fast mixing of Glauber dynamics for the posterior within a phase, after an informative initialization. The latter can be guaranteed by a spectral initialization, or by sampling at higher temperature, when local stationary implies weak recovery \cite{locallystationary}.

Beyond using Glauber dynamics, recent literature finds algorithmic stochastic localization effective as an alternative sampling algorithm. Originally introduced for the SK model, algorithmic stochastic localization~\cite{el2022sampling}, was extended in~\cite{montanari2023posterior} to posterior sampling in high signal-to-noise ratio $\ZZ_2$-synchronisation with convergence in Wasserstein distance. 
More recently, a TAP-based algorithm with a Metropolis correction step was introduced in~\cite{li2026efficient} with convergence in total variation distance, without constraints on the signal-to-noise ratio.

\subsection*{Organization of the Paper}
\Cref{sec:quotient} introduces symmetric Markov chains and Quotient Mixing. \Cref{sec:observables} develops the framework to bound a spectral gap using a localized measure, defined through an observable and shows that this can be lower bounded based on a symmetric Poincar\'e inequality for the law of the observable. \Cref{sec:mainresults} states the main results and the required Poincar\'e inequalities are proven in \Cref{sec:symmetricPoincare}, based on low-dimensional Poincar\'e inequalities beyond log-concavity, which are proven in \Cref{sec:poincarelowd}.
Deferred proofs are collected in the appendix.

\section{Quotient Mixing and Symmetric Markov Chains}\label{sec:quotient}
We consider Markov chains defined on a finite state space $\XXX$ and study their convergence modulo symmetries of the state space.
A brief review of Markov chains is given in~\Cref{sec:markovchains}, while extensions to general state spaces are discussed in~\Cref{sec:MCcontinuous}.

There are several examples of interest where the state space has inherent symmetries. These can often be neatly described by group actions on the state space. Let $\mathcal{G}$ be a compact group acting on the state space $\XXX$ of our Markov chain. For each $g\in\GGG$, we write $\rho_g:\XXX\to\XXX$ for the action of $g$ on $\XXX$. Note that $\rho_{g_2g_1}=\rho_{g_2}\rho_{g_1}$.

Let $P$ be the transition matrix (or kernel) of a Markov chain on $\XXX$ with a unique stationary measure $\pi$.

We are interested in situations where the stationary measure $\pi$ is invariant with respect to the group action. We say that $\pi$ is $\GGG$-symmetric if for all $g\in\GGG$ and any (measurable) subset $A\subset \XXX$, we have 
\begin{equation}
    \pi(A)=\pi(\rho_g(A)).
\end{equation}

The goal of this section is to describe a notion of mixing that corresponds to ``mixing up to the symmetry described by the group action''. One natural way to do this is to define a symmetry-aware notion of total variation. We say that a set $A \subseteq \XXX$ is $\GGG$-symmetric if for all $g \in \GGG$ we have 
\begin{equation}
    \rho_g(A)=A.
\end{equation}
The $\GGG$-symmetric total variation distance is defined by \footnote{Two small notes: (i) for infinite $\XXX$, the $\sup$ is taken only over measurable sets, (ii) being $\GGG$-symmetric (and $\mathrm{TV}_{\GGG}$) depends not only on the group but also on the action, but since throughout the action is fixed we opted for this slight abuse of notation.}
\begin{align}\label{eq:totalvariataionsymmetric}
    \|\mu - \pi\|_{\mathrm{TV}_{\GGG}} \coloneqq   \sup_{A \subseteq \XXX,\, A \text{ is }\GGG-\text{symmetric}}|\mu(A)-\pi(A)|.
\end{align}

It is useful to consider an auxiliary Markov chain on $\XXX$, whose transition matrix (kernel) we will denote by $P_{\GGG}$, defined by averaging in the orbits induced by the group action $\rho$. More precisely, given a current state $x \in \XXX$, the chain transitions to $\rho_g(x)$, where $g \in \GGG$ is drawn uniformly at random according to the Haar measure on $\GGG$.

Note that $\pi$ being $\GGG$-symmetric is equivalent to $\pi P_\GGG = \pi$ and $A\subseteq \XXX$ being $\GGG$-symmetric is equivalent to $\mathbbm{1}_A P_\GGG = \mathbbm{1}_A$.\footnote{In this context we usually think of $\mathbbm{1}_A$ not as a measure (viewed as a row vector) but as a test function on measures (viewed as a column vector) where $\pi\mathbbm{1}_A=\PP_\pi(A)$, in which case we would instead write $ P_\GGG\mathbbm{1}_A = \mathbbm{1}_A$, which is equivalent.}

\begin{proposition}
    If $\pi$ is $\GGG$-symmetric then
    \begin{equation}
        \|\mu - \pi\|_{\mathrm{TV}_{\GGG}} = \|\mu P_\GGG - \pi\|_{\mathrm{TV}}.
    \end{equation}
\end{proposition}

\begin{proof}
Since $\pi = \pi P_\GGG$,
    \begin{align*}
        \|\mu P_\GGG - \pi\|_{\mathrm{TV}} = \|\mu P_\GGG - \pi P_\GGG\|_{\mathrm{TV}} =  \sup_{B \subseteq \XXX}\abs{\mu P_\GGG(B)-\pi P_\GGG(B)} = \sup_{A \subseteq \XXX: A \text{ is }\GGG-\text{symmetric}}\abs{\mu(A)-\pi(A)} .
    \end{align*}
\end{proof}

\begin{definition}[Quotient mixing time]\label{def:quotientmixing}
    Let $\mu_0$ be the starting distribution of the Markov chain associated with the transition matrix (or kernel) $P$. Then, the quotient mixing time for a starting distribution $\mu_0$ is defined as
    \begin{align}
        t_\GGG^\ast(P,\mu_0,\eps) =  \min\{t \geq 1 : \|\mu_0 P^t - \pi\|_{\mathrm{TV}_{\GGG}}  \leq \varepsilon \}
    \end{align}
    and the worst case mixing time is defined as 
    \begin{align}
        t_\GGG^\ast(P, \varepsilon) = \max_{x \in \mathcal{X}} t_\GGG^\ast(P,\delta_{x}, \varepsilon) ,
    \end{align}
\end{definition}

\subsection{Quotient Mixing and Mixing of $\GGG$-Symmetric Markov Chains}\label{sec:quotientmixingsymmetric}

Many Markov chains with symmetric stationary measure have themselves some form of symmetry.

\begin{definition}[Symmetric Markov chains]
Let $P$ be the transition matrix (kernel) of a Markov chain.  
We define the following: $P$ is $\GGG$-symmetric if
    \begin{align}
       PP_\GGG = P_\GGG P, 
    \end{align}
\end{definition}

In addition, since $P_{\GGG}$ is a projection ($P_{\GGG}^2=P_{\GGG}$), for $\GGG$-symmetric $P$, we have $P_{\GGG}P=PP_{\GGG}=P_{\GGG}PP_{\GGG}$. We refer to $P_{\GGG}PP_{\GGG}$ as the orbit-symmetrized transition kernel which is $\GGG$-symmetric by construction.

\begin{remark}
     If $\pi$ is the unique stationary distribution for $P$ and $P$ is $\GGG$-symmetric, then $\pi = \pi P_\GGG$, i.e. $\pi$ is $\GGG$-symmetric. Moreover, $\pi$ is stationary for the orbit-symmetrized Markov chain $P_\GGG P P_\GGG$. If $\pi$ is reversible with respect to $P$, then $\pi$ is reversible with respect to the orbit-symmetrized Markov chain $P_\GGG P P_\GGG$.
\end{remark}

\begin{proposition}\label{prop:symmetricMC}
Let $t \geq 1$ be a positive integer and $P$ $\GGG$-symmetric. Then,
    \begin{enumerate}
        \item $P^tP_\GGG = \left(P_\GGG P P_\GGG\right)^t$
        
        \item $t_\GGG^\ast(P,\eps) = t^\ast(P_\GGG P P_\GGG,\eps)$

        \item $P_\GGG P P_\GGG$ defines a Markov chain on $\XXX/\GGG$ by identifying elements in $\XXX$ with their orbits.

        \item $t_\GGG^\ast(P,\eps)$ corresponds to the worst-case mixing time of $P$ starting from a balanced $\mu_0$, i.e. $\mu_0 P_\GGG = \mu_0$.
        
    \end{enumerate}
\end{proposition}

\begin{proof}
    The first statement follows from the fact that $P_\GGG P P_\GGG^2 = P P_\GGG$. The second statement follows directly from this and the fact that $\pi$ is stationary for $P$ and $P_\GGG P P_\GGG$ as $t_\GGG^\ast(P, \mu_0,\eps )=t^\ast(P_\GGG P P_\GGG, \mu_0, \eps)$ for every distribution $\mu_0$ on $\XXX$ and $\eps >0$. The fourth statement follows since $\mu_0 P_\GGG$ is balanced.
    The third statement holds true as $P_\GGG P P_\GGG (x,y)$ only depends on the orbits of $x$ and $y$.
\end{proof}

Note that for $P$ not $\GGG$-symmetric, Proposition~\ref{prop:symmetricMC} needs not hold.
The spectral gap of $P_\GGG P P_\GGG$ corresponds to a functional inequality restricted to subspaces of certain symmetric functions. Define the Dirichlet form of a kernel $P$ and a function $\psi : \XXX \to \R$ as 
\begin{align*}
    \mathcal{E}_P(\psi)\coloneqq \sum_{x,y \in \XXX} \pi(x) \psi(x)(I-P)_{x,y}\psi(y).
\end{align*}

\begin{lemma}\label{lem:specgap}
Let $P$ be positive semi-definite and $\GGG$-symmetric with unique and reversible stationary distribution $\pi$. The spectral gap of the orbit-symmetrized Markov chain $P_\GGG P P_\GGG = PP_\GGG$ is
\begin{align*}
    1 - \lambda_2(P_\GGG P P_\GGG) = \inf_{\psi: \XXX \to \R} \frac{\EEE_{P_\GGG P P_\GGG} (\psi)}{\mathrm{Var}_\pi(\psi)} =  \inf_{ \psi: \XXX \to \R \text{ is }\GGG\text{-symmetric}} \frac{\EEE_P( \psi)}{\mathrm{Var}_\pi(\psi)},
\end{align*}
where $\psi$ being $\GGG$-symmetric means that, $\forall_{g\in\GGG, x\in\XXX} \psi(x)=\psi\left( \rho_g x\right)$ (or equivalently $P_\GGG\psi=\psi$).
Moreover, the point spectrum of $P_\GGG P P_\GGG$ can be characterized via the point spectrum of $P$: In particular, since $P$ is $\GGG$-symmetric, the point spectrum of $P_\GGG P P_\GGG$ contains additional zeros (if $\GGG$ acts non-trivially), and all nonzero eigenvalues correspond to $\GGG$-symmetric eigenfunctions of $P$.
\end{lemma}

While the proof is given in Appendix~\ref{app:spectralgap} we note that for finite state space Markov chains this can be readily established by noting that $P_\GGG P P_\GGG\psi=0$ for any $\psi$ orthogonal to the subspace of $\GGG$-symmetric functions $\psi$.

\begin{remark}
    The Markov chain given by $P_\GGG \tilde{P} P_\GGG$ with the lazy matrix $\tilde{P}=\frac12I+\frac12P$ is a $\GGG$-symmetric lazy version of $P_\GGG P P_\GGG$ given by the following dynamics: with probability $\frac{1}{2}$, transition according to the orbit-symmetrized Markov chain $P_\GGG P P_\GGG$; otherwise choose an element $g \in \GGG$ uniformly at random and transition uniformly inside the orbit, i.e. $x \mapsto \rho_g(x)$.
    If $\pi$ is reversible and $P$ is $\GGG$-symmetric, the spectrum of $P_\GGG \tilde{P} P_\GGG$ is non-negative and if there exist non-constant symmetric functions, then $\mathrm{gap}_{P_\GGG \tilde P P_\GGG} =  \frac12 \inf_{ \psi: \XXX \to \R \text{ is }\GGG\text{-symmetric}} \frac{\EEE_P( \psi)}{\mathrm{Var}_\pi(\psi)}$. This means that bounding $\mathrm{gap}_{P_\GGG P P_\GGG}$ is enough to control the mixing time of $P_\GGG \tilde P P_\GGG$ (via \Cref{fact:poincareandmixing})
\end{remark}

A particularly interesting example is when $\GGG \cong \ZZ_2$, the state-space is given by $\mathcal{X}=\{\pm 1\}^n$ (corresponding to an Ising spin model) and the action corresponds to a global flip, effectively pairing all spin configurations $x$ and $-x$.
For symmetric distributions ($\nu(x)=\nu(-x)$ in this case) Glauber dynamics is a $\ZZ_2$-symmetric Markov chain. We note that the so called Censored Glauber dynamics in~\cite{levin2010glauber} can also be viewed as a Markov chain on $\XXX/\Z_2$, and is related to flipped Glauber dynamics via~\Cref{prop:symmetricMC}.

\section{Mixing Times via Observables and Localized Measures}\label{sec:observables}

The goal of this section is to reduce a lower bound on the spectral gap (over a function class) for certain transition kernels to two independent quantities: a spectral gap on a family of localized measures, and conservation of variance over a function class throughout this localization. By \Cref{lem:specgap}, when $P$ is $\GGG$-symmetric, the spectral gap of the orbit-symmetrized chain $P_\GGG P P_\GGG$ is the spectral gap of $P$ over $\GGG$-symmetric test functions, so this is the function class we have in mind. The results below contain the ordinary spectral gap and mixing time as a special case where $\GGG = \{e\}$ is the trivial group.
In \Cref{sec:SL} we describe the reduction for a general measure and observable. \Cref{sec:localization:gaussian} specializes to Glauber dynamics for quadratic Gibbs measures and to an observable given by a Gaussian channel.

\subsection{Localization}\label{sec:SL}
Let $\nu$ be a measure on $\XXX$ and $P=P^\nu$ be a transition kernel that is defined via its stationary measure $\nu$. We will specify the kernel later.
We aim to lower bound the spectral gap (potentially over a restricted function class) by localizing the measure with a noisy observable: Let $Y = Y(X) \in \Omega$ be an observable for $X\sim\nu$. Here, $\XXX$ and $\Omega$ may differ. Define $\nu_y(x) \coloneqq \nu(x \mid Y=y)$. By the tower property, this yields a measure decomposition
\begin{align*}
    \nu(x) = \E_{Y}\left[\nu_Y(x)\right].
\end{align*}

\begin{example}
    In Eldan's stochastic localization process~\cite{eldan2013thin}, the observable is defined via a stochastic process $Y_t = tX +B_t \in \R^n$ where $B_t$ is an $n$-dimensional Brownian motion. This process reveals more information  over time: at time $t=0$, $Y_0$ is uninformative about $X$, for $t \to \infty$, $Y_t/t$ concentrates around $X$. 
\end{example}

We relate the spectral gap of $P^\nu$ to the spectral gap of $P^{\nu_y}$, with a trade-off that is measured by approximate conservation of variance:
For every function $\psi : \XXX \to \R$, we aim to establish the following chain of inequalities
\begin{align}\label{eq:chainofinequalities}
    \EEE_{P^\nu}(\psi) \overset{(i)}{\geq} \E_Y \left[\EEE_{P^{\nu_Y}}(\psi)\right] \overset{(ii)}{\geq} (1-\lambda^\ast)\E_Y \left[\var_{\nu_Y}(\psi)\right] \overset{(iii)}{\geq} (1-\lambda^\ast) \delta \var_\nu(\psi).
\end{align}
 The first inequality holds for a class of Markov chains that can be described through Doob localization schemes and were  introduced in~\cite{chen2022localizationschemesframeworkproving}, which include all examples we study in this paper. Inequality~(\emph{ii}) can be established when the observable $Y$ is chosen such that the spectral gap of $P^{\nu_y}$ is lower bounded by $1-\lambda^\ast$ almost surely. The last inequality is a property of the law of $Y$ and does not depend on the dynamics. The main technical challenge of this work is to show under which conditions this inequality holds (for symmetric test functions).

We have several sources for potential loss: If the observable reveals too much information, step (i) might be too loose. In this case, the variance decay in step (iii) can be too large.
In step (ii), we lower bound the Dirichlet form by the spectral gap, independent of the function $\psi$, and the variance decay. Moreover, we lower bound the spectral gap uniformly over all localized measures, so this approach requires to find an observable for which the spectral gap after conditioning is almost surely lower bounded.

We note that the Doob Markov chains for which (i) holds can themselves also be defined by a localization process. This localization however needs not be related to the observation process $Y$. The transition kernel of a Doob Markov chain can be defined as follows:  consider, for $x \in \XXX$,  a random observable $R(x) \in \Omega'$; the dynamics can then be defined as follows: 
given $x$, reveal the random observable $R(x) \mid x$, then sample $x' \mid R$ from $\nu$. In other words
\begin{align}\label{eq:doobkernel}
    P_D(x,x') = \E \left[\frac{\nu(x \mid R)\nu(x' \mid R)}{\nu(x)}\right],
\end{align}
with expectation over the randomness in $R$. We reiterate that the observables $R$ and $Y$ need not be related.
If $\nu$ is $\GGG$-symmetric with respect to $x$ and $R$, i.e. $\nu(\rho_g(x) \mid \rho_g(R)) = \nu(x \mid R)$ for every $g \in \GGG$, then $P_D$ is $\GGG$-symmetric.

\begin{example}
For spin systems $x \in (\XXX_0)^n$, with $R(x) = x_{-i}$ we recover Glauber dynamics, where the randomness is in the coordinate $i$. Equivalently, $k$-step Glauber dynamics can be defined by $R(x)=x_{-S}$, where $S$ is a random subset of $k$ coordinates.    
\end{example}

For kernels of the type~\eqref{eq:doobkernel}, we can indeed guarantee the first step of~\eqref{eq:chainofinequalities} via the following result:
\begin{proposition}[\cite{chen2022localizationschemesframeworkproving}, Proposition 48]\label{prop:cheneldan}
    Let $P_D^{\nu_y}$ be the transition kernel defined through $P_{D}$ with stationary distribution $\nu_y$ and hence, transition probabilities depending on $\nu_y$. Then,
\begin{align*}
    \EEE_{P_{D}}(\psi) \geq \EE{\EEE_{P_D^{\nu_Y}}(\psi)},
\end{align*}
where the expectation is over the randomness of $\nu_Y$.    
\end{proposition}

Hence, if we assume that $P_D$ applied to $\nu_y$ has an almost surely bounded spectral gap (on $\GGG$-symmetric functions), we can lower bound the spectral gap of $P_D$ applied to $\nu$, when approximate conservation of variance over $\GGG$-symmetric functions holds:
\begin{lemma}
Let $P_D^\nu$ be a $\GGG$-symmetric kernel that is defined in~\eqref{eq:doobkernel}.
Assume there exists a $0<\lambda^\ast <1$ such that for each $y \in H$
\begin{align*}
    1-\lambda_2(P_D^{\nu_y}) \geq 1-\lambda^\ast \quad \text{ a.s.}
\end{align*}
Then, for every function $\psi: \XXX \to \R $,
\begin{align}\label{eq:specgrap_BM}
    \frac{\EEE_{P_\GGG P_{D}P_\GGG}( \psi)}{\mathrm{Var}_\nu(\psi)}\geq  \lr{1-\lambda^\ast} \frac{\EE{\var_{\nu_Y}(P_\GGG \psi)}}{\mathrm{Var}_\nu(P_\GGG \psi)}.
\end{align}
\end{lemma}
The measure decomposition exhibits a trade-off: If the measure is localized by conditioning on an informative observable $Y$, we hope for a bounded spectral gap, but the variance decay throughout localization might be large.

\begin{proof}
By \Cref{prop:cheneldan} it holds that 
\begin{align*}
     \frac{\EEE_{P_\GGG P_{D}P_\GGG}( \psi)}{\mathrm{Var}_\nu(\psi)} &\geq  \frac{\EEE_{P_D}( P_\GGG \psi)}{\mathrm{Var}_\nu(P_\GGG \psi)} \\
    &\geq \frac{\EE{\EEE_{P_{D}^{\nu_Y}}(P_\GGG \psi)}}{\mathrm{Var}_\nu(P_\GGG \psi)} \nonumber \\
    &\geq  \lr{1-\lambda^\ast}\frac{\EE{\var_{\nu_Y}(P_\GGG \psi)}}{\mathrm{Var}_\nu(P_\GGG \psi)}.
\end{align*}
\end{proof}

In order to guarantee approximate conservation of variance in \eqref{eq:specgrap_BM}, we decompose the variance of $\psi$ under $\nu$ by the localized variance: Since $\nu(x) =  \E_{Y \sim f}\left[\nu_{Y}(x)\right]$ is a mixture over the localized measures, we have
\begin{align}
    \mathrm{Var}_\nu(\psi) = \E_{Y \sim f} \left[\var_{\nu_{Y}}(\psi)\right] + \var_{Y \sim f}\lr{\E_{\nu_{Y}}[\psi(X)]}.
\end{align}

Therefore, it suffices to upper bound 
\begin{align}\label{eq:varianceratio}
  \frac{ \var_{Y \sim f}\lr{\E_{\nu_{Y}}[\psi(X)]}} {\E_{Y \sim f} \left[\var_{\nu_{Y}}(\psi)\right] }  ,
\end{align}
which is a property of the law of $Y$. In the following section we study \eqref{eq:varianceratio}, when $Y$ comes from a Gaussian channel, and $\nu$ is defined by a quadratic Gibbs measure.

\subsection{Glauber Dynamics on Quadratic Gibbs Measures}\label{sec:localization:gaussian}
In the sequel, we will restrict our attention to Glauber dynamics.
Glauber Dynamics is an MCMC algorithm that converges to its stationary distribution $\nu$ on $\XXX = \lr{\XXX_0}^n$ where at each step one coordinate $i \in [n]$ is chosen uniformly at random and the spin $x_i \in \XXX_0$ is resampled with respect to $\nu$ conditioned on the $n-1$ remaining coordinates $x_{-i}$. Precisely, the transition kernel is defined as follows:

\begin{definition}[Glauber Dynamics]
For a probability measure $\nu$ supported on $(\XXX_0)^n$, the transition kernel of Glauber Dynamics is given by
\begin{align*}
    P_{GL} (x,y) = \begin{cases}
    \frac{1}{n} \nu(y \mid x_{-i}), &\text{if } x \text{ and } y \text{ differ in only one coordinate, represented by } i
    ,\\
    \sum_{i=1}^n \frac{1}{n} \nu(x \mid x_{-i}),  &\text{if } x=y, \\
    0, &\text{otherwise.}
\end{cases}
\end{align*}
\end{definition}

\begin{remark}
    Note that $P_{GL}$ is $\GGG$-symmetric when $\nu$ is $\GGG$-symmetric and $\GGG$ acts spinwise, i.e. $x =(x_1, \dots x_n) \mapsto (\rho_g(x_1),\dots, \rho_g(x_n))$.
\end{remark}

\begin{remark}
    $P_{GL}$ corresponds to the Doob kernel with $R(x)=x_{-I}$, where $I \sim \mathcal{U}([n])$ is chosen randomly.
\end{remark}

In the sequel $\nu$ is a quadratic Gibbs measure, with $x \in \XXX$, where the state space is $\XXX \subseteq \R^{m}$, for some $m \geq n$ and
\begin{align}\label{eq:gibbs}
    \nu(x) = Z^{-1} \exp\lr{\frac{1}{2}x^\top J x},
\end{align}
where $Z$ is a normalizing constant and the matrix $J$ encodes the quadratic interaction between spins.
We assume that $J$ is $\GGG$-symmetric, i.e. $\rho_g(y)^\top J \rho_g(y) = y^\top J y$.
Moreover, the group $\GGG$ acts on $\R^m$, not only on $\XXX$, and the group is orthogonal: $x^\top \rho_g(y) = \rho_{g^{-1}}(x)^\top y$ for every $g \in \GGG$.

We use Eldan's stochastic localization~\cite{eldan2013thin} in the information-theoretic form of~\cite{el2022information}, where the localized measure is defined by conditioning on a noisy observation of a sample.
Fix a driving matrix $\Sigma\succeq0$, which is $\GGG$-symmetric, with range $H:=\operatorname{Im}\Sigma$. For $X\sim\nu$ and $G \sim \mathcal{N}(0, I_{m \times m})$ independent of $X$, set
\begin{align}\label{eq:observable}
    Y = \Sigma X+\Sigma^\frac12 G.
\end{align}
This corresponds to the class of stochastic localization schemes introduced in~\cite{eldan2013thin}, stopped at time $t=1$.
Thus $Y$ is the output of a Gaussian channel with input $\Sigma X$.
The role of the driving matrix $\Sigma$ is to guarantee a spectral gap for all $\nu_y$ on the one hand, and on the other hand to control the law of $Y$ in a way such that the variance decay in~\eqref{eq:varianceratio} is upper bounded.

We define the localized measure as the posterior given $Y$:
\begin{align*}
  \nu_Y \coloneqq \nu(\,\cdot\mid Y) .
\end{align*}
This construction is particularly interesting as the measure stays a quadratic Gibbs measure, with a (random) external field and interaction matrix $J-\Sigma$.

\begin{lemma}\label{lemma:measuredecomposition}
Let $y\in H$. The conditional law of $X$ given $Y=y$ is the tilted Gibbs measure
\begin{align}\label{eq:tilted}
    \nu_{y}(dx)\propto\exp\lr{\tfrac12x^\top(J-\Sigma)x+y^\top x}\,\mu_0(dx),
\end{align}
and the law of $Y$ has density
\begin{align}\label{eq:mixing}
    f(y)\propto\exp\lr{-\frac1{2}\,y^\top\Sigma^\dagger y
    +\log\int_\XXX\exp\lr{\tfrac12u^\top(J-\Sigma)u+y^\top u}\,\mu_0(du)}, \quad y \in H.
\end{align}
In particular,
\begin{align}\label{eq:decomposition}
    \nu=\int_H f(y)\,\nu_{y}\,dy .
\end{align}
\end{lemma}

\begin{proof}
Given $X=x$, $Y$ is Gaussian with mean $\Sigma x\in H$ and covariance $\Sigma$, and supported on $H$.
The density therefore is proportional to
\[f(y \mid x) \propto \exp\lr{-\frac1{2}(y-\Sigma x)^\top\Sigma^\dagger(y-\Sigma x)} = \exp\lr{-\frac1{2}y^\top\Sigma^\dagger y+y^\top x-\frac 12x^\top\Sigma x} \]
for $y \in H$. The second equality follows since $\Sigma^\dagger\Sigma$ is the orthogonal projection onto $H$ and $y\in H$. Bayes rule gives~\eqref{eq:tilted}, and ~\eqref{eq:mixing} comes from integrating over $x \in \XXX$. The final decomposition~\eqref{eq:decomposition} is the tower property.
\end{proof}
By construction, $f$ is $\GGG$-symmetric if the direction matrix of the observable $\Sigma$ is $\GGG$-symmetric, i.e. 
\[\rho_g(y)^\top \Sigma \rho_g(y) = y^\top \Sigma y,\] and if the group is orthogonal: $x^\top \rho_g(y) = \rho_{g^{-1}}(x)^\top y$.

The two factors in~\eqref{eq:mixing} can be interpreted as follows: The first is a Gaussian term that comes from the Brownian motion. The second is the free energy of the localized interaction $J-\Sigma$ with the external field $y$. 
The normalized free energy of the localized measure $ \nu_{y}$ is defined as
\begin{align*}
    F_n(y) \coloneqq \frac{1}{n} \log\lr{\sum_{u \in \XXX}\exp\lr{\frac{1}{2}u^\top ( J-\Sigma) u +  y^\top u}}.
\end{align*}
and we can write 
\begin{align}\label{eq:density_freeenergy}
    f(y) \propto \exp\lr{-\frac{1}{2}y^\top \Sigma^{\dagger}y + nF_n(y)}, \quad y \in H.
\end{align}

\begin{remark}
The choices of $\Sigma$ will be relevant.
If $J\succeq0$ and $\Sigma=J$, then $\nu_{y}$ is a product measure for every $y$ and~\eqref{eq:decomposition} corresponds to the renormalization approach, or Hubbard-Stratonovich transform used in~\cite{bb19}. 
If $\Sigma=vv^\top$ has rank one, then $H=\operatorname{span}(v)$ and $f$ is a one-dimensional density. This is of particular interest when $J$ is a spiked matrix and $v$ is the direction of the symmetry-breaking mode.
\end{remark}

We aim to find $\Sigma$ such that the spectral gap of Glauber dynamics, applied to any localized measure, is bounded below by $1-\lambda^\ast$. Then, we have
\begin{align}
   \frac{\EEE_{P_\GGG P_{\text{GL}}P_\GGG}( \psi)}{\mathrm{Var}_\nu(\psi)}\geq  \lr{1-\lambda^\ast} \frac{\EE{\var_{\nu_Y}(P_\GGG \psi)}}{\mathrm{Var}_\nu(P_\GGG \psi)}.
\end{align}

In particular, when \eqref{eq:varianceratio} is upper bounded by a value $C_f$ for all $\GGG$-symmetric functions, possibly depending on $n$, we have
\begin{align*}
    \frac{\EEE_{P_\GGG P_{\text{GL}}P_\GGG}( \psi)}{\mathrm{Var}_\nu(\psi)}\geq  \lr{1-\lambda^\ast} \frac{1}{1+C_f}.
\end{align*}

\begin{remark}
    If $\XXX = \{\pm 1\}^n$ , $J \succeq 0$ and $\Sigma = J$, then $\nu_y$ is a product measure, and hence $\lambda^\ast = 1-1/n$. 
\end{remark}

In fact, we will show in \Cref{lemma:symmetricPoincareimpliesspectralgap} that a Poincaré inequality (over a function class) for the law of the observable $Y= \Sigma X + \Sigma^{1/2}G$, is sufficient to upper bound \eqref{eq:varianceratio} (over a function class). 
By \Cref{lem:specgap} we consider only $\GGG$-symmetric functions, i.e.
\begin{align}
     \inf_{ \psi: \XXX \to \R \text{ is }\GGG\text{-symmetric}}\frac{\EE{\var_{\nu_Y}(\psi)}}{\mathrm{Var}_\nu(\psi)}.
\end{align}
This is where symmetry enters our analysis: for non-symmetric functions, this ratio could potentially be very small when $\nu$ has several disconnected modes. As $Y = \Sigma X + \Sigma^{1/2}G$, $Y$ might reflect the modes of $X$ in the direction of $\Sigma$. Functions that separate the modes for $\nu$ might have constant variance on $\nu$, but after localization, the variance decreases drastically, if the localized measure concentrates inside one of the modes.
But when the modes are all related through symmetry, symmetric functions do not exhibit this behaviour. 

\begin{proposition}
\label{lemma:symmetricPoincareimpliesspectralgap}
Assume that $f: H \to \R$ satisfies a Poincaré inequality over all $\GGG$-symmetric functions $F$ on $H$, which are twice differentiable, with Poincaré constant $C_f$, i.e.
    \begin{align}
        \var_{Y \sim f}\lr{F(Y)} \leq C_f \E_{Y \sim f} \left[\|\nabla_H F(Y)\|_2^2\right].
    \end{align}
      Then, if there exists $0 <\lambda^\ast <1$ such that for each $y \in H$, $ 1-\lambda_2(P_{GL}^{\nu_y}) \geq 1-\lambda^\ast$ almost surely, the spectral gap of the orbit-symmetrized Glauber dynamics is lower bounded by 
      \begin{align}\label{eq:lowerboundspectralgivenPoincare}
          \frac{1-\lambda^\ast}{1+ \sup_{y}\|\Cov_{\nu_{y}}(P_H(X))\|_\op C_f}.
      \end{align}
\end{proposition}
\begin{proof}
    Let $F(y) \coloneqq \E_{\nu_{y}}[\psi(X)]$.
    By $\GGG$ symmetry of $\Sigma$ and $J$, it holds that $\nu_{y}(x) = \nu_{\rho_g(y)}(\rho_g(x))$.
    As $\psi$ is $\GGG$-symmetric, we have
    \begin{align*}
        F(\rho_g(y)) &= \sum_{x \in \XXX} \psi(x)\nu_{\rho_g(y)}(x) 
        = \sum_{x \in \XXX} \psi(\rho_{g^{-1}}(x))\nu_{y}(\rho_{g^{-1}}(x)) \\
        &= \sum_{x \in \XXX} \psi(x)\nu_{y}(x)= F(y).
    \end{align*}
    Therefore, $F$ is $\GGG$-symmetric on $H$ and a Poincaré inequality holds by assumption. Let $P_H(X)$ be the projection of $X$ onto $H$.
    \begin{align*}
        \var_{Y \sim f}\lr{F(Y)} &\leq C_f \E_{Y \sim f} \left[\|\nabla_H F(Y)\|_2^2\right]\\
        &= C_f  \E_{Y \sim f} \left[\|\Cov_{\nu_{Y}}\lr{ P_H (X), \psi(X)}\|_2^2\right] \\
        &\leq C_f \E_{Y \sim f} \left[\var_{\nu_{Y}}(\psi(X)) \|\Cov_{\nu_{Y}}(P_H(X))\|_\op\right]\\
        &\leq C_f \sup_{y \in H}\|\Cov_{\nu_{y}}(P_H(X))\|_\op \E_{Y \sim f} \left[\var_{\nu_{Y}}(\psi(X)) \right].
    \end{align*}
    Hence, we can bound
    \begin{align*}
         \mathrm{Var}_\nu(\psi) \leq (1+C_f \sup_{y \in H}\|\Cov_{\nu_{y}}(P_H(X))\|_\op) \E_{Y \sim f} \left[\var_{\nu_{Y}}(\psi(X)) \right].
    \end{align*}
    for every $\GGG$-symmetric function $\psi$. \eqref{eq:specgrap_BM} implies that
    \begin{align*}
        1-\lambda_2(P_\GGG P_{GL} P_\GGG) \geq \lr{1-\lambda^\ast} \frac{1}{1+\sup_{y \in H}\|\Cov_{\nu_{y}}(P_H(X))\|_\op C_f}.
    \end{align*}
\end{proof}

\begin{remark}
    If $\XXX_0$ is bounded, such that for every $x_0 \in \XXX_0$, $\|x_0\|_2 \leq 1$, then $\|\Cov_{\nu_{y}}(P_H(X))\|_\op \leq n$, and we can bound
    \begin{align*}
         1-\lambda_2(P_\GGG P_{GL} P_\GGG) \geq \lr{1-\lambda^\ast} \frac{1}{1+nC_f}.
    \end{align*}
\end{remark}

If $f$ is invariant under the group action, the law of the observable can be decomposed into a mixture over symmetric components. A Poincar\'e inequality over $\GGG$-symmetric functions is then equivalent to a Poincar\'e inequality in each of these components. We show this in \Cref{lemma:PoincaresymmetricZ2}, \Cref{lemma:Poincaresymmetric:ON} and \Cref{prop:fastmixing:Potts} for $\ZZ_2$, the $O(N)$ model and the Potts model respectively.

\section{Main Results}\label{sec:mainresults}

We establish the Poincar\'e inequalities for several models with different symmetries: Ising spins with a rank one spike, for the mean-field Potts model, and for the mean-field $O(N)$ model. By \Cref{lemma:symmetricPoincareimpliesspectralgap}, this establishes a spectral gap for the orbit-symmetrized Glauber dynamics.
The first application of our condition is a lower bound on the spectral gap for the Curie-Weiss model, where
\begin{align*}
    \nu(x) \propto  \exp\lr{\frac{\beta}{2n}\lr{\1_n^\top x}^2}, \quad x \in \{\pm 1\}^n.
\end{align*}
In this model there is a phase transition around $\beta =1$: At high temperature $\beta <1$, the symmetry does not create a bottleneck and fast mixing can be established via Dobrushin's condition~\cite{dobruschin1968description}. For $\beta >1$, bottlenecks between two symmetric modes arise.
It is known that in this low-temperature regime, the only obstacle to fast mixing is the bottleneck that arises due to symmetry.~\cite{levin2010glauber} studied censored dynamics for this model, which can essentially be understood as dynamics on the quotient space. With a coupling-based approach they prove polynomial time mixing. Moreover, in~\cite{ding2009censored} cutoff and a tight spectral gap estimate are established for $\beta$ outside of the critical window $1 \pm \frac{1}{\sqrt{n}}$.

In \Cref{thm:CW} we recover the spectral gap bounds of the censored dynamics of~\cite{levin2010glauber, ding2009censored} at fixed $\beta>1$ and the critical scaling $n^{-3/2}$ at $\beta=1$. 
\begin{theorem}[Curie-Weiss Model] \label{thm:CW}
    Let $ \nu(x)\propto \exp\lr{\frac{\beta}{2n}\lr{\1_n^\top x}^2} $ for $x \in \{\pm 1\}^n$. Then, there exists a constant $C>0$ such that
    \begin{align*}
    1-\lambda_2(P_{\ZZ_2}P_{GL}P_{\ZZ_2}) \geq \frac{1}{n}\frac{1}{C \lr{1+\min\{1/\abs{\beta -1},n^{1/2}\}}},
\end{align*}
where $C$ may depend on $\beta$, but not on $n$.
\end{theorem}

Next, we treat the more general case of quadratic Gibbs measures with Ising spins and a rank-one perturbation
\begin{align}\label{eq:nubetaeps}
    \nu_{\beta,\varepsilon}(x)\propto \exp\lr{\frac{1}{2} x^\top \lr{\frac{\beta}{n}\1_n \1_n^\top + \eps W}x} , \quad x \in \{\pm 1\}^n.
\end{align}

When $\eps =0$, this is exactly the Curie-Weiss model and the results that we establish in the following imply the same spectral gap bounds as \Cref{thm:CW}. 
For $W$ being a GOE matrix, $\nu_{\beta,\varepsilon}$ corresponds to the posterior of the $\ZZ_2$-synchronisation problem at higher temperature $T=\lambda/\varepsilon$  with signal-to-noise ratio $\lambda= \beta/\varepsilon$.

The problem is given by observing the noisy matrix
\begin{align*}
    Y = \frac{\lambda}{n} vv^\top +W, \quad v \in \{\pm 1\}^n.
\end{align*}
Then, $\ZZ_2$ synchronization asks to recover $v$ from $Y$.
After gauging the planted signal to $v=\1_n$, which is statistically equivalent by rotation-invariance, the posterior becomes
\begin{align*}
     \ProbC(x \mid Y) = \nu_{\lambda^2,\lambda}(x) \propto \exp\lr{\frac{1}{2} x^\top \lr{\frac{\lambda^2}{n}\1_n \1_n^\top + \lambda W}x}.
\end{align*}
The tempered posterior with $\beta, \eps >0$ in \eqref{eq:nubetaeps} is informative about the true signal when $\beta = \lambda\varepsilon>1$ and $\lambda >1$ (cf. \cite{chen2014mixed}, \cite{antenucci2019approximate}).
The work~\cite{locallystationary} establishes local stationary for $\nu_{\lambda \eps, \eps}$ for $\eps<\frac14$ and $\lambda$ sufficiently large. This implies the existence of a regime, where Glauber dynamics will reach weak recovery after polynomially many steps with high probability.
For every $\beta>0$ and every $\varepsilon<1/4$, we can guarantee polynomial time mixing with high probability over the disorder $W$:

\begin{theorem}[Tempered Posterior Sampling for $\ZZ_2$ Synchronization]\label{thm:Z2}
    For any $0 < \eps < \frac14$, there exists a constant $C >0$ such that with probability $p_n = 1-o_n(1)$ over $W$ the spectral gap is lower bounded by
    \begin{align*}
         1-\lambda_2(P_{\ZZ_2}P_{GL}P_{\ZZ_2}) \geq \frac{1}{n}\frac{1}{C \lr{1+\min\{1/\abs{\Delta_{\eps,W,\beta}},n^{1/2}\}}},
    \end{align*}
    where $\Delta_{\eps,W,\beta} = F_n''(0)-\frac{1}{\beta}$. The constant $C$ may depend on $\eps$ and $\beta$, but is independent of $n$.
\end{theorem}

Thus, for every $\lambda>4$, there exists an $\eps \in (0,\frac14)$ such that the flipped Glauber dynamics for $\nu_{\beta, \eps}$ with $\beta = \lambda \eps >1$ mixes in polynomial time with high probability over $W$, from any initialization.

The technical core of~\cite{locallystationary} is closely related to ours: The Restricted Gaussian Dynamics~\cite{chen2022localizationschemesframeworkproving,lee2021structured} is precisely the rank-one stochastic localization of Section~\ref{sec:SL} stopped at time one.

We can use $\nu_{\lambda \eps, \eps}$ as an initialization to apply the results from~\cite{paliy2026rapid}, proving $O(n\log n)$ mixing of Glauber dynamics for the posterior within that phase at sufficiently large signal-to-noise ratio $\lambda >\lambda_0$. If $\nu_{\lambda \eps, \eps}$ satisfies this overlap condition, then a two-stage scheme, Glauber dynamics for $\nu_{\lambda\varepsilon,\varepsilon}$ followed by Glauber dynamics for the posterior, samples from the posterior modulo the global sign in polynomial time using only Glauber updates and no spectral initialization.\\
~\\
Beyond $\ZZ_2$, we apply the method to the simultaneous action of the orthogonal group $O(N)$.
The $O(N)$ model is defined for $\sigma=(\sigma_1,\dots,\sigma_n) \in \XXX = \lr{S^{N-1}}^{\otimes n}$ with $\sigma_i\in S^{N-1}\subseteq\R^N$. For $J\in\R^{n\times n}$, the quadratic Gibbs measure is given by
\begin{align*}
    \nu(d\sigma)\propto\exp\lr{\frac12(\sigma,J\sigma)} \prod_{i=1}^n \omega_N(d\sigma_i), \qquad (\sigma,J\sigma)=\sum_{i,j=1}^nJ_{ij}\sigma_i^\top\sigma_j,
\end{align*} 
where $\omega_N$ denotes the Haar measure over $S^{N-1}$.
The symmetry comes in through simultaneous rotations over all spins.
The Gibbs sampler, analogously to Glauber dynamics, resamples one spin $\sigma_i$, chosen uniformly at random, per iteration. The orbit-symmetrized version adds a simultaneous random rotation in each step.

A generalization of the Curie-Weiss model ($N=1$) is the mean-field $O(N)$ model, where $J= \frac{\beta}{n} \1_n\1_n^\top$.
One may expect polynomial mixing even without an explicit symmetry correction. 
With the results in~\cite{bb19}, one can derive fast mixing of the Gibbs Sampler at high temperature $\beta < N$. For $\beta\geq N$, \cite{becker2020spectral} established fast mixing of the Ginzburg-Landau dynamics.
We establish a spectral gap for the Gibbs sampler with symmetry correction, depending on $\Delta = \frac{1}{N}-\frac{1}{\beta}$ for the mean-field $O(N)$ model:
\begin{theorem}[Mean-field $O(N)$ Model]\label{thm:MeanFieldON}
    There exists a constant $c >0$ such that the orbit symmetrized Gibbs sampler for the mean-field $O(N)$, for fixed $N \geq 1$, exhibits a spectral gap of
    \begin{align*}
        1-\lambda_2(P_{O(N)}P_{GL}P_{O(N)}) \geq c \begin{cases}
            \frac{1}{n\lr{1+ 1/\abs{\Delta}}}, &\quad \text{ if } \abs{\Delta} \geq n^{-1/2},\\
            \frac{1}{n^{3/2}}, &\quad \text{ if }       \abs{\Delta} \leq n^{-1/2}     ,  
        \end{cases}
    \end{align*}
   where $\Delta = \frac{1}{N} - \frac{1}{\beta}$. The constant $c$ may depend on $\beta$ and $N$.
\end{theorem}

We prove \Cref{thm:MeanFieldON} in \Cref{sec:meanfieldON}.
It follows from \Cref{prop:fastmixing:ON} and a Poincar\'e inequality that is established in \Cref{sec:Muckenhoupt}.\\
~\\
A third class of models where our theory applies is the $k$-state Potts model, with $\sigma_i \in \{0,1\}^k$, that determines a labelling, such that
$\sigma_i^\top \1_k = 1$.
A quadratic Gibbs measure is determined by interactions of spins with the same labels:
\begin{align*}
    \nu_{J_0}(\sigma) \propto \exp\lr{   \frac12 \sum_{i,j=1}^n(J_0)_{ij}\mathbbm1_{\sigma_i=\sigma_j} },
\end{align*}
where $J_0 \in \R^{n\times n}$ is symmetric. By this definition, $\nu_{J_0}$ is invariant under global permutations.
The $\SSS_k$-symmetrized Glauber dynamics adds a random permutation $\pi$ of the $k$ elements, simultaneously for all spins after each step.

In the $k$-state Curie-Weiss Potts model on the complete graph, where $J_0 = \frac{\beta}{n}\1_n\1_n^\top$, the picture is dominated by the first-order phase transition that appears for $k\ge 3$. \cite{cuff2012glauber} proved that Glauber dynamics mixes in $O(n \log(n))$ steps with cutoff, below the dynamical transition threshold $\beta_s$.
For $\beta>\beta_s$, classical Glauber dynamics exhibits exponential time mixing from a worst-case initialization.
When studying the orbit-symmetrized dynamics, our goal is to determine for which $\beta > \beta_s$ this slowdown is due to symmetry only.
The renormalisation approach of~\cite{bb19,caputo2026factorizations} implies entropy factorization, which implies $O(n\log n)$ mixing, when the interaction matrix has spectral diameter below the inverse of the single-spin covariance bound. For the Curie-Weiss Potts model, this gives $\beta<2$ independently of $k$~\cite{caputo2026factorizations}, for $k \ge 3$. This leaves the whole window $[2,\beta_s(k))$ open, and no Potts analogue of the sharp spectral condition of~\cite{eldan2022spectral} is known. 

For the orbit-symmetrized dynamics we establish a spectral gap of order $1/n$ for every $\beta>k$, where exponentially small bottlenecks arise from symmetry only:

\begin{theorem}[Curie-Weiss Potts model] \label{thm:potts}
    Let $k\ge2$ and $\beta>k$. There exists a constant $c_{\beta,k}>0$ such that the $\SSS_k$-orbit-symmetrized Glauber dynamics for the Curie-Weiss $k$-state Potts model 
    \begin{align*}
         \nu_{\beta}(\sigma) \propto \exp\lr{\frac{\beta}{2n} \sum_{i,j=1}^n\mathbbm1_{\sigma_i=\sigma_j} },
    \end{align*}
    satisfies
    \begin{align*}
        1-\lambda_2(P_{\SSS_k}P_{GL}P_{\SSS_k})\ge c_{\beta,k}/n .
    \end{align*}
\end{theorem}

We prove \Cref{thm:potts} in \Cref{sec:meanfieldpotts}, based on \Cref{prop:fastmixing:Potts} and a Poincar\'e inequality that we prove in \Cref{sec:Poincaremulti}. 
For $k>2$, $\beta>k$ is far from the dynamical threshold from~\cite{cuff2012glauber}. In fact, in the metastable window in between, symmetry-correction over $\SSS_k$ alone does not help.

\section{Symmetric Poincar\'e Inequalties}\label{sec:symmetricPoincare}
We analyze the quotient mixing time of Glauber dynamics for symmetric Gibbs measures defined in \eqref{eq:gibbs} on $(\XXX_0)^n$, with quadratic interactions, defined through a symmetric matrix $J \in \R^{n \times n}$.
The aim of this section is to prove the symmetric Poincar\'e inequalities that allow us to apply \Cref{lemma:symmetricPoincareimpliesspectralgap}, which depend only on the law of the observable $f$, defined in \eqref{eq:tilted}.

We will show that a symmetric Poincar\'e inequality on a symmetric measure is equivalent to an ordinary Poincar\'e inequality on a truncated measure. Moreover, in our examples, the observable is supported on a low-dimensional space, where Poincar\'e inequalities can be derived from existing literature. We will treat Ising spins, the $O(N)$ model and the Potts model separately, in \Cref{sec:Ising:Poincare}, \Cref{sec:generalcase} and \Cref{sec:generalcaseII} respectively.

\subsection{Ising Spins}\label{sec:Ising:Poincare}
We first consider the state space $\Omega = \{\pm 1\}^n$ with symmetries induced by $\GGG = \ZZ_2$ with $\rho_g(x)= \pm x$. More general cases are considered in~\Cref{sec:generalcase} and \Cref{sec:generalcaseII}.

\Cref{lemma:symmetricPoincareimpliesspectralgap} reduces the spectral gap of the orbit-symmetrized Glauber dynamics to a Poincaré inequality for the mixing density $f$ over $\GGG$-invariant functions on $H$.
We prove a Poincaré inequality for symmetric functions $\psi(x)=\psi(-x)$ for the density $f$ of the observable $Y$ via the equivalence to an ordinary Poincaré inequality for a one-dimensional density on the half-line.

Consider a rank-one driving matrix $\Sigma \succeq 0$. For $\lambda_1 >0$ and $v_1 \in \R^n$ with $\|v_1\|=1$, let
\begin{align*}
    \Sigma \coloneqq \lambda_1 v_1 v_1^\top.
\end{align*}

In this case, the observable $Y$ is given by
\begin{align*}
    Y = \lr{ \lambda_1 v_1^\top X  + \sqrt{\lambda_1}Z} v_1 , \quad Z \sim \mathcal{N}(0,1)
\end{align*}
and $H = \operatorname{span}(v_1)$.
The law of $Y$ is fully determined by the overlap $v_1^\top Y$ with $v_1$.

If $X \sim \nu$ is bimodal, the law of $Y$ retains this bimodality. In contrast to an ordinary Poincar\'e inequality, a symmetric Poincar\'e inequality does not see the two disconnected modes, when they are related by symmetry.
To see this, we split the density into two parts, each capturing one of the modes.
Let 
\[H_{v_1}^+ \coloneqq \{y \in H: v_1^\top y >0\} . \] 
Define the truncated positive density
\begin{align}\label{eq:definitiontruncated}
    f^+(y) = 2 f(y) \mathbbm1_{y \in H_{v_1}^+}.
\end{align}
It holds that $f(y)= \frac12 f^+(y)$ if $y \in H_{v_1}^+$ and $f(y)= \frac12 f^+(-y)$ if $y \notin H_{v_1}^+$.
Therefore, we can split the bimodal density $f$ into two symmetric parts.
\begin{lemma}\label{lemma:PoincaresymmetricZ2}
    For $f^+$ defined in~\eqref{eq:definitiontruncated} it holds almost surely
    \begin{align*}
        f(y) = \frac12 f^+(y) + \frac12 f^+(-y) .
    \end{align*}
In particular, if $f^+$ satisfies a Poincaré inequality for all functions $F$ on $H \subseteq \R^n$, with constant $C_{f^+}$, then $f$ satisfies a Poincaré inequality for all $\ZZ_2$-symmetric functions $F$ with the same constant.
\end{lemma}
\begin{proof}
     Let $F$ be a symmetric function $F(y)=F(-y)$ for all $y \in H$. Then,
     \begin{align*}
           \var_{Y \sim f}\lr{F(Y)} &= \frac12 \var_{Y \sim f^+}\lr{F(Y)} +  \frac12 \var_{Y \sim f^+}\lr{F(-Y)} + \frac14 \lr{\E_{Y \sim f^+}[F(Y)]- \E_{Y \sim f^+}[F(-Y)]}^2 \\
           &=  \var_{Y \sim f^+}\lr{F(Y)}.
     \end{align*}
     and $\E_{f}\left[\|\nabla F(Y)\|^2\right] = \frac12 \E_{f^+}\left[\|\nabla F(Y)\|^2\right] + \frac12 \E_{f^+}\left[\|\nabla F(-Y)\|^2\right] = \E_{f^+}\left[\|\nabla F(Y)\|^2\right]$. 
     Hence, if $C_{f^+}$ and $C_f$ denote the Poincaré constant of $f^+$ and the symmetric Poincaré constant of $f$ respectively, it holds
     \begin{align*}
          C_{f^+} = \sup_{F: \R \to \R}\frac{ \var_{Y \sim f^+}\lr{F(Y)}}{\E_{f^+}\left[\|\nabla F(Y)\|^2\right]} =  \sup_{F: \R \to \R, F(y) =F(-y) }\frac{ \var_{Y \sim f}\lr{F(Y)}} {\E_{f}\left[\|\nabla F(Y)\|^2\right]}= C_f.
     \end{align*}
\end{proof}

In order to guarantee the constant in~\eqref{eq:lowerboundspectralgivenPoincare}, a Poincaré inequality for $f^+$ is sufficient, provided that Glauber dynamics on $\nu_{y}$ always has a bounded spectral gap, independent of $y$. 
A spectral condition, established in~\cite{eldan2022spectral} is sufficient to guarantee the latter. We conclude with the following proposition:
\begin{proposition}\label{prop:spectralnormpluspoincare}
    Assume that $\|J-\Sigma\|_\op < \frac12$ and  $f^+$ satisfies a Poincaré inequality with constant $C_{f^+}$. Then the orbit-symmetrized Markov Chain has a spectral gap lower bounded by 
    \begin{align*}
        1-\lambda_2 \geq \frac{\delta^2}{n(\delta + C_{f^+})},
    \end{align*}
    where $\delta \coloneqq1-2\|J-\Sigma\|_\op$.
\end{proposition}

\begin{proof}
    $\nu_y$ is a Gibbs measure on $\{\pm 1\}^n$ with interaction matrix $J-\Sigma$ and $\|J-\Sigma\|_\op < \frac12$. Therefore, \cite{eldan2022spectral} yields $1-\lambda^\ast \geq \frac{\delta }{n}$.
    Moreover, we can bound 
    \begin{align*}
        \|\Cov_{\nu_{y}}(P_H(X))\|_\op \leq \|\Cov_{\nu_{y}}(X)\|_\op \leq  \frac{1}{\delta}.
    \end{align*}
    Combining yields the lower bound
    \begin{align*}
        1-\lambda_2(P_{\Z_2}P_{GL}P_{\Z_2}) \geq \frac{\delta}{n} \frac{1}{1+ \delta^{-1} C_{f^+}} = \frac{\delta^2}{n(\delta + C_{f^+})}.
    \end{align*}
\end{proof}

\subsubsection{Quadratic Gibbs Measures with Rank One Spike}\label{sec:poincare:Z2spike}
In this section we prove \Cref{thm:CW} and \Cref{thm:Z2}.
The quadratic Gibbs measures of interest are spiked models of the form
\begin{align}\label{eq:definition:quadraticgibbsising}
    \nu(x)\propto \exp\lr{\frac{1}{2} x^\top \lr{\frac{\beta}{n}\1_n \1_n^\top + \eps W}x} .
\end{align}
For $\eps =0$, we recover the Curie-Weiss model. When $\eps >0$, $\nu$ corresponds to the $\ZZ_2$ synchronization posterior with signal to noise ratio $\lambda=\frac{\beta}{\eps}$ at temperature $\frac{\lambda}{\eps}$.
We consider the high-temperature regime $\eps <\frac{1}{4}$ only.

We choose the localization matrix $\Sigma = \frac{\beta}{n}\1_n \1_n^\top $ such that 
\begin{align*}
    \nu_{y}(x)\propto \exp\lr{\frac{1}{2} x^\top \eps Wx + y^\top x}.
\end{align*}
For $P_{GL}^{\nu_{y}}$ the spectral gap is lower bounded by $\Omega(\frac{1}{n})$ when $\eps \|W\|_\op <\frac12$, by~\cite{eldan2022spectral}.

\begin{figure}[ht]
  \centering
\begin{tikzpicture}[font=\small, x=0.6cm,
    plus part/.style={thick, blue!65!black},
    minus part/.style={thick, gray!60, text=gray},
  ]
  \foreach \shift/\regime/\formula in {
    0/{\Delta < 0}/{1.6*exp(-2*\x*\x)},
    6/{\Delta = 0}/{1.6*exp(-\x^4)},
    12/{\Delta > 0}/{1.6*exp(-2*(\x*\x-1)^2)}
  }{
    \begin{scope}[shift={(\shift,0)}]
      \draw[minus part,domain=0:2.2,samples=70]
        plot ({-\x},{\formula});

      \draw[->] (-2.4,0) -- (2.4,0) node[right] {$\theta$};
      \draw[->] (0,0) -- (0,2) node[above] {$\gamma$};
      \node[below] at (0,0) {$0$};
      \node[above] at (0,2.45) {$\regime$};

      \draw[plus part,domain=0:2.2,samples=70]
        plot (\x,{\formula});

      \node[plus part]  at ( 1.9,0.8) {$\gamma^+$};
      \node[minus part] at (-1.9,0.8) {$\gamma^-$};
    \end{scope}
  }
\end{tikzpicture}
  \caption{The shape of $\gamma$ and $\gamma^+$, depending on $\Delta = F_n''(0)-\frac{1}{\beta}$. For $\Delta <0$, the full density $\gamma$ is log-concave. For $\Delta>0$, $\gamma$ becomes bimodal, whereas $\gamma^+$ alone might still satisfy a Poincar\'e inequality, although it is not log-concave around $0$. At $\Delta =0$, the density is not strictly log-concave, but might still satisfy a Poincar\'e inequality.}
  \label{fig:gamma-regimes}
\end{figure}
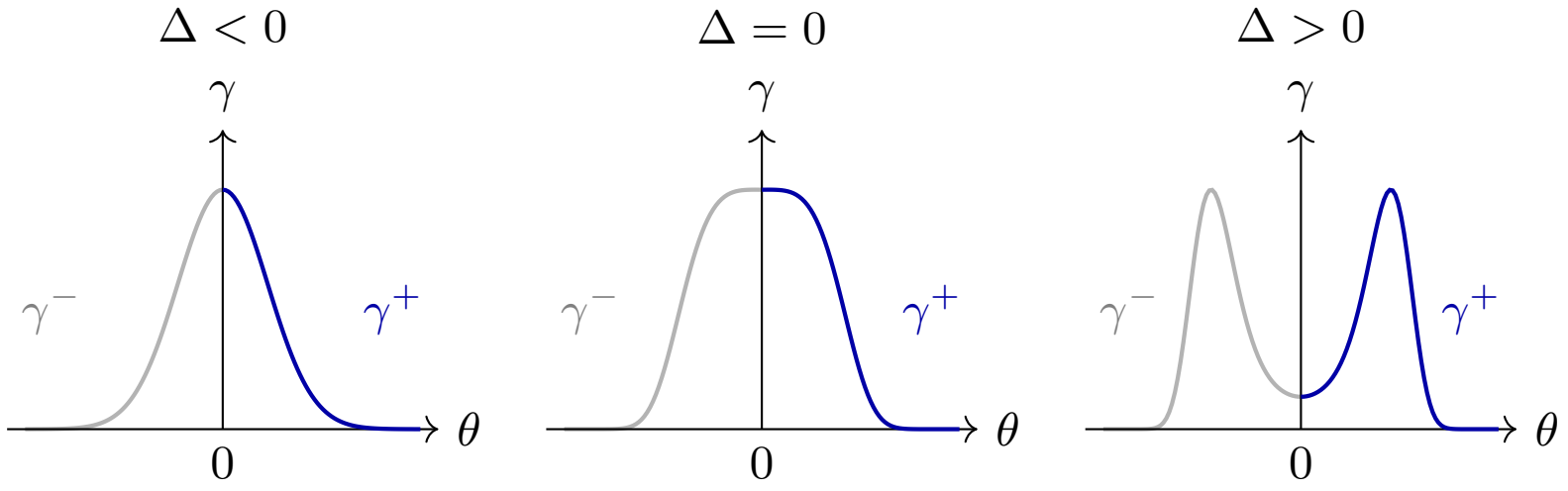

In this case, it is sufficient to derive a Poincaré inequality for $f^+$, to prove a spectral gap on the orbit-symmetrized Markov chain.
By the choice of $\Sigma$, the observable is
\begin{align*}
    Y = \theta \1_n, \qquad \theta = \frac{\beta}{n} \1_n^\top X +\sqrt{\beta}Z  , \quad X \sim \nu, Z \sim \mathcal{N}(0,\frac{1}{n}).
\end{align*} 
The density $f$ that describes the law of $Y$ collapses to a one-dimensional measure and can be decomposed into the symmetry-related components, 
\begin{align*}
    f^+(y) \propto \gamma^+(\theta) \propto \mathbbm1_{\theta>0}\exp\lr{- n\lr{\frac{1}{2\beta }\theta^2 - F_n(\theta)}},
\end{align*}
where the free energy $F_n : \R^+ \to \R$ is given by
\begin{align*}
    F_n(\theta) = \frac{1}{n} \log\lr{\sum_{u \in \{\pm 1\}^n} \exp\lr{ \frac12 u^\top \eps W u + \theta \1_n^\top u}}
\end{align*}
and depends on the random matrix $W$. The shape of the density depends on the parameter $\beta$, and in particular on $\Delta \coloneqq F_n''(0)-\frac1\beta$. The different regimes are depicted in \Cref{fig:gamma-regimes}.

If $\gamma^+$ satisfies a Poincaré inequality on $\R^+$ with constant $C_\gamma$, then $f^+$ satisfies it on $H_{\1_n}^+$ with constant $n C_\gamma$. 
In order to prove a Poincaré inequality for $\gamma^+$, we apply the Hardy-Muckenhoupt conditions from~\Cref{lemma:Hardyconditions} for 
\begin{align*}
    V(\theta) = -\theta^2/(2\beta ) + F_n(\theta).
\end{align*}

When $\|\eps W \|_\op < \frac12$, we combine with~\Cref{prop:spectralnormpluspoincare}. This gives the following:

\begin{proposition}\label{prop:goodcurvatureimpliesspectralgap}
Let $\|\eps W \|_\op <\frac12$ and $\Delta = F_n''(0)-\frac{1}{\beta}$.
     Assume that there exist constants $C>c>0$ such that
    \begin{itemize}
    \item $c \leq F_n''(0) \leq C$,
    \item $V'''=F_n'''<0$ on $\R^+$,
    \item $ F_n''(0) - C\min\{\theta^2,1\} \leq F_n''(\theta) \leq  F_n''(0) - c \min\{\theta^2,1\}$.
\end{itemize}    
Then, the spectral gap of the orbit symmetrized Markov chain is lower bounded by
\begin{align*}
    1-\lambda_2(P_{\ZZ_2}P_{GL}P_{\ZZ_2}) \geq \frac{\delta^2}{n(\delta + K_{C,c,\beta,\eps,W} \min\{1/\abs{\Delta},n^{1/2}\})},
\end{align*}
where $K_{C,c,\beta, \eps,W} $ denotes a constant depending on $\eps$, $\beta$, $\|W\|$, $c$ and $C$ and $\delta = 1-2\|\eps W\|_\op$.
\end{proposition}

\begin{proof}
    When $\|\eps W\|_\op <\frac{1}{2}$, we can apply \Cref{prop:spectralnormpluspoincare} and it remains to bound $C_{f^+}$, and the exact bound follows from \Cref{lemma:Hardyconditions}. 
\end{proof}

In the Curie-Weiss model with $\eps =0$, there is no randomness in $F_n(\theta) = \log\lr{2\cosh\lr{\theta}}$. We are ready to prove \Cref{thm:CW}.
\begin{proof}[of \Cref{thm:CW}]
    The critical temperature is $F_n''(0)=1$ and $F_n''(\theta)= 1-\tanh^2(\theta)$. $F_n''$ is decreasing on $\R^+$ as $F_n'''(\theta) = -2\tanh(\theta)\lr{1-\tanh^2(\theta)}$. Therefore, the assumptions on $F_n$ from~\Cref{prop:goodcurvatureimpliesspectralgap} hold and the Theorem follows.
\end{proof}

The Curie-Weiss Model is a special case of~\eqref{eq:definition:quadraticgibbsising}, with $\eps =0$.  For $\eps >0$, $F_n$ is the free energy functional of the SK model at temperature $1/\eps$. The free energy is random in the random matrix $W$. The limiting free energy has a closed form solution, and satisfies the assumptions.
For large $n$, concentration guarantees the assumptions required in \Cref{prop:goodcurvatureimpliesspectralgap} with high probability.

\begin{lemma}\label{lemma:globaldrop}
Let $\chi_n(\theta) =F_n''(\theta)$.
    For every $\eps < \frac14$, there exists an event $\EEE_n$ with $\PP_W(\EEE_n) \to 1$ as $n \to \infty$, on which the following holds
    \begin{align}
        \frac12 &\leq \chi_n(0) \leq 2 \label{eq:globalboundsI}, \\
        \chi_n'(\theta) &<0 \quad \forall \theta >0,\\
        c\min\{\theta^2,1\} &\leq \chi_n(0) - \chi_n(\theta) \leq C \min\{\theta^2,1\} \quad \forall \theta \in \RR. \label{eq:quadraticdrop}
    \end{align}
    for universal constants $C>c>0$.
\end{lemma}
 We prove \Cref{lemma:globaldrop} in~\Cref{sec:proofSK}.
We obtain a lower bound on the spectral gap that holds with probability tending to $1$ as $n \to \infty$ and we can prove \Cref{thm:Z2}:

 \begin{proof}[of \Cref{thm:Z2}]
     By \Cref{lemma:globaldrop}, the assumptions from \cref{prop:goodcurvatureimpliesspectralgap} hold with probability tending to $1$ as $n \to \infty$. This implies \Cref{thm:Z2}.
 \end{proof}

\subsection{The $O(N)$ Model}\label{sec:generalcase}

We study the $O(N)$-model, where $\sigma=(\sigma_1,\dots,\sigma_n) \in \Omega = \lr{S^{N-1}}^{\otimes n}$ with $\sigma_i\in S^{N-1}\subseteq\R^N$. The effective dimension is $d=nN$. Let $J\in\R^{n\times n}$. The measure of interest is
\begin{align*}
    \nu(d\sigma)\propto\exp\lr{\frac12(\sigma,J\sigma)} \prod_{i=1}^n \omega_N(d\sigma_i), \qquad (\sigma,J\sigma)=\sum_{i,j=1}^nJ_{ij}\sigma_i^\top\sigma_j,
\end{align*}
where $\omega_N$ denotes the Haar measure on $S^{N-1}$. 
The measure $\nu$ is invariant under simultaneous rotations of all spins. For $N=1$, we recover Ising spins.

Equivalently, define $x=(\sigma_1,\dots,\sigma_n)\in\R^{d}$, $\widetilde J=J\otimes I_N$. Then we may write
\begin{align*}
\nu(dx)\propto\exp\lr{\frac12x^\top\widetilde Jx}\mu(dx),
\end{align*}
where $\mu=\omega_N^{\otimes n}$.
For $g\in\GGG \coloneqq O(N)$ we define $\rho_g(x)=(I_n\otimes g)x$. Then $\nu(\rho_g(x))=\nu(x)$ for every $g\in\GGG$.

The Gibbs sampler, analogously to Glauber dynamics, resamples one spin uniformly at random at each step and the kernel is given by
\begin{align*}
   P_G(\sigma,d\tau) \coloneqq \frac1n \sum_{i=1}^n \delta_{\sigma_{-i}}(d\tau_{-i}) \nu (d\tau \mid\sigma_{-i}),
\end{align*}
With the decomposition in~\cite{bb19}, a spectral gap on $P_{G}$ follows immediately in the high-temperature regime. For the mean-field model this holds when $\beta<N$. For $\beta>N$, the measure concentrates around an orbit with respect to the orthogonal group. 

In this case, we study the orbit-symmetrized Gibbs sampler. It resamples one spin per iteration and then chooses one representative of the global orbit uniformly over the Haar measure of the orthogonal group. 

For fixed, small $N$, the computational costs of this sampling step are small: a Haar distributed element of $O(N)$ can be sampled in $O(N^3)$ time.

To localize the measure, we choose $\Sigma \in \R^{n\times n}$ with $\Sigma \succeq0$ and lift it to $\widetilde\Sigma = \Sigma \otimes I_N$. 
The observable from~\eqref{eq:observable} and the corresponding conditional measures are given by
\begin{align*}
     Y &= \widetilde{\Sigma}X +\widetilde{\Sigma}^{1/2}G, \quad X\sim \nu ,\\
     \nu_{y}(dx) & \coloneqq \nu(dx \mid Y = y).
\end{align*}
By \Cref{lemma:measuredecomposition}, we have the following decomposition:
\begin{align}
    \nu(x) &=\E_{f}\left[\nu_{Y}(x)\right],\qquad \nu_{y}(dx)\propto\exp\lr{\frac12x^\top(\widetilde J-\widetilde\Sigma)x+y^\top x} \mu(dx), \\
    f(y)&\propto\exp\lr{-\frac12y^\top\widetilde\Sigma^\dagger y+\log\lr{\int\exp\lr{\frac12x^\top(\widetilde J-\widetilde\Sigma)x+y^\top x}\mu(dx)}}, \qquad y\in H \coloneqq \ran(\widetilde\Sigma). 
\end{align}

As $\widetilde\Sigma = \Sigma \otimes I_N$ is invariant under simultaneous rotations, $f(\rho_g(y))=f(y)$ for every $g\in\GGG$. 
We assume $\rk(\Sigma)=1$ in the sequel.
Let $v$ be the leading eigenvector of $\Sigma$. Then, $v_1,\dots,v_N$ are the leading eigenvectors of $\widetilde\Sigma$, with $v_j =v \otimes e_j$, and $e_j \in \R^N$. Define  
\begin{align*}
    H^+ \coloneqq \{y \in H:  v_1^\top y \geq 0, \quad v_j^\top y =0, \quad j=2,\dots,N\}\cong H / \GGG
\end{align*}
and the map $m: H \to H^+$, $y \mapsto \lr{\sum_{j=1}^N \lr{v_j^\top y}^2}^\frac{1}{2} v_1$ and the pushforward density
\begin{align*}
    f^+(y) \coloneqq m_{\#} f (y) \quad  \iff \quad  f^+(A) = f(m^{-1}(A))\quad \forall A \subseteq H^+.
\end{align*}
For $y = rv\otimes e_1 \in H^+$, we have $f^+(y) \propto r^{N-1}f(y)$.
Let $\Gamma$ and $\Gamma^+$ denote the measures with density $f$ and $f^+$ respectively.
Then, we have the following measure decomposition: for every test function $F: H \to \R$ with $F \in L^1(\Gamma)$, we have 
\begin{align}\label{eq:symmetricdecompoistion:ON}
    \int_H F(y)f(y)dy  = \int_{H^+}\int_{\GGG}F(\rho_g(y))\,d\lambda_\GGG(g)\,f^+(y)dy = \int_{\GGG} \int_{H^+} F(\rho_g(y))\,f^+(y)dy \,d\lambda_\GGG(g),
\end{align}
where $\lambda_\GGG$ denotes the Haar measure on $O(N)$.
Equivalently, it holds that
\begin{align*}
    \Gamma= \int_\GGG (\rho_g)_{\#}\Gamma^+ \,d \lambda_\GGG(g).
\end{align*}

We aim to lower bound the spectral gap, defined in~\ref{sec:MCcontinuous} for transition kernels on continuous state spaces.
Analogously to the finite case, for every function $\psi: \Omega \to \R$ we can lower bound
\begin{align}\label{eq:spectralgapbound:ON}
    \frac{\EEE_{P_{G}^{\nu}}(\psi)}{\var_{\nu}(\psi)} \geq \frac{\E_{f}\left[\EEE_{P_{G}^{\nu_{Y}}}(\psi)\right]}{\var_{\nu}(\psi)}  
    =\E_{f}\left[\frac{\EEE_{P_{G}^{\nu_{Y}}}(\psi)}{\var_{\nu_{Y}}(\psi)} \frac{\var_{\nu_{Y}}(\psi)}{\var_{\nu}(\psi)}\right].
\end{align}
and a spectral gap for  $P_\GGG P_{G} P_\GGG$ is equivalent to a spectral gap for $P_{G}$ on $\GGG$-symmetric functions.
Therefore, if for all $\GGG$-symmetric functions $\psi$ and $y \in H $, we have \[\frac{\EEE_{P_{G}^{\nu_{y}}}(\psi)}{\var_{\nu_{y}}(\psi)} \geq 1-\lambda_\ast, \]  it is sufficient to lower bound
\begin{align}\label{eq:variancedecay:ON}
    \E_{f}\left[\frac{\var_{\nu_{Y}}(\psi)}{\var_{\nu}(\psi)}\right] = \frac{\E_{f}\left[\var_{\nu_{Y}}(\psi)\right] }{\E_{f}\left[\var_{\nu_{Y}}(\psi)\right] + \var_{f}\lr{\E_{\nu_{Y}}[\psi]}}.
\end{align}

\begin{lemma}\label{lemma:Poincaresymmetric:ON}
    A symmetric Poincaré inequality of $f$ on $H$ is equivalent to a Poincaré inequality of the truncated densities $f^+$ on $H^+$, i.e. for every non-constant $\GGG$-symmetric function $F:H \to \R$,  
    \begin{align*}
        \frac{\E_{f}\left[\|\nabla F(Y)\|^2\right]}{\var_{f}(F(Y))} = \frac{\E_{f^+}\left[\|\nabla F(Y)\|^2\right]}{\var_{f^+}(F(Y))}.
    \end{align*}
\end{lemma}

\begin{proof}
By~\eqref{eq:symmetricdecompoistion:ON}, 
\begin{align*}
    \var_{f}(F(Y)) &= \int_{\GGG} \int_{H^+} \lr{F(\rho_g(y)) - \int_{H^+}F(\rho_g(y'))f^+(y')\,d y'}^2 f^+(y) \,d y \,d \lambda_\GGG(g) \\
    &\quad +  \int_{\GGG} \lr{\int_{H^+} F(\rho_g(y))f^+(y)\,d y - \int_{\GGG}\int_{H^+}F(\rho_{g'}(y))f^+(y)\,d y \,d\lambda_\GGG(g')}^2\,d \lambda_\GGG(g) \\
    &= \int_{H^+} \lr{F(y)- \int_{H^+}F(y')f^+(y')\,d y'}^2 f^+(y)\,d y  = \var_{f^+}(F(Y))
\end{align*}
and
\begin{align*}
    \E_{f}\left[\|\nabla F(Y)\|^2\right] &= \int_\GGG \int_{H^+} \|\nabla F(\rho_g(y)) \|^2 f^+(y)\,d y \,d\lambda_\GGG(g)\\ 
    &= \int_\GGG \int_{H^+} \|\nabla F(y) \|^2 f^+(y)\,d y \,d\lambda_\GGG(g) =  \E_{f^+}\left[\|\nabla F(Y)\|^2\right] .
\end{align*}

\end{proof}

We conclude with a general Proposition for the $O(N)$ model.
\begin{proposition}\label{prop:fastmixing:ON}
    Let $J, \Sigma$ be such that $J-\Sigma \succeq 0$ with $\|J-\Sigma\|_\op < N$ and assume that $f^+$ satisfies a Poincaré inequality on $H^+$ with constant $C_{f^+}$.
    Then, the spectral gap of the orbit-symmetrized Gibbs sampler is bounded by
    \begin{align*}
       \inf_{\psi }\frac{\EEE_{P_\GGG P_G P_\GGG}(\psi)}{\var_{\nu}(\psi)} \geq \frac{1}{n\lr{{1 + \frac{N^2}{N-\|J -\Sigma\|_\op} }}\lr{1+  C_{f^+} \frac{ N^2}{N-\|J-\Sigma\|_\op}}}.
    \end{align*}
\end{proposition}

\begin{proof}
    By the above discussion, we need to prove that uniformly over $y \in H$ it holds 
    \begin{align*}
        \frac{\EEE_{P_G^{\nu_{y}}}(\psi)}{\var_{\nu_{y}}(\psi)} \geq \frac{1}{n}\frac{ 1}{1 + \frac{N^2}{N-\|J -\Sigma\|_\op} }, \quad  \|\Cov_{\nu_{y}}(X)\|_\op\leq  \frac{N^2}{N-\|J - {\Sigma}\|_\op} .
    \end{align*}
    Then, the statement follows from~\eqref{eq:spectralgapbound:ON} and \Cref{lemma:symmetricPoincareimpliesspectralgap}.
    
    If $J-\Sigma \succeq 0$ and $\|J-\Sigma\|_\op < N$, we apply another measure decomposition for every $\nu_{y}$.
    Take another stochastic localization process with $Z_t = t \lr{\widetilde J - \widetilde \Sigma} X + \lr{\widetilde J - \widetilde \Sigma}^{1/2} W_t$, where $X \sim \nu_{y}$ and $W_t$ is a $d$-dimensional Brownian motion. We can decompose $\nu_{y}(x) = \E_{\tilde Z_1}\left[\nu_{y}(x \mid Z_1)\right]$, where each realization of $\nu_{y}(\cdot \mid Z_1)$ is a product measure $\rho_{y+Z_1}$ over the spins $\sigma_1,\dots,\sigma_n$ with linear field $y+z$.
    This is equivalent to the renormalization group technique in~\cite{bb19} and we obtain
    \begin{align*}
        \nu_{y} (d x) \propto e^{\frac{1}{2}x^\top \lr{\widetilde J - \widetilde \Sigma} x + y^\top x} \propto \int_{\bar H} \exp\lr{-\frac{1}{2}z^\top \lr{\widetilde J - \widetilde \Sigma}^\dagger z +V_y(z)} \underbrace{\frac{\exp\lr{(y+z)^\top x}}{\int_{\Omega}\exp\lr{(y+z)^\top u}\mu(du)}}_{= \rho_{y+z}(x)}\,d z
    \end{align*}
    with the potential $V_y(z) = \log\lr{\int_{(S^{N-1})^{\otimes n}} e^{x^\top (y+z)}\mu(dx)}$ for $z \in \R^d$ and $\bar H = \ran(\widetilde J - \widetilde \Sigma)$.
    
    In the case $J=\Sigma$, $\nu_{y}$ corresponds to a product measure already and the decomposition is deterministic.
    
    It holds that $\nabla^2 V_y(z) \preceq \frac1N I $ and therefore, the density of the observable $Z$ defined through 
    \begin{align*}
        \gamma(z) \propto \exp\lr{-\frac{1}{2}z^\top \lr{\widetilde J - \widetilde \Sigma}^\dagger z +V_y(z)} 
    \end{align*}
    is log-concave with Poincaré constant $\lr{\frac{1}{\|\widetilde J -\widetilde \Sigma\|_\op} - \frac{1}{N} }^{-1}$ by Brascamp-Lieb. 
    Hence, we can bound
    \begin{align*}
        \|\Cov_{\nu_{y}}(X)\|_\op &\leq 1+ \frac{N \|\widetilde J - \widetilde{\Sigma}\|_\op}{N-\|\widetilde J - \widetilde{\Sigma}\|_\op} \leq \frac{N^2}{N-\|\widetilde J - \widetilde{\Sigma}\|_\op} = \frac{N^2}{N-\|J - {\Sigma}\|_\op} .
    \end{align*}
    By the same measure decomposition, we can bound the spectral gap uniformly over $y \in \bar H$,
    \begin{align*}
        \frac{\EEE_{P_G^{\nu_{y}}}(\psi)}{\var_{\nu_{y}}(\psi)} &\geq \E_{Z \sim \gamma } \left[ \frac{\EEE_{P_G^{\rho_{y+Z}}}(\psi)}{\var_{\rho_{y+Z}}(\psi)}\frac{\var_{\rho_{y+Z}}(\psi)}{\var_{\nu_{y}}(\psi)} \right] \geq \frac{1}{n} \frac{ \E_{Z \sim \gamma } \left[\var_{\rho_{y+Z}}(\psi) \right] }{\var_{\nu_{y}}(\psi)}\\
        &= \frac{1}{n} \frac{ \E_{Z \sim \gamma } \left[\var_{\rho_{y+Z}}(\psi) \right] }{\E_{Z \sim \gamma } \left[\var_{\rho_{y+Z}}(\psi) \right] + \var_{Z \sim \gamma}\lr{\E_{\rho_{Z+y}}\left[\psi\right]}}\\
        &\geq \frac{1}{n}\frac{ \E_{Z \sim \gamma } \left[\var_{\rho_{y+Z}}(\psi) \right] }{\E_{Z \sim \gamma } \left[\var_{\rho_{y+Z}}(\psi) \right] + \frac{N^2}{N-\|J -\Sigma\|_\op} \E_{Z \sim \gamma } \left[\var_{\rho_{y+Z}}(\psi) \right]} \\
        &= \frac{1}{n}\frac{ 1}{1 + \frac{N^2}{N-\|J -\Sigma\|_\op} }.
    \end{align*}
    where the last inequality follows from the Poincaré inequality for $Z \sim \gamma$ with constant at most $\frac{N^2}{N-\|J-\Sigma\|_\op}$ and $\sup_{z}\|\Cov_{\rho_{y+z}}(X)\|_\op \leq 1$.
\end{proof}

\subsubsection{Mean-Field $O(N)$ Model}\label{sec:meanfieldON}

We will illustrate the example of the mean-field $O(N)$ model where $J= \frac{\beta }{n} \1_n \1_n^\top$ and we take $\Sigma = J$ and prove \Cref{thm:MeanFieldON}.

The high-temperature regime is covered by the spectral condition of~\cite{bb19}, when $\lambda_{\max}(J)-\lambda_{\min}(J)<N$ which implies a spectral gap for the Gibbs sampler. In the mean-field case this corresponds to $\beta<N$. The phase transition and fluctuations of the mean-field $O(N)$ model are studied in~\cite{kirkpatrick2016asymptotics}. For the continuous-time Ginzburg-Landau dynamics, \cite{becker2020spectral} establish a gap of order $n^{-1}$ at fixed $\beta>N$ and of order $n^{-1/2}$ at $\beta=N$, for $N\geq2$ and zero external field.

For $N \geq 2$, the states form a connected family parametrized by $S^{N-1}$. A slowdown is associated with the global magnetization direction, rather than transitions between isolated phases, as it is the case for $N=1$.
Orbit averaging removes this, but it is not necessary for polynomial time mixing. We will show that the orbit-symmetrized sampler has a spectral-gap lower bound of order $n^{-1}$.

By \Cref{prop:fastmixing:ON}, it suffices to prove that
\begin{align*}
    f^+(y) \propto \|y\|_2^{N-1} \exp\lr{-\frac{1}{2 \beta } \|y\|_2^2 + \log\lr{\int_{(S^{N-1})^{\otimes n}} e^{y^\top x} \mu(dx)}}, \quad y \in H^+= \{ y=r \1_n \otimes e_1, r \geq 0\}\subseteq \R^d
\end{align*}
satisfies a Poincaré inequality.

In particular, since
\begin{align}\label{eq:truncatedmeasure1D}
    f^+(y) \propto \gamma^+(r) \propto  r^{N-1} \exp\lr{-\frac{1}{2 \beta }nr^2 + n \log\lr{\int_{S^{N-1}} e^{\lr{re_1^\top \sigma_1}} \omega_N(d\sigma_1)}}, \quad r\in \R^+,
\end{align}
a Poincaré constant $C_{\gamma^+}$ on $\gamma^+$ implies a Poincaré constant $nC_{\gamma^+}$ on $f^+$. As \eqref{eq:truncatedmeasure1D} defines a one-dimensional density over $\R^+$, we may apply~\Cref{lemma:PoincarewithN}. The following Lemma can be proven by verifying the assumptions from \Cref{lemma:PoincarewithN}.

\begin{lemma}\label{lemma:poincare:ON}
    There exists a constant $C'$ such that $f^+$ satisfies a Poincaré inequality with constant
    \begin{align}\label{eq:poincarecontant:ON}
        C_{f^+} \leq C' \begin{cases}
        \frac{1}{ \abs{\Delta}}, &\quad \Delta \leq -n^{-1/2}\\
        n^\frac{1}{2},&\quad -n^{-1/2} \leq \Delta \leq n^{-1/2},\\
        \frac{1}{\Delta}, &\quad \Delta > n^{-1/2}
    \end{cases}
    \end{align}
    for $N \geq 2$.
\end{lemma}

\begin{proof}
For $\gamma^+(r) \propto e^{nV(r)}$ with
\begin{align*}
V(r) &= \frac{-r^2}{2\beta} + F(r) + \frac{N-1}{n}\log(r)\\
    F(r) &=\log\lr{\int_{S^{N-1}} e^{\lr{re_1^\top \sigma_1}} \omega_N(d\sigma_1)},
\end{align*}
define $Z(r)=e^{F(r)}$ and define the tilted measure
    \begin{align*}
        \omega_{N,r}(d\sigma) = Z(r)^{-1}e^{r e_1^\top\sigma}\omega_N(d\sigma).
    \end{align*}
    Differentiating under the integral gives
    \begin{align*}
        F'(r) &= \E_{\omega_{N,r}}[e_1^\top\sigma],\\
        F''(r) &= \var_{\omega_{N,r}}(e_1^\top\sigma)>0.
    \end{align*}
    By symmetry and $|e_1^\top\sigma|\leq1$, we obtain $F'(0)=0$, $F'(r)\leq 1$ for $r >0$ and $ F''(0)=\frac1N$.
To prove that $F'''<0$ on $\R^+$, we first note that $ rZ''(r)+(N-1)Z'(r)=rZ(r)$ as
\begin{align*}
    Z'(r) = \int_{S^{N-1}} \sigma_1 e^{r\sigma_1}\omega_N(d\sigma) = \frac{r}{N-1} \int_{S^{N-1}}  e^{r\sigma_1}(1-\sigma_1^2)\omega_N(d\sigma) 
\end{align*}
by integration by parts.
Since $Z(r)=e^{F(r)}$, this becomes
\begin{align*}
    rF''(r) + rF'(r)^2+(N-1)F'(r) = r.
\end{align*}
Differentiating twice gives
\begin{align*}
    \frac{d}{dr}\lr{r^{N+1}e^{2F(r)}F'''(r)}  
    &= e^{2F(r)}r^N \lr{ rF^{(4)}(r) +\lr{N+1+2rF'(r)}F'''(r)} \\
    &=-2e^{2F(r)}r^N F''(r)\lr{2F'(r)+rF''(r)} <0.
\end{align*}
Therefore, $r^{N+1}e^{2F(r)}F'''(r)<0$ for every $r>0$ which implies $F'''(r)<0$ for $r >0$.

It remains to establish the quadratic drop of $F''$.
As 
\begin{align*}
    \E_{\omega_N}\lr{(e_1^\top\sigma)^2} =\frac1N,
        \qquad \E_{\omega_N}\lr{(e_1^\top\sigma)^4} =\frac{3}{N(N+2)}, 
\end{align*}
it holds that
\begin{align*}
    F^{(4)}(0) =  -\frac{6}{N^2(N+2)}.
\end{align*}
Since $F$ is smooth and even, Taylor expansion yields
\begin{align*}
    F''(0)-F''(r) =\frac{3}{N^2(N+2)}r^2+O_N(r^4)  \qquad\text{as }r\downarrow0.
\end{align*}
For $r\geq1$, we have
\begin{align*}
    0<F''(0)-F''(1) \leq F''(0)-F''(r) \leq F''(0)=\frac1N.
\end{align*}
Consequently, there exist constants $C>c>0$ such that
\begin{align*}
    c \min\{r^2,1\}\leq F''(0)-F''(r) \leq C \min\{r^2,1\} \qquad\forall r\geq0.
\end{align*}

By~\Cref{lemma:PoincarewithN}, we get for $\Delta = \frac{1}{N}-\frac{1}{\beta}$:
\begin{align*}
    C_{\gamma^+} \leq C' \begin{cases}
        \frac{1}{n \abs{\Delta}}, &\quad \Delta \leq -n^{-1/2}\\
        \frac{1}{n^\frac{1}{2}},&\quad -n^{-1/2} \leq \Delta \leq n^{-1/2},\\
        \frac{1}{n \Delta}, &\quad \Delta > n^{-1/2} .
    \end{cases}
\end{align*}
The result follows from bounding $C_{f^+} \leq n C_{\gamma^+}$.
\end{proof}

We are ready to prove \Cref{thm:MeanFieldON}.

\begin{proof}[of \Cref{thm:MeanFieldON}]
For $N=1$, the statement follows from \Cref{thm:CW}. For $N \geq 2$, \Cref{lemma:poincare:ON} implies a Poincar\'e constant of $f^+$ on $H^+$ bounded by \eqref{eq:poincarecontant:ON}. Therefore, \Cref{prop:fastmixing:ON} yields the desired lower bound on the spectral gap.
\end{proof}

\subsection{The Potts Model}\label{sec:generalcaseII}
In this section, we study the $k$-state Potts models, which are Gibbs measures on assignments of one of $k$ labels to each spin, with pairwise interactions depending on whether the labels agree. These configurations may be interpreted as community membership vectors, with each label specifying the community of the corresponding spin.
Consider $\sigma_i \in \{0,1\}^k$ such that
$\sigma_i^\top \1_k = 1$.
A quadratic Gibbs measure is given by
\begin{align*}
    \nu_{J_0}(\sigma) \propto \exp\lr{   \frac12 \sum_{i,j=1}^n(J_0)_{ij}\mathbbm1_{\sigma_i=\sigma_j} },
\end{align*}
where $J_0 \in \R^{n\times n}$ is symmetric.

The symmetry of $\nu$ here is with respect to simultaneous permutations over all $\sigma_i$, as the probability only sees whether two spins are in the same community, but not which community they belong to.

We can write $\sigma_i=e_{k_i}$, where $k_i$ denotes the index of
$(\sigma_i)_{k_i}=1$. Define the lifting
\begin{align*}
    x \coloneqq \sum_{i=1}^n e_i^{(n)}\otimes e_{k_i}^{(k)} \in \Omega \coloneqq
    \{e_1,\dots,e_k\}^n \subset \R^{nk},
    \qquad J \coloneqq J_0\otimes I_k.
\end{align*}
Equivalently to the definition above, we can write
\begin{align*}
    \nu_{J_0}(x) \propto \exp\lr{\frac12 x^\top Jx}.
\end{align*}

\begin{lemma}\label{lemma:decompose:Potts}
Let $\Sigma = \Sigma_0 \otimes I_k \succeq 0$ and assume that $\Sigma_0 = vv^\top$ is a rank-one matrix. The measure can be decomposed into
    \begin{align*}
        \nu (x) = \E_{\bar f} \left[\nu_{\bar Y}(x)\right]
    \end{align*}
    with the tilted measures $\nu_{ \bar y}(x) = \mathcal{T}_{\bar y} \nu_{J_0 - \Sigma_0}(x) \coloneqq \frac{1}{Z} e^{\bar y^\top x}\nu_{J_0 - \Sigma_0}(x)$. There exists a $nk \times n(k-1)$-dimensional matrix $Q$ such that the density $\bar f$ is supported on $H= Q \operatorname{ran}(Q^\top \Sigma Q)$ and
    \begin{align*}
    \bar f(\bar y) \propto
    \exp\lr{  -\frac12 \bar y^\top\lr{\Sigma}^{\dagger}\bar y     + \log\lr{ \sum_{x\in\Omega} \exp\lr{  \frac12 x^\top(J-\Sigma)x+\bar y^\top x}}}
    \end{align*}
    and it satisfies a symmetric decomposition
    \begin{align*}
        \bar f (\bar y) = \frac{1}{k!} \sum_{\pi \in \SSS_k} \bar f^+(R_\pi (\bar y)).
    \end{align*}
\end{lemma}

\begin{proof}
As we require $\sigma_i^\top\1_k=1$ for each $i\in[n]$, it is
sufficient to consider a $(k-1)n$-dimensional observation. Choose
$U\in\R^{k\times(k-1)}$ such that
\begin{align*}
    U^\top U=I_{k-1}, \qquad U^\top\1_k=0,
    \qquad UU^\top=I_k-\frac1k\1_k\1_k^\top,
\end{align*}
and define
\begin{align*}
    Q\coloneqq I_n\otimes U, \quad  z=Q^\top x,
    \quad a\coloneqq \1_n\otimes\frac{\1_k}{k}.
\end{align*}
Then, with $J^Q \coloneqq Q^\top JQ$ we have
\begin{align*}
    x=a+Qz, \qquad J^Q=J_0\otimes I_{k-1}, \qquad x^\top Jx=z^\top J^Qz+\frac1k\1_n^\top J_0\1_n.
\end{align*}
Consequently,
\begin{align*}
    \nu(x)=\mu(z) \propto \exp\lr{\frac12 z^\top J^Qz},
    \qquad z\in\Omega_Q\coloneqq Q^\top\Omega,
\end{align*}
and it suffices to study the $n(k-1)$-dimensional measure $\mu$ with interaction matrix $J^Q$.

The observable from~\eqref{eq:observable} is 
\begin{align*}
    Y=\Sigma^Q Z+\lr{\Sigma^Q}^{1/2}G,
    \qquad  Z\sim\mu,
    \qquad \Sigma^Q\coloneqq Q^\top\Sigma Q,
\end{align*}
where $\Sigma \succeq 0$ and hence, $\Sigma^Q \succeq 0$.
The mixing measure has density
\begin{align*}
    f(y)\propto \exp\lr{-\frac12 y^\top\lr{\Sigma^Q}^{\dagger}y  + \log\lr{\sum_{z\in\Omega_Q}\exp\lr{\frac12 z^\top\lr{J^Q-\Sigma^Q}z+y^\top z}}},
    \qquad y\in\ran\lr{\Sigma^Q}.
\end{align*}

For $\pi \in \SSS_k$, let $P_\pi$ denote its permutation matrix and define $R_\pi\coloneqq I_n\otimes P_\pi$.
Assume that
\begin{align*}
    R_\pi^\top\Sigma R_\pi=\Sigma \qquad\forall\pi\in\SSS_k.
\end{align*}

Under this assumption, $Q^\top\Sigma a=0$, and hence
\begin{align*}
    f(y)\propto \exp\lr{-\frac12 y^\top\lr{\Sigma^Q}^{\dagger}y +\log\lr{\sum_{x\in\Omega}\exp\lr{\frac12 x^\top(J-\Sigma)x+(Qy)^\top x}}}.
\end{align*}
The partition sum factorizes when $J=\Sigma$.
Lift the field back onto $\R^{nk}$ by
\begin{align*}
    \bar y=Qy,
    \qquad H\coloneqq Q\, \ran\lr{\Sigma^Q}.
\end{align*}
and define its density by $\bar f$ which satisfies
\begin{align*}
    \bar f(Qy)=f(y).
\end{align*}
Moreover, it is invariant under simultaneous permutations:
\begin{align*}
    \bar f(R_\pi\bar y)=\bar f(\bar y) \qquad\forall\pi\in\SSS_k.
\end{align*}

Let $H^+ = H / \SSS_k$ be defined as
\begin{align}
    H^+ \coloneqq \left\{\bar y\in H:v_1^\top\bar y \geq \dots \geq v_k^\top\bar y\right\},
\end{align}
where $v_l = v \otimes e_l$ are the $k$ leading eigenvectors of $\Sigma$. Then, $\bar f$ is a mixture over the densities
\begin{align}\label{eq:definitiontruncPotts}
    \bar f^+(\bar y) \coloneqq k!  \bar f(\bar y)  \mathbbm1_{\bar y \in H^+}.
\end{align}    
This is because for every $\pi \in \SSS_k$ we have $\bar f(\bar y) =  \bar f(R_\pi\bar y)= \frac 1{k!}\sum_{\pi \in \SSS_k}\bar f^+(R_\pi (\bar y))$.
\end{proof}

\begin{proposition}\label{prop:fastmixing:Potts}
Let $ \bar f^+$ be the density defined in~\eqref{eq:definitiontruncPotts}. Assume that it satisfies the Poincaré inequality 
\begin{align}\label{eq:poincare:potts}
    \var_{\bar f^+}(F(\bar Y)) \leq C_{\bar f^+} \E_{\bar f^+}[\|\nabla_H F(\bar Y)\|_2^2].
\end{align}
Moreover, assume that $\operatorname{diam}(J-\Sigma) < 1$.
Then, the spectral gap of the orbit-symmetrized Glauber dynamics is lower bounded by
\begin{align*}
    1-\lambda_2(P_{\SSS_k}P_{GL}P_{\SSS_k}) \geq  \frac1n \frac{\lr{ 1 -\diam(J-\Sigma)} ^2}{1-\diam(J-\Sigma) + C_{\bar f^+}}.
\end{align*}
\end{proposition}

\begin{proof}
    Let $\psi: \R^{nk} \supseteq \Omega \to \R$ be a test function.
    Define $F(\bar y) \coloneqq \E_{\nu_{\bar y}}[\psi(X)]$.
    We consider $\GGG = \SSS_k$.
    By symmetry, it holds for every $\pi \in \SSS_k$ that the simultaneous permutation $R_\pi$ satisfy
    \begin{align*}
        \nu_{\bar y}(x) = \nu_{R_\pi( \bar y)}(R_\pi(x)) .
    \end{align*}
    
    As $\psi$ is $\SSS_k$-symmetric, we have
    \begin{align*}
        F(R_\pi(\bar y)) &= \sum_{x \in \Omega}  \psi(x) \nu_{R_\pi ( \bar y)}(x)
        = \sum_{x \in \Omega} \psi(R_{\pi^{-1}}(x)) \nu_{\bar y}(R_{\pi^{-1}}(x)) \\
        &= \sum_{x \in \Omega}  \psi(x) \nu_{\bar y}(x) = F(\bar y).
    \end{align*}
    Therefore, $F$ is $\SSS_k$-symmetric on $H$ and a Poincaré inequality holds via the Poincaré inequality on $\bar f^+$. This yields
    \begin{align*}
        \var_{ \bar f}\lr{F(\bar Y)} &= \frac{1}{k!}\sum_{\pi \in \SSS_k} \var_{ \bar f^+}\lr{F(R_\pi(\bar Y))}+ \frac{1}{k!}\sum_{\pi \in \SSS_k} \lr{ \E_{ \bar f^+}\lr{F(R_\pi(\bar Y))}- \frac{1}{k!}\sum_{\pi' \in \SSS_k}\E_{ \bar f^+}\lr{F(R_{\pi'}(\bar Y))}}^2\\
        &=  \var_{ \bar f^+}\lr{F(\bar Y)}\\
        &\leq C_{\bar f^+} \E_{\bar f^+} \left[\|\nabla _H F(\bar Y)\|_2^2\right]\\
        &= C_{\bar f^+}   \E_{\bar f^+} \left[\|\Cov_{\nu_{ \bar Y}}\lr{P_H(X), \psi(X)}\|_2^2\right] \\
        &\leq C_{\bar f^+}  \E_{\bar f^+} \left[\var_{\nu_{\bar Y}}(\psi(X)) \|\Cov_{\nu_{\bar Y}}(P_H(X))\|_\op\right]\\
        &\leq C_{\bar f^+}  \sup_{\bar y} \|\Cov_{\nu_{\bar y}}(P_H(X))\|_\op \E_{\bar f^+} \left[\var_{\nu_{\bar Y}}(\psi(X)) \right].
    \end{align*}
    In particular, 
    \begin{align*}
         \mathrm{Var}_\nu(\psi) \leq \lr{1+C_{\bar f^+} \sup_{\bar y} \|\Cov_{\nu_{\bar y}}(P_H(X))\|_\op} \E_{\bar f^+} \left[\var_{\nu_{Y}}(\psi(X)) \right]
    \end{align*}
    for every $\SSS_k$-symmetric function $\psi$. 
    As $\operatorname{diam}(J-\Sigma) <1$, we have 
    \begin{align*}
        \sup_{\bar y} \|\Cov_{\nu_{\bar y}}(P_H(X))\|_\op \leq \sup_{\bar y} \|\Cov_{\nu_{\bar y}}(X)\|_\op \leq \frac{1}{1-\diam(J-\Sigma)}.
    \end{align*}
    Moreover, assume $J-\Sigma\ \succeq 0$ and $\|J-\Sigma\|_\op <1$ without loss of generality as $\diam(J - \Sigma)<1$. This implies a lower bound on the spectral gap of $P_{GL}^{\nu_y}$:
    We have for every $y \in \R^{nk}$ that
    \begin{align*}
        \nu_y(x) \propto \int_{\bar H} \exp\lr{-\frac{1}{2}z^\top \lr{J -  \Sigma}^\dagger z +V_y(z)} \underbrace{\frac{\exp\lr{(y+z)^\top x}}{\sum_{u \in \Omega }\exp\lr{(y+z)^\top u}}}_{= \rho_{y+z}(x)}\,d z,
    \end{align*}
    with $V_y(z) = \log\lr{\sum_{u \in \Omega }\exp\lr{(y+z)^\top u}} $. The density $\gamma(z) \propto \exp\lr{-\frac{1}{2}z^\top \lr{J -  \Sigma}^\dagger z +V_y(z)}$ is log-concave with parameter $1/\|J-\Sigma\|-1$. Therefore,
    \begin{align*}
        \frac{\EEE_{P_{GL}^{\nu_{y}}}(\psi)}{\var_{\nu_{y}}(\psi)} &\geq \E_{Z \sim \gamma } \left[ \frac{\EEE_{P_{GL}^{\rho_{y+Z}}}(\psi)}{\var_{\rho_{y+Z}}(\psi)}\frac{\var_{\rho_{y+Z}}(\psi)}{\var_{\nu_{y}}(\psi)} \right] \geq \frac{1}{n} \frac{ \E_{Z \sim \gamma } \left[\var_{\rho_{y+Z}}(\psi) \right] }{\var_{\nu_{y}}(\psi)}\\
        &= \frac{1}{n} \frac{ \E_{Z \sim \gamma } \left[\var_{\rho_{y+Z}}(\psi) \right] }{\E_{Z \sim \gamma } \left[\var_{\rho_{y+Z}}(\psi) \right] + \var_{Z \sim \gamma}\lr{\E_{\rho_{Z+y}}\left[\psi\right]}}\\
        &\geq \frac{1}{n}\frac{ \E_{Z \sim \gamma } \left[\var_{\rho_{y+Z}}(\psi) \right] }{\E_{Z \sim \gamma } \left[\var_{\rho_{y+Z}}(\psi) \right] + \frac{\|J-\Sigma\|_\op}{1-\|J -\Sigma\|_\op} \E_{Z \sim \gamma } \left[\var_{\rho_{y+Z}}(\psi) \right]} \\
        &= \frac{1}{n}\lr{ 1 -\|J- \Sigma\|_\op}.
    \end{align*}
    Then, \eqref{eq:specgrap_BM} implies that
    \begin{align*}
        1-\lambda_2(P_\GGG P_{GL} P_\GGG) \geq \frac{1}{n}\lr{ 1 -\diam(J-\Sigma)} \frac{1}{1+ \frac{1}{1-\diam(J-\Sigma)} C_{\bar f^+}} = \frac1n \frac{\lr{ 1 -\diam(J-\Sigma)} ^2}{1-\diam(J-\Sigma) + C_{ \bar f^+}}.
    \end{align*}
\end{proof}

Analogously to the case of Ising spins, it therefore suffices to guarantee a Poincaré inequality over $\bar f^+$ to have fast quotient mixing.
We demonstrate with mean-field Potts, a $k$-dimensional analogue to the Curie-Weiss ($k=2$) model. When $k>2$, there is a first-order phase transition, and there exists a regime where even orbit-symmetrized Glauber dynamics takes exponential time to converge. But at sufficiently low temperature, $\beta > k$, we can derive a Poincaré inequality for $\bar f^+$.

\subsubsection{Mean-Field Potts Model}\label{sec:meanfieldpotts}
We apply \Cref{prop:fastmixing:Potts} to the mean-field Potts model, where $J_0 = \frac{\beta}{n}\1_n\1_n^\top$ and therefore,
\begin{align*}
    J = \frac{\beta}{n}\1_n\1_n^\top\otimes I_k.
\end{align*}
We prove \Cref{thm:potts}, which implies fast quotient mixing in the regime $\beta > k$. For $0 \leq \beta < 2$, a Poincaré inequality with an $n$-independent constant can be established without exploiting symmetry, as shown in \cite{caputo2026factorizations}. 

If we choose the observation matrix $\Sigma = J$, we have
\begin{align*}
    \Sigma^Q = \frac{\beta}{n}\1_n\1_n^\top\otimes I_{k-1},\qquad 
    H = \left\{\1_n\otimes \theta: \theta \in H_k \right\}, \quad \text{ where }
    \quad
    H_k =\left\{\theta \in\R^k: \theta^\top\1_k=0\right\}.
\end{align*}

Since $J-\Sigma=0$ and $(\Sigma^Q)^\dagger = \frac{1}{\beta n} \1_n\1_n^\top\otimes I_{k-1}$, the partition sum factorizes and
\begin{align*}
    \bar f(\bar y) \propto \exp\lr{-\frac{1}{2\beta}\|\bar y\|_2^2 + \sum_{i=1}^n\log\lr{\sum_{l=1}^k e^{\bar y_{i,l}}}},
    \qquad \bar y\in H.
\end{align*}

Writing $\bar y=\1_n\otimes \theta$, the common field $\theta$ has density
\begin{align*}
    \rho_{n,\beta}(\theta) &\propto \exp\lr{nV_\beta(\theta)}, \quad V_\beta(\theta) \coloneqq -\frac{1}{2\beta}\|\theta\|_2^2+\log\lr{\sum_{l=1}^k e^{\theta_l}},
    \qquad \theta \in H_k.
\end{align*}

The leading eigenvectors of $\Sigma$ are
\begin{align*}
    v_l \coloneqq  \frac{\1_n}{\sqrt n}\otimes e_l, \quad l\in[k],
\end{align*}
and therefore, $ H^+= \left\{  \bar y\in H:v_1^\top\bar y \geq \dots \geq v_k^\top\bar y \right\}$.
For $\bar y = \1_n \otimes \theta$, we have that $\bar y \in H^+$ if and only if $\theta \in H_k^+ \coloneqq \{\theta \in H_k: \theta_1 \geq \dots \geq \theta_k\}$. Therefore, we consider the law on $H_k^+$
\begin{align*}
    \bar f^+(\bar y) \propto \gamma^+(\theta) \propto  \mathbbm1_{ \theta \in H_k^+} {e^{nV_\beta(\theta )}}.
\end{align*}

A Poincaré constant $C_{\gamma^+}$ for $\gamma^+$ implies a Poincaré constant of $nC_{\gamma^+}$ on $\bar f^+$.

\begin{lemma}\label{lemma:PottsRestrictedPoincare}
    Fix $k > 2$ and $\beta>k$. There exists a constant
    $C_{\beta,k}>0$, independent of $n$, such that for every function $F$ on $H_k$,
    \begin{align*}
       \var_{\gamma^+}(F(\Theta)) \leq \frac{C_{\beta,k}}{n} \E_{\gamma^+}\left[\|\nabla_{H_k} F(\Theta)\|^2\right].
    \end{align*}
    Consequently, the lifted mixing measure satisfies
    \begin{align*}
        \var_{\bar f^+}(F(\bar Y)) \leq C_{\beta,k} \E_{\bar f^+}\left[\|\nabla_{H} F(\bar Y)\|^2\right].
    \end{align*}
\end{lemma}

\begin{proof}
We aim to apply~\Cref{lemma:Poincarecriticalpoints}. 
    Define the probability vector
    \begin{align*}
        p_l(\theta) \coloneqq  \frac{e^{\theta_l}}{\sum_{j=1}^k e^{\theta_j}}.
    \end{align*}
    Then
    \begin{align*}
        \nabla_{H_k}V_\beta(\theta) &= -\frac \theta \beta+p(\theta)-\frac1k\1_k,\\
        \nabla_{H_k}^2V_\beta(\theta) &=  -\frac1\beta I_{H_k}  + \left. \lr{\operatorname{diag}(p(\theta))-p( \theta)p(\theta)^\top}\right|_{H_k}.
    \end{align*}
    At a critical point,
    \begin{align}\label{eq:criticalpoints}
        \theta = \beta\lr{p(\theta)-\frac1k\1_k},
        \qquad \log p_l-\beta p_l = \text{constant}.
    \end{align}
    The critical-point classification for these stationary equations is established in~\cite{lee2022energy}, Section 6.1 and Lemmas~7.1-7.2, after replacing $x=p(\theta)$. For $\beta>k$, there is a unique local maximum $\theta^\ast = (a,b,\dots,b)$ with $a>b$ in $\overline{H_k^+}$, and its Hessian on $H_k$ is negative definite,
    Every other critical point has at least one strictly positive Hessian direction. At the uniform critical point,
    \begin{align*}
        \nabla_{H_k}^2V_\beta(0) =  \lr{\frac1k-\frac1\beta}I_{H_k} \succ0.
    \end{align*}
    Moreover,
   \begin{align*}
        \Delta_{H_k}V_\beta(\theta) =  -\frac{k-1}{\beta}+1-\|p(\theta)\|_2^2 \geq-\frac{k-1}{\beta},\quad 
        \|\nabla_{H_k}V_\beta(\theta)\|_2 \geq   \frac{\|\theta\|_2}{\beta} -\sqrt{1-\frac1k}.
    \end{align*}
    Thus \Cref{lemma:Poincarecriticalpoints} applies and gives
    \begin{align*}
        C_P(\gamma^+)\leq\frac{C_{\beta,k}}{n},
    \end{align*}
    with $C_{\beta,k}$ independent of $n$.
\end{proof}

We conclude this section with the proof of \Cref{thm:potts}.
\begin{proof}[of \Cref{thm:potts}]
For $k=2$, the result follows from \Cref{thm:CW}. Therefore, consider $k >2$.
    \Cref{lemma:PottsRestrictedPoincare} implies a Poincar\'e constant for $\gamma^+$ of $\frac{C_{\beta,k}}{n}$ for $\beta >k$. Therefore, $\bar f^+$ admits a Poincar\'e constant of $C_{\beta,k}$ and \eqref{eq:poincare:potts} hold with the same constant. \Cref{prop:fastmixing:Potts} implies the lower bound on the spectral gap.
\end{proof}

\section{Poincar\'e Inequalities Beyond Log-Concavity}\label{sec:poincarelowd}

In this section, we study low-dimensional Poincar\'e inequalities beyond global log-concavity in order to apply \Cref{lemma:symmetricPoincareimpliesspectralgap}. In \Cref{sec:symmetricPoincare}, these measures are low-dimensional and by construction, we do not expect them to be log-concave, but we expect log-concave tails and unimodality.

We first consider measures on $\R^+$ that arise from restricting $\ZZ_2$-symmetric measures to a half line (\Cref{sec:poincare:Z2spike}), or from restricting rotationally symmetric measures to their radial coordinates (\Cref{sec:meanfieldON}).
We bound the Poincar\'e constants via left- and right-sided Muckenhoupt weights. Instead of bounding both through log-concavity, we only use log-concavity on the right sided weight. The left-sided weight is controlled by the growth of the potential via curvature estimates. We also extend these estimates to densities with the radial factor $r^{N-1}$ arising in the $O(N)$ model.

Furthermore, we consider multi-dimensional measures on chambers $H_k^+ = \{x \in \R^k: x_1 >x_2> \dots > x_k: \1_k^\top x=0\}\subseteq \R^k$, where the dimension $k \geq 2$ is fixed. 
These measures arise from splitting permutation invariant measures on $\R^k \cap \1_k^\perp$ (\Cref{sec:meanfieldpotts}).
For potentials with a unique maximum in ${H_k^+}$, we combine a Poincar\'e inequality near that maximum with a Lyapunov-Poincar\'e criterion that bounds the fluctuations outside the log-concave parts of the measure.
These techniques allow us to obtain a Poincar\'e constant of order $1/n$ without assuming global log-concavity.

\subsection{Poincar\'e Inequalities in One Dimension}\label{sec:Muckenhoupt}
We first consider one-dimensional measures and derive conditions for densities defined over $\R^+$ that imply a Poincaré inequality.

Let $f$ on $\R^+$ be a density, and let $\theta^\ast>0$. Define the left- and right-sided Muckenhoupt constants as
\begin{align}\label{eq:Muckenhoupt}
    B_- \coloneqq \sup_{x \in (0, \theta^\ast)} \int_0^x f(\theta)\,d \theta \int_x^{\theta^\ast}\frac{1}{f(\theta)} \,d \theta < \infty, \quad B_+ \coloneqq \sup_{x \in (\theta^\ast, \infty)} \int_{\theta^\ast}^x \frac{1}{f(\theta)}\,d \theta \int_x^{\infty}f(\theta) \,d \theta < \infty, 
\end{align}
Then, $C_f \leq 4\max\{B_-,B_+\}$, which has been established in~\cite{ane2000inegalites}.
The proofs of this section can be found in \Cref{sec:app:Muckenhoupt}, where we repeat the proofs from~\cite{ane2000inegalites}.

A direct way to bound $B_-$ and $B_+$ is via log-concavity, a special case where Poincar\'e inequalities hold and can be derived from the second derivative of the potential.
\begin{lemma}\label{lemma:Muckenhouptboundlogconcave}
   Let $f(\theta) \propto \exp\lr{V(\theta)}$ be a density on $\R^+$. Assume that $V$ is strongly concave on $\R^+$.
    Then, if $\theta^\ast$ is the maximizer of $V$, it holds
\begin{align*}
    \max\{B_-,B_+\} \leq \frac{1}{\abs{\sup _{\theta \geq 0 }V''(\theta)}}
\end{align*}
and therefore $C_f \leq \frac{4}{\abs{\sup _{\theta \geq 0 }V''(\theta)}}$.
\end{lemma}
The proof of this is based on~\cite{ane2000inegalites} and is stated in \Cref{sec:app:Muckenhoupt}. 

\Cref{lemma:Muckenhouptboundlogconcave} requires log-concavity, although constant Poincar\'e inequalities may hold when log-concavity does not hold globally, but on a large subset, where most of the mass lies. In this case, we apply \Cref{lemma:Muckenhouptboundlogconcave} to bound the right-sided Muckenhoupt constant $B_+$. In case that $V$ grows sufficiently fast in $(0,\theta^\ast)$, we can bound $B_-$ as well.
We consider the case where $f(\theta) \propto \exp\lr{nV(\theta)}$. When $V$ is unimodal and has a log-concave tail, the following Lemma upper bounds the Poincar\'e constant.

\begin{lemma}\label{lemma:Muckenhouptbound}
    Let $f(\theta) \propto \exp\lr{nV(\theta)}$ be a density on $\R^+$. Assume that $V'(0)=0$ and there is a unique maximizer $\theta^\ast$ of $V$ such that $V$ is concave for $\theta > \theta^\ast$ and assume $V''' <0$ on $\R^+$.
    Then,
\begin{align*}
    C_f \leq \frac{8}{n \kappa}, \quad \text{ with } \kappa = \frac{2V'(\theta^\ast/2)}{\theta^\ast}.
\end{align*}
\end{lemma}
\begin{proof}
    We start bounding $B_-$ by $\frac{2}{n \kappa}$:
    As $V'$ is concave by assumption, it holds for $0 \leq t \leq \theta^\ast$
    \begin{align*}
        V'(t) \geq \frac{V'(\theta^\ast/2)}{\theta^\ast/2} \min\{t, \theta^\ast - t\} = \kappa \min\{t, \theta^\ast - t\}
    \end{align*}

    Hence, for $0 \leq \theta \leq \theta'\leq \theta^\ast$
    \begin{align*}
        V(\theta') -V(\theta) = \int_{\theta}^{\theta'} V'(t)\,dt \geq \kappa  \int_{\theta}^{\theta'} \min\{t,\theta^\ast -t\}\,dt \geq \frac{\kappa}{4}\lr{\theta'-\theta}^2
    \end{align*}
    
    \begin{align*}
        \int_0^x\int_x^{\theta^\ast} e^{n\lr{V(\theta)-V(\theta')}}\,d \theta' \,d\theta \leq  \int_0^x\int_x^{\theta^\ast} e^{-n\kappa (\theta'-\theta)^2/4}\,d \theta' \,d\theta \leq \int_0^\infty
         \theta e^{-n \kappa \theta^2/4}\,d\theta = \frac{2}{n \kappa}.
    \end{align*}
    It remains to bound $B_+$:
    Since $V$ is concave and $V'''<0$, it holds for $\theta \geq \theta^\ast$ that 
    \begin{align}\label{eq:upperboundsecondderivative}
        V''(\theta) \leq V''(\theta^\ast) \leq 2\frac{V'(\theta^\ast)- V'(\theta^\ast/2)}{\theta^\ast} = - \frac{2V'(\theta^\ast/2)}{\theta^\ast} = -\kappa.
    \end{align}
    As $f(\theta) \propto \exp\lr{nV(\theta)}$ is log-concave on $\theta \geq \theta^\ast$, it holds that $B_+ \leq \frac{1}{n \abs{\sup_{\theta\geq \theta^\ast}V''(\theta)}}$ by \Cref{lemma:Muckenhouptboundlogconcave}. By~\eqref{eq:upperboundsecondderivative}, we have $B_+ \leq \frac{1}{n \kappa}$.
\end{proof}

We bound the value of $\kappa$ for a special form of densities, that result from the localized measures in~\eqref{eq:density_freeenergy}:
Let $\beta >0$ and $F_n:\R^+ \to \R$ be a function that may depend on $n$. The potentials arising from localization have the following form
\begin{align}\label{eq:logofmixingdensity}
    V(\theta) = - \frac{\theta^2 }{2\beta}+ F_n(\theta), \quad F_n'(0)=0, \quad \beta > 0 .
\end{align}

The curvature of $V$, and therefore the Poincar\'e constant of $f$, depends on the parameter
\begin{align*}
     \Delta \coloneqq V''(0) = F_n''(0)-\frac1{\beta}.
\end{align*}
When the fourth derivatives of $F$ are uniformly bounded, and the third derivative is negative on $\R^+$, we can upper bound the Poincar\'e constant in terms of $\Delta$, as we show in the following Lemma.

\begin{lemma}\label{lemma:Hardyconditions}
    Let $V$ be of the form~\eqref{eq:logofmixingdensity}, and assume that there exist constants $C>c>0$ with
    \begin{itemize}
    \item $F_n'(\theta) \leq 1$,
    \item $c \leq F_n''(0) \leq C$,
    \item $V'''=F_n'''<0$ on $\R^+$,
    \item $ F_n''(0) - C\min\{\theta^2,1\} \leq F_n''(\theta) \leq  F_n''(0) -c \min\{\theta^2,1\}$.
\end{itemize}    
Then, there exists a constant $C'>0$ such that for $f \propto \exp(nV)$,
\begin{align*}
    C_f \leq C' \begin{cases}
        \frac{1}{n \abs{\Delta}}, &\quad \Delta \leq -n^{-1/2}\\
        \frac{1}{n^\frac{1}{2}},&\quad \abs{\Delta} \leq n^{-1/2},\\
        \frac{1}{n \Delta}, &\quad \Delta > n^{-1/2}
    \end{cases}.
\end{align*}
\end{lemma}
The proof is given in~\Cref{sec:app:Muckenhoupt}.
\begin{remark}
    When $\abs{\Delta} \leq n^{-1/2}$, we may choose the cutoff $\theta$ in~\eqref{eq:Muckenhoupt} larger than $\theta^\ast$, in particular, it is chosen such that $V''(\theta)$ is sufficiently small. As $\abs{\Delta} $ is small, we can apply a Holley-Stroock comparison in which not much of the mass is getting lost. In the regime $0> \Delta >- n^{-1/2}$ a Holley-Stroock argument is tighter than a direct application of \Cref{lemma:Muckenhouptboundlogconcave}.
\end{remark}

More generally, consider
\begin{align}\label{eq:modifiedpotential}
    V(\theta)=V_0(\theta)+\frac{N-1}{n}\log(\theta),\qquad V_0(\theta):=-\frac{\theta^2}{2\beta}+F_n(\theta),
\end{align}
so that $f(\theta)\propto e^{nV(\theta)}=\theta^{N-1}e^{nV_0(\theta)}$ on $\R^+$. We keep $\theta^\ast$ as the maximizer of $V_0$. The following extends \Cref{lemma:Muckenhouptbound} to the case beyond $N=1$.

\begin{lemma}\label{lemma:Muckenhouptbound:ON}
Let $N\geq1$ and let $f(\theta)\propto\theta^{N-1}e^{nV_0(\theta)}$ be a density on $\R^+$. Assume that $V_0'(0)=0$, $V_0'''<0$ on $\R^+$, and that $V_0$ has a unique maximizer $\theta^\ast>0$. Define
\begin{align*}
    \kappa:=\frac{2V_0'(\theta^\ast/2)}{\theta^\ast},\qquad K_N(\theta^\ast\sqrt{n\kappa}):=\int_0^\infty u\lr{1+\frac {u}{\theta^\ast\sqrt{n\kappa}}}^{N-1}e^{-u^2/2}\,du.
\end{align*}
Then the Muckenhoupt weights with splitting point $\theta^\ast$ satisfy
\begin{align*}
    B_-\leq\frac{2}{n\kappa},\qquad B_+\leq\frac{K_N(\theta^\ast\sqrt{n\kappa})}{n\kappa},
\end{align*}
and consequently
\begin{align}\label{eq:Muckenhouptbound:ON}
    C_f\leq\frac{4}{n\kappa}\max\{2,K_N(\theta^\ast\sqrt{n\kappa})\}.
\end{align}
 For $N=1$, $K_1(\theta^\ast\sqrt{n\kappa})=1$ and we recover $C_f\leq8/(n\kappa)$.
\end{lemma}

We now apply this estimate under the assumptions of \Cref{lemma:Hardyconditions}. The parameters $\Delta=F_n''(0)-1/\beta$ and $\kappa=2V_0'(\theta^\ast/2)/\theta^\ast$ remain unchanged.

\begin{lemma}\label{lemma:PoincarewithN}
   Let $V$ be of the form~\eqref{eq:modifiedpotential} and let the assumptions from \Cref{lemma:Hardyconditions} hold for $F_n$. Then, there exists a constant $C'>0$ such that for $f \propto \exp(nV)$
   \begin{align*}
    C_f\leq C'\begin{cases}
        \frac{1}{n|\Delta|},&\quad \Delta<-n^{-1/2},\\
        \frac{1}{n^{1/2}},&\quad |\Delta|\leq n^{-1/2},\\
        \frac{1}{n\Delta},&\quad \Delta>n^{-1/2}.
    \end{cases}
\end{align*}
\end{lemma}
The proofs of \Cref{lemma:Muckenhouptbound:ON} and \Cref{lemma:PoincarewithN} are slight modifications of the proof of~\Cref{lemma:Muckenhouptbound} and~\Cref{lemma:Hardyconditions} respectively and are stated in~\Cref{sec:app:Muckenhoupt}.

\subsection{Low Dimensional Poincar\'e Inequalities}\label{sec:Poincaremulti}

 In this section we derive a condition on higher-dimensional measures that implies a Poincaré inequality after restricting to $H_k^+$.
For $k\geq 2$, let
\begin{align*}
    H_k \coloneqq \left\{\theta\in\R^k:
        \theta^\top\1_k=0\right\},
    \qquad
    H_k^+ \coloneqq \left\{\theta\in H:
        \theta_1>\dots>\theta_k\right\}.
\end{align*}
All gradients, Hessians, and Lebesgue measures below are taken within $H$.
A direct way to obtain a Poincaré inequality is via strong log-concavity.
\begin{lemma}\label{lemma:Poincarelogconcave}
    Let $D\subseteq H$ be convex, and let
    $f(\theta)\propto\exp\lr{nV(\theta)}$ be a density on $D$.
    Assume that, for some $\kappa>0$,
    \begin{align*}
        -\nabla^2V(\theta)\succeq\kappa I_H, \qquad \theta\in D.
    \end{align*}
    Then,
    \begin{align*}
        C_f\leq\frac{1}{n\kappa}.
    \end{align*}
\end{lemma}
This is the standard Poincaré inequality for strongly log-concave measures on convex domains, which follows from the Brascamp–Lieb inequality.
When strong log-concavity does not hold globally, we can instead
assume that it holds near the unique maximum after restriction
to $H^+$. At every other critical point, we require a direction
of strictly positive curvature.
Consider
\begin{align}\label{eq:multidimensionalmixingpotential}
    V(\theta)
    =
    -\frac{\|\theta\|_2^2}{2\beta}+F(\theta),
\end{align}
where $\beta>0$ and $F\in C^2(H)$ is invariant under permutations
of its coordinates.

\begin{lemma}[Lyapunov-Poincaré criterion]
\label{lemma:LypunovPoincare}
Let
\begin{align*}
    \mu(d\theta) \propto e^{U(\theta)}d\theta, \qquad
    L_A f = \operatorname{div}_H(A\nabla_H f)
    + \langle \nabla_H U,A\nabla_H f\rangle
\end{align*}
on $H_k^+$, where $U$ and $A$ are continuously differentiable up to the boundary, and $A$ is a symmetric matrix field acting on $H$ such that
\begin{align*}
    cI_H \preceq A(\theta) \preceq C I_H
\end{align*}
for some $0< c\leq C<\infty$.
Let $K \subset H_k^+$ with $\mu(K)>0$ be such that the conditional measure $\mu(\cdot\vert K)$ satisfies a Poincaré inequality with constant $C_K$.
Suppose that there exists a positive function $W\in C^2(\overline{H_k^+})$ such that
\begin{align*}
    -\frac{L_AW}{W}
    \geq \lambda\mathbf 1_{\bar H_k^+ \setminus K}-b\mathbf 1_K
\end{align*}
for some $\lambda>0$ and $b\geq0$.
On each boundary face of $H_k^+$ assume moreover that $\langle \nu,A\nabla_H W\rangle\geq0$, where $\nu$ is the outward unit normal in $H_k$.
Then,
\begin{align*}
    C_P(\mu) \leq C_K+\frac{C+bC_K}{\lambda}.
\end{align*}
\end{lemma}

The proof follows the same Lyapunov-Poincaré argument as in \cite{bakrysimple2008} and \cite{cattiauxpoincare2013} with the corresponding modifications for the operator $L_A$. For completeness, we give a proof in \Cref{sec:app:Muckenhoupt}.

We apply this to the class of measures with $U(\theta)=nV(\theta)$, with $V(\theta)$ defined in~\eqref{eq:multidimensionalmixingpotential}.

\begin{proposition}\label{prop:Poincareconditions_multidim}
    Let $\mu$ be a probability measure on $H_k^+$ with
    \begin{align*}
        \mu(d\theta) \propto e^{nV(\theta)}d\theta.
    \end{align*}

    Let $A$ be as in~\Cref{lemma:LypunovPoincare}. Let $K \subseteq H_k^+ \subseteq H$ be a convex domain such that for constants $\kappa, \rho>0$, it holds that
    \begin{align*}
        \nabla_H^2 V &\preceq -\kappa I_H  &&\text{on }K,\\ \operatorname{div}_H(A\nabla_H V) +\frac n2\langle\nabla_H V,A\nabla_H V\rangle &\geq \rho &&\text{on }K^c.
    \end{align*}
    Moreover, assume that $D=\inf_K\operatorname{div}_H(A\nabla_H V)>-\infty$ and that $\langle\nu,A\nabla_H V\rangle\leq0$ on each boundary face of $H_k^+$. Then, there exists a constant $C_{\rho, \kappa, D, A}>0$ such that
    \begin{align*}
        C_P(\mu) \leq \frac{C_{\rho, \kappa, D, A}}{n}.
    \end{align*}
\end{proposition}

\begin{proof}
    Choose $W=e^{-nV/2}$. We have
    \begin{align*}
        -\frac{L_AW}{W}(\theta)
        &= \frac{n}2 \lr{ \operatorname{div}_H(A\nabla_H V)(\theta) +\frac{n}2 \langle\nabla_H V(\theta),A(\theta)\nabla_H V(\theta)\rangle}
        \geq
        \begin{cases}
            \frac{\rho n}{2}, &\quad \theta\in K^c,\\
            \frac{nD}{2}, &\quad \theta\in K.
        \end{cases}
    \end{align*}
    Moreover, on each boundary face,
    \begin{align*}
        \langle\nu,A\nabla_H W\rangle =-\frac n2 W\langle\nu,A\nabla_H V\rangle
        \geq0.
    \end{align*}
    Since $K$ is convex and $\nabla_H^2V\preceq-\kappa I_H$ on $K$, the conditional measure $\mu(\cdot\vert K)$ satisfies a Poincaré inequality with constant $C_K\leq 1/(n\kappa)$.

    Set $D_-=\max\{0,-D\}$. Applying
    \Cref{lemma:LypunovPoincare} with
    $\lambda=\rho n/2$ and $b=nD_-/2$, we obtain
    \begin{align*}
        C_P(\mu) &\leq \frac{1}{n\kappa} +\frac{C+\frac{D_-}{2\kappa}}{\frac{\rho n}{2}} = \frac1n\lr{\frac1\kappa+\frac{2 C}{\rho} +\frac{D_-}{\kappa\rho}},
    \end{align*}
    which proves the claim.
\end{proof}

\begin{lemma}\label{lemma:Poincarecriticalpoints}
    Let $V:\overline H_k \to\R$ be a smooth, permutation-invariant function, and let $\mu_n$ be the probability measure on $H_k^+$ with
    \begin{align*}
        \mu_n(d\theta)\propto e^{nV(\theta)}d\theta,
        \qquad n\in\mathbb N,\quad n\geq1.
    \end{align*}
    Assume that
    \begin{align*}
        \inf_{\theta \in \overline H_k^+}\Delta_{H_k}V(\theta) >-\infty,
        \qquad   \|\nabla_{H_k}V(\theta)\| \to \infty \quad\text{as }\|\theta\|\to \infty.
    \end{align*}
    Suppose that there exists a critical point
    $\theta^\star\in\overline{H_k^+}$ such that
    $\nabla_{H_k}^2V(\theta^\star)\prec -\kappa I_{H_k}$, and that the Hessian at every other critical point in $\overline{H_k^+}$ has at least one strictly positive eigenvalue.
    Then there exists a constant $C_V>0$, independent of $n$,
    such that
    \begin{align*}
        C_P(\mu_n)\leq\frac{C_V}{n}.
    \end{align*}
\end{lemma}

\begin{proof}
    Choose $\varepsilon>0$ sufficiently small such that  $K=B(\theta^\star,\varepsilon)\cap H_k^+$ satisfies $\nabla_{H_k}^2V\preceq -\frac{\kappa}{2} I_{H_k}$ on $K$.

    The critical set is compact by the gradient assumption, and $\theta^\star$ is an isolated critical point.
    We construct a matrix field $A(\theta)$ such that it is $I_{H_k}$ outside a compact set $\CCC$, where $\CCC$ contains the critical points. Inside $\CCC$, $A(\theta)$ may be large. In particular, we construct $A$, parametrized through $L$ by choosing a smooth radial permutation-invariant function $\chi:H_k \to [0,1]$, equal to $1$ near the critical points and equal to $0$ outside of $\CCC$. Define
    \begin{align*}
        A(\theta) &=
        I_{H_k}+\chi(\theta)\lr{e^{L\nabla_{H_k}^2V(\theta)}-I_{H_k}},
    \end{align*}
    where the exponential is the matrix exponential.
    At a critical point $\theta$,
    \begin{align*}
        \operatorname{div}_{H_k} \lr{A(\theta)\nabla_{H_k}V(\theta)}=\operatorname{tr}\lr{e^{L\nabla_{H_k}^2V(\theta)}\nabla_{H_k}^2V(\theta)} = \sum_{j=1}^{k-1}\lambda_j(\theta)e^{L\lambda_j(\theta)},
    \end{align*}
    where $\lambda_j$ are the eigenvalues of $\nabla_{H_k}^2V(\theta)$. 
    At each critical point other than $\theta^\star$, we assumed that there exists at least one $\lambda_j >0$ and therefore, this expression is increasing in $L$ and tends to infinity.
    Therefore, we can find a large enough constant $L$ such that $ \operatorname{div}_{H_k} \lr{A(\theta)\nabla_{H_k}V(\theta)}$ is positive over all critical points except $\theta^\ast$.

    Moreover, 
    \begin{align*}
        \operatorname{div}_{H_k} \lr{A(\theta)\nabla_{H_k}V(\theta)} 
        = \operatorname{tr} \left(A\nabla_{H_k}^2V\right) +\left\langle\operatorname{div}_{H_k}A,\nabla_{H_k}V\right\rangle.
    \end{align*}
    is bounded below, since $A=I_{H_k}$ outside the compact set $\CCC$.
    
    Outside $K$ and $\CCC$, the gradient is bounded away from $0$ by the gradient assumption and all critical points are inside $\CCC$. Consequently, there exists $\rho>0$ such that for all sufficiently large $n$,
    \begin{align*}
        \operatorname{div}_{H_k}(A\nabla_{H_k}V)+\frac n2 \langle\nabla_{H_k}V,A\nabla_{H_k}V\rangle \geq\rho \qquad\text{on }K^c.
    \end{align*}

    Since $V$ and $\chi$ are permutation-invariant, we have for $\theta \in \partial H_k^+$, i.e. $\theta_i=\theta_{i-1}$, for some $i \in [k]$, for $\nu_i= \frac{e_i-e_{i-1}}{\sqrt{2}}$ that
    \begin{align*}
        \langle\nu,A\nabla_{H_k}V\rangle=0
        \qquad\text{on }\partial H_k^+.
    \end{align*}
    Proposition~\ref{prop:Poincareconditions_multidim} now yields $C_P(\mu_n)\leq C_V/n$ for all $n\geq n_0$.
    For $n \leq n_0$, apply \Cref{lemma:LypunovPoincare} with $A=I_{H_k}$, $W=e^{-nV/2}$ and a sufficiently large ball intersected with $H_k^+$.
\end{proof}

\section*{Acknowledgements and AI Usage Statement}
YC acknowledges support from the European Research Council (ERC), through StG “SamplingBeyondCS” grant ID 101303421.

An earlier version of this manuscript was prepared, including the framework and results for the Curie-Weiss model, before we used modern AI tools in research. 
We then used GPT 5.6 and 6 to extend these results: for tempered posteriors, it was used to derive bounds on the residual free energy of the SK model; for the Potts model, it was used to review the literature and apply our framework to existing results.
In addition, AI models were used for proofreading, literature research, and to assist in simplifying proofs. The authors have verified and revised all the arguments.

\bibliographystyle{amsalpha}
\bibliography{references}

\newpage

\appendix

\addtocounter{section}{0}

\section{Markov Chains and Markov Processes}
\subsection{Preliminaries on Markov Chains}\label{sec:markovchains}
In this section we briefly recall some preliminaries on Markov chains and functional inequalities. We focus on Markov chains defined on a finite state space $\XXX$. All definitions and theorems can be extended to general state-spaces as well and we refer the reader to~\Cref{sec:MCcontinuous}. For proofs and a more detailed discussion, we point the reader to Chapter 1, 4 and 12 of~\cite{levinperesmarkovchains}.
Finite measures $\pi$ are identified with non-negative row vectors in $\RR^{|\XXX|}$.

\begin{definition}[Markov chain]
    A transition matrix $P$ is a stochastic $|\XXX|\times |\XXX|$ matrix, i.e. $P\1 = \1$.
    A Markov chain with starting distribution $\mu_0$ and transition matrix $P$ is the stochastic process $(X_t)_{t \geq 0}$ with $X_0 \sim \mu_0$ and $X_t \sim \mu_0 P^t$
\end{definition}

\begin{remark}
    If $\XXX$ is not finite, we can define a transition kernel, instead of a transition matrix, see~\Cref{def:markovkern}.
\end{remark}

\begin{definition}[Stationary Measure]
    A measure $\pi$ on $\mathcal{X}$ is a stationary measure for $P$ if $\pi P =\pi$.
\end{definition}

The existence and uniqueness of a stationary measure for a transition matrix $P$ is always guaranteed when $P$ is irreducible, meaning that $\XXX$ is connected under $P$:
\begin{definition}[Irreducibility]
    A transition matrix $P$ is irreducible if for every $(x,y)$ there exists an integer $t >0$ such that $P^t(x,y)>0$.
\end{definition}

If the Markov chain is irreducible and aperiodic, it converges to its unique stationary distribution in total variation distance. 

\begin{definition}
    Define the period of a state  $x \in \XXX$ as the greatest common divisor of $ \{t \geq 1: P^t(x,x) >0\}$
    We say that a Markov chain $P$ is aperiodic if for every $x \in \XXX$, the period is $1$.
\end{definition}
\begin{remark}
    A lazy version of $P$ is defined by $\tilde{P}\coloneqq \frac{1}{2}P + \frac{1}{2}I$. If $P$ is irreducible, $\tilde{P}$ is irreducible and aperiodic and therefore, has a unique stationary distribution.
\end{remark}

The speed of convergence is defined by the mixing time.
\begin{definition}[Total Variation Mixing Time]
    For a Markov chain $P$ with unique stationary distribution $\pi$ and  initial distribution $\mu_0$ the mixing time $t^\ast(P,\mu_0, \varepsilon)$ is defined as
    \begin{align*}
        t^\ast(P,\mu_0, \varepsilon) = \min\{t \geq 1 : \|\mu_0 P^t - \pi\|_\text{TV} \leq \varepsilon \}
    \end{align*}
    The worst case mixing time is defined as 
    \begin{align}
        t^\ast(P, \varepsilon) = \max_{x \in \mathcal{X}} t^\ast(P,\delta_{x}, \varepsilon) ,
    \end{align}
    i.e. the mixing time started deterministically from a worst-case state.
\end{definition}

In order to analyse the Markov chain based on its spectrum, we oftentimes assume reversibility of the stationary measure:
\begin{definition}[Reversibility]
    A stationary measure $\pi$ for $P$ is reversible if, for all $x,y\in\XXX$, $\pi_xP_{xy} =P_{yx}\pi_y$.
\end{definition} 

The following functional inequalities are useful to bound on the mixing time by analyzing the spectrum of the chain:

\begin{definition}[Dirichlet Form and Spectral Gap]
Given a transition matrix $P$ with stationary measure $\pi$ define for functions $f:\XXX\to \RR$ the Dirichlet form 
\begin{align}
    \mathcal{E}_P(f)\coloneqq \sum_{x,y \in \XXX} \pi(x) f(x)(I-P)_{x,y}f(y).
\end{align}
We say that $P$ satisfies a Poincaré inequality with constant $C_P>0$ if for all functions $f: \XXX \to \R$ it holds 
\begin{align}\label{eq:ineqpoincare}
    \mathrm{Var}_\pi(f) \leq C_P \mathcal{E}_P(f).
\end{align}
For Markov chains with reversible stationary distribution, the  spectral gap is defined as\footnote{See Appendix~\ref{sec:MCcontinuous} for a definition for transition kernels of infinite state Markov chains.}
\begin{align*}
    \mathrm{gap}_P \coloneqq\inf_{f: \mathcal{X}\to \R} \frac{\mathcal{E}_P(f)}{\mathrm{Var}_\pi(f)} = 1- \lambda_2(P). 
\end{align*}
\end{definition}

\begin{remark}
For bounding mixing times, a control is generally required not just on the spectral gap $1-\lambda_2(P)$ but on the absolute spectral gap $1-\max\{\left|\lambda_2\right|,\left|\lambda_{|\XXX|}\right|\}$. The most elegant way to handle this is usually to consider a lazy version of the chain $\tilde{P}=\frac12I+\frac12P$ whose spectrum is non-negative and so the absolute spectral gap and the spectral gap coincide. Throughout the sequel our Markov chains will be assumed to be lazy.
\end{remark}

\begin{fact}[\cite{levinperesmarkovchains}, Theorem 12.4]\label{fact:poincareandmixing}
    If $P$, a reversible Markov chain with non-negative spectrum, satisfies a Poincaré inequality with constant $C_P >0$, then
    \begin{align*}
        t^\ast(P, \varepsilon) \leq  C_P \lr{\frac{1}{2}\log\lr{\frac{1}{\min_{x \in \mathcal{X}}\pi(x)}}+ \log\lr{\frac{1}{2\varepsilon}}}.
    \end{align*}
\end{fact}

Our arguments also involve analyzing properties of measures supported on $\RR^n$, and for that we will use Poincaré inequalities for measures in $\RR^n$. Notably, they correspond to inequalities of the type of~\eqref{eq:ineqpoincare} for certain continuous time Markov Processes; although this connection is not needed in the sequel, we briefly explain it in Appendix~\ref{sec:continuous}.
\begin{definition}[Poincaré Inequality for (log-concave) measures]\label{def:contpoinc}
    Let $\nu(dx) \propto e^{-V(x)}$ be a probability measure on $\RR^n$. It satisfies a Poincaré inequality with constant $C_P$ if 
\begin{align}\label{eq:defPoincare}
    \mathrm{Var}_\nu (f) \leq C_P \int \|\nabla f\|^2 \,d \nu .
\end{align}
\end{definition}

\subsection{Markov Chains with General State Spaces}\label{sec:MCcontinuous}
\begin{definition}[Markov Kernels]\label{def:markovkern}
    Let $(\mathcal{X}, \mathcal{F})$ be a measurable space. A Markov kernel is a map $P: \mathcal{X}\times \mathcal{F} \to [0,1]$ such that
    \begin{enumerate}[(i)]
        \item For each $A \in \mathcal{F}$, $x \mapsto P(x,A)$ is $\mathcal{F}$-measurable.
        \item For each $x \in \mathcal{X}$, $P(x, \cdot )$ defines a probability measure on $(\mathcal{X}, \mathcal{F})$.
    \end{enumerate}
\end{definition}
\begin{remark}
    If $\mathcal{X}$ is finite, $P$ is a stochastic matrix of dimension $|\mathcal{X}|\times |\mathcal{X}|$.
\end{remark}
\begin{definition}[Markov chain (through Markov kernel)]
    A Markov chain with starting distribution $\mu_0$ and Markov kernel $P$ is the stochastic process with $X_0 \sim \mu_0$ and $X_t \sim \mu_0 P^t$, where 
    \begin{align*}
        P^t \coloneqq \underbrace{P \circ \dots \circ P }_{t\text{ times}}
    \end{align*}
    and $P \circ P$ defines the following Markov kernel:
    \begin{align*}
        (P \circ P )(x, A) \coloneqq \int_{\mathcal{X}} P(x, \,d z)P(z, A)
    \end{align*}
    and for a measure $\mu$ on $\mathcal{X}$, we define $(\mu P)(dy)\coloneqq \int_{\mathcal{X}}\mu(dx)P(x,d y)$. Moreover, $P$ defines an operator on bounded measurable functions $Pf(x)\coloneqq \int(P(x,dy)f(y))$.
\end{definition}

\begin{definition}[Stationary Measure]
    A measure $\pi$ on $\mathcal{X}$ is a stationary measure for $P$ if $\pi P =\pi$.
\end{definition}

\begin{definition}[Reversibility]
    A stationary measure $\pi$ for $P$ is reversible if \[\pi(d x)P(x,dy)=P(y, dx)\pi(dy).\]
\end{definition} 

\begin{definition}[Dirichlet Form]
    Given a Markov kernel $P$ with stationary measure $\pi$ define for measurable functions $f:\mathcal{X}\to \R$ the Dirichlet form $\mathcal{E}_P(f) = \mathcal{E}_P(f,f)\coloneqq\int \int f(x)  (I-P)(x,\,d z)f(z) \pi(dx)$.
\end{definition}
We say that $P$ satisfies a Poincaré inequality or spectral gap with constant $C_P$ if for all $f$ it holds 
\begin{align*}
    \mathrm{Var}_\pi(f) \leq C_P \mathcal{E}_P(f).
\end{align*}
The absolute spectral gap is defined as
\begin{align*}
    \text{gap}_{\text{abs}}(P) \coloneqq 1- \sup\{|\lambda| \mid \lambda \in \mathrm{spec}_{L_0^2(\pi)}(P)\}
\end{align*}
for Markov chains with stationary distribution $\pi$ such that $P$ is reversible and $L_0^2(\pi)\coloneqq \{f \in L^2(\pi) \mid \int f \,d \pi =0\}$ is the orthogonal complement of constant functions with respect to $\pi$.

\begin{definition}[Total Variation Mixing Time]
    For a Markov kernel $P$ with stationary distribution $\pi$, given the initial distribution $\mu_0$ the mixing time $t^\ast(P,\mu_0, \varepsilon)$ is defined as
    \begin{align*}
        t^\ast(P,\mu_0, \varepsilon) = \min\{t \geq 0 \mid \|\mu_0 P^t - \pi\|_\text{TV} \leq \varepsilon \}
    \end{align*}
    If $\mathcal{X}$ is a finite state space, the worst case mixing time is defined as $t^\ast(P, \varepsilon) = \sup_{x \in \mathcal{X}} t^\ast(P,\delta_{x}, \varepsilon)  $, i.e. the mixing time started deterministically from the worst-case state.
\end{definition}

In case the state space is finite, sufficient conditions for bounding the mixing time have been studied. For continuous state spaces, the mixing time depends logarithmically on the $L^2$-distance of the initialization $\mu_0$ and the stationary measure $\pi$.

\begin{fact}[~\cite{douc2018markov}, Lemma 22.1.8, Proposition 22.2.5]
    For general $\mathcal{X}$ and $\mu_0 \ll \pi$, it holds
    \begin{align*}
        t^\ast(P,\mu_0, \varepsilon) \leq  C_P \lr{\log\lr{\|1-\frac{d\mu_0}{d\pi}\|_{L^2(\pi)}}+ \log\lr{\frac{1}{\varepsilon}}}.
    \end{align*}
\end{fact}

\subsection{Markov Processes in Continuous Time}\label{sec:continuous}
The goal of this is to explain why the Poincaré inequality from~\Cref{def:contpoinc} is related to the definition of Poincaré constants in~\eqref{eq:ineqpoincare}. For this sake, we introduce continuous-time Markov Processes through a semigroup $(P_t)_{t \geq 0}$ 
\begin{definition}
    A Markov Semigroup $(P_t)_{t \geq 0}$ is a family of operators such that for every $t \geq 0$, $P_t$ defines a linear operator on the space of bounded measurable functions on the measurable space $(\mathcal{X},\mathcal{F})$, i.e. $P_t f=g$ with $f,g: \mathcal{X} \to \R$ being bounded measurable functions. Moreover, it has to satisfy
    \begin{enumerate}[(i)]
        \item $P_0=Id$,
        \item it preserves mass, i.e. for the constant function $\mathbf{1}: x \mapsto 1$, it holds $P_t \mathbf1=\mathbf{1}$,
        \item It preserves positivity, i.e. if $f \geq 0$, $P_tf \geq 0$,
        \item It satisfies the semigroup property $P_{s+t}=P_s \circ P_t$
        \item It satisfies the continuity property $\int (P_tf)^2 \,d \mu \to \int f^2 \,d\mu$ as $t \to 0$ for every probability measure $\mu$.
    \end{enumerate}
\end{definition}
A Markov semigroup can be equivalently defined by a generator $L$ associated with the semigroup, defining the infinitesimal dynamics of $P_t$. Therefore, $L$ defines an operator on the space of bounded measurable functions as well:
\begin{align*}
   Lf = \lim_{t \to 0} \frac{P_t f - f}{t} 
\end{align*}
If $(P_t)_{t \geq 0}$ has a stationary measure $\mu$, i.e. $\int P_tf \,d\mu = \int f \,d \mu$ for every bounded measurable function $f$, the Dirichlet energy $\mathcal{E}_P(f,f)$ in this case is defined by replacing $I-P$ by $-L$:
\begin{align*}
    \mathcal{E}_P(f,f)\coloneqq - \int fLf\,d \mu.
\end{align*}
Consider the measure $\nu(x)\propto e^{-V(x)}$ on $\R^n$ with a convex function $V : \R^n \to \R$. The Langevin semigroup with generator 
\begin{align*}
    L f\coloneqq \Delta f - \langle \nabla f, \nabla V \rangle 
\end{align*}
has stationary measure $\nu$. In particular, $\mathcal{E}_P(f) = \mathcal{E}_P(f,f)$ is defined through gradient:
\begin{align*}
    \mathcal{E}_P(f,f)\coloneqq - \int f \Delta f + f\langle \nabla f, \nabla V \rangle \,d \nu = \int \|\nabla f \|^2 \,d \nu
\end{align*}
following from integration by parts.
Therefore, we say that a measure $\nu \propto e^{-V}$ satisfies a Poincaré inequality with constant $C_P$ if 
\begin{align}\label{eq:defPoincare:app}
    \mathrm{Var}_\nu (f) \leq C_P \int \|\nabla f\|^2 \,d \nu
\end{align}
for every measurable and differentiable function $f$ such that the quantities in~\eqref{eq:defPoincare:app} are well-defined.
If $\nabla^2V \succ t I$ is strictly positive definite, then a Poincaré inequality holds with with $C_P = \frac{1}{t}$ (\cite{bakry1996levy}).

\section{Spectral Gap for the Orbit-Symmetrized Dynamics}\label{app:spectralgap}
In this subsection we study the spectral gap of the orbit-symmetrized dynamics $P_{\GGG}P P_{\GGG}$, a modification of the lazy Glauber dynamics $P_{GL}$ that alternates between the original update rule and a uniformly random group action $x \mapsto \rho_g(x)$. 

\begin{proof}[of~\Cref{lem:specgap}]\label{proof:specgap}
Let $P$ be lazy and $\GGG$-symmetric with unique and reversible stationary distribution $\pi$. We want to show that 
\begin{align*}
     \inf_{\psi: \XXX \to \R} \frac{\EEE_{P_\GGG P P_\GGG} (\psi, \psi)}{\mathrm{Var}_\pi(\psi)} =  \inf_{ \psi: \XXX \to \R \text{ is }\GGG\text{-symmetric}} \frac{\EEE_P(\psi, \psi)}{\mathrm{Var}_\pi(\psi)}.
\end{align*}

Let $\psi: \XXX \to \R$ be a test function. 
\begin{align*}
    \EEE_{P_\GGG P P_\GGG}(\psi,\psi)= \EEE_{P P_\GGG}(\psi,\psi) &= \int_{\XXX} \psi^2(x)\pi(dx) - \int_{\XXX} \psi(x)(P P_\GGG\psi)(x)\pi(dx)\\
    &= \int_{\XXX} \psi^2(x)\pi(dx) - \int_{\XXX} \psi(x)(P P_\GGG\psi)(x)(\pi P_\GGG)(dx)\\
    &= \int_{\XXX} \psi^2(x)\pi(dx) - \int_{\XXX} (P_\GGG \psi)(x)(P P_\GGG\psi)(x)\pi(dx)\\
    &= \var_\pi(\psi) - \Cov_\pi(P_\GGG\psi, P P_\GGG \psi)
\end{align*}
where we used $\pi = \pi P_\GGG$ in the second step. Assume that $\var_\pi (P_\GGG\psi) >0$. Otherwise, $\Cov_\pi(P_\GGG\psi, P P_\GGG \psi) =0$ and $\EEE_{P_\GGG P P_\GGG}(\psi,\psi) = \var_\pi(\psi)$ and $\EEE_{P}(P_\GGG \psi,P_\GGG \psi) = 0$ and the equality holds by convention $0/0=1$.
Note that $\var_\pi (P_\GGG\psi)\leq \var_\pi (\psi)$ and $ \Cov_\pi(P_\GGG\psi, P P_\GGG \psi) \geq 0$. Therefore,
\begin{align*}
    \frac{\EEE_{P_\GGG P P_\GGG}(\psi,\psi)}{\var_\pi(\psi)} &= 1- \frac{\Cov_\pi(P_\GGG\psi, P P_\GGG \psi)}{\var_\pi(\psi)}\\
    &\geq 1-\frac{\Cov_\pi(P_\GGG\psi, P P_\GGG \psi)}{\var_\pi(P_\GGG \psi)}\\
    & = \frac{\EEE_{P}(P_\GGG \psi,P_\GGG \psi)}{\var_\pi(P_\GGG\psi)}.
\end{align*}

The other direction
\begin{align*}
        \inf_{ \psi: \XXX \to \R} \frac{\EEE_{P_\GGG P P_\GGG}(\psi,\psi)}{\var_\pi(\psi)} &\leq \inf_{ \psi: \XXX \to \R \text{ is }\GGG\text{-symmetric}}  \frac{\EEE_{P}(P_\GGG \psi,P_\GGG \psi)}{\var_\pi(P_\GGG\psi)}
\end{align*}
follows from the fact that $\{ \psi: \XXX \to \R \text{ is }\GGG\text{-symmetric}\} \subseteq \{ \psi: \XXX \to \R\}$ and $\EEE_{P_\GGG PP_\GGG}(P_\GGG \psi,P_\GGG \psi)=\EEE_{P}(P_\GGG \psi,P_\GGG \psi)$.

Now consider the point spectrum:
Suppose that $\psi$ is an eigenfunction of $P_\GGG P P_\GGG = P_\GGG P$ with eigenvalue $\lambda \neq 0$. Then,
\begin{align*}
\lambda \psi = P_\GGG P \psi = P_\GGG^2 P \psi = \lambda P_\GGG \psi.
\end{align*}
Therefore, it holds that $\psi = P_\GGG \psi$ which is equivalent to $\psi$ being $\GGG$-symmetric.
As long as $\GGG$ does not act trivially (we say $\GGG$ acts trivially if almost all orbits are singletons) there is at least one additional eigenvalue with $\lambda_i(P_\GGG P P_\GGG) = 0$, since one can construct non-constant $\psi$ for which $P_\GGG \psi=0$. 
\end{proof}

\section{Muckenhoupt Weights}\label{sec:app:Muckenhoupt}
We prove \Cref{lemma:Muckenhouptboundlogconcave} which has been originally proved in~\cite{ane2000inegalites} and is repeated here.
\begin{proof}[of \Cref{lemma:Muckenhouptboundlogconcave}]
Let $f$ be a density and $d\mu(t) = f(t)dt$. For a function $F:\R\to \R$, we use the following upper bound and split the variance into two parts: 
\begin{align*}
    \var_\mu(F) \leq  \int_{0}^{\infty} (F(t)-F(t^\ast))^2 \,d \mu(t) = \int_{0}^{\theta^\ast} (F(t)-F(t^\ast))^2 \,d \mu(t) + \int_{\theta^\ast}^\infty (F(t)-F(t^\ast))^2 \,d \mu(t) .
\end{align*}
    Analogously to the strategy in~\cite{ane2000inegalites}, define for $x \in (0,\theta^\ast)$
    \begin{align*}
        g(x)\coloneqq \sqrt{\int_0^x f(t)\,dt}
    \end{align*}
    and 
    \begin{align*}
        h(x)\coloneqq \sqrt{\int_{x}^{\theta^\ast} {\frac{1}{f(t)}}\,dt}.
    \end{align*}
    By assumption,
    \begin{align}\label{eq:hardybound}
        g(x) h(x) \leq \sqrt{B_-}.
    \end{align}
    Then, 
    \begin{align*}
        \int_{0}^{\theta^\ast} (F(t)-F(\theta^\ast))^2 \,d \mu(t) &= \int_{0}^{\theta^\ast} \lr{\int_{t}^{\theta^\ast} F^\prime (s)\,d s}^2 f(t)\,d t\\
        &\leq \int_{0}^{\theta^\ast} \int_{t}^{\theta^\ast}(F^\prime)^2 (s) f(s)h(s)\,d s \int_t^{\theta^\ast} \frac{1}{f(u)h(u)}\,d u f(t)\,d t\\
        &= \int_0^{\theta^\ast} (F^\prime)^2 (s) f(s)h(s) \int_{0}^s f(t)\int_{t}^{\theta^\ast}\frac{1}{f(u)h(u)}\,d u\,d t  \,d s\\
        &= \int_0^{\theta^\ast}(F^\prime)^2 (s) f(s)h(s) \int_{0}^s f(t)\int_t^{\theta^\ast}\lr{-2h'(u)}\,du\,d t  \,d s\\
        &= 2 \int_0^{\theta^\ast}(F^\prime)^2 (s) f(s)h(s) \int_{0}^s f(t) h(t)\,d t  \,d s\\
        &\leq  2\sqrt{B_-} \int_0^{\theta^\ast} (F^\prime)^2 (s) f(s)h(s) \int_{0}^s f(t) \frac{1}{g(t)}\,d t \,d s\\
        &= 4\sqrt{B_-}\int_0^{\theta^\ast}(F^\prime)^2 (s) f(s)h(s) \int_0^s g^\prime(t)\,d t\,d s\\
        &= 4\sqrt{B_-}\int_0^{\theta^\ast} (F^\prime)^2 (s) f(s)g(s) h(s)\,d s\\
        &\leq 4B_- \int_0^{\theta^\ast} (F^\prime)^2 (s) f(s)\,d s
    \end{align*}
    Analogously it holds that
    \begin{align*}
        \int_{t^\ast}^\infty (F(t)-F(t^\ast))^2 \,d \mu(t) \leq 4 B_+ \int_{t^\ast}^\infty |F^\prime(t)|^2\,d\mu(t)
    \end{align*}
    if for $g(x)= \sqrt{\int_{\theta^\ast}^x \frac{1}{f(s+t^\ast)}\,ds}$ and $ h(x)= \sqrt{\int_{x}^\infty {f(t)}\,dt}$,~\eqref{eq:hardybound} holds as well. 
    We will show~\eqref{eq:hardybound} now with $B_+=B_- = \frac{1}{\gamma}$ for log-concave measures: 
    \begin{align*}
        \int_{0}^x f(t)\,d t \int_x^{\theta^\ast} \frac{1}{f(t)}\,d t &= \int_{0}^{x} f(t) \,dt \int_{x}^{\theta^\ast} \frac{1}{f(t)}\,dt \\
        &\leq \int_{0}^{x} \frac{f^\prime(t)}{-\gamma (x-\theta^\ast)} \,dt \int_{x}^{\theta^\ast} \frac{1}{f(t)}\,dt \\
        & \leq \frac{1}{-\gamma (x-\theta^\ast)} f(x) \int_{x}^{\theta^\ast} \frac{1}{f(x)}\,dt \\
        &\leq \frac{(\theta^\ast-x)}{\gamma (\theta^\ast -x)} \frac{f(x)}{f(x)} = \frac{1}{\gamma}.
    \end{align*}
    The last step follows because $f$ is increasing for $x \leq \theta^\ast$. The first step follows from log-concavity: As
    $\frac{\partial^2}{\partial t^2} \log(f(t)) \leq -\gamma$ for all $t>0$ and $\frac{\partial}{\partial t} \log(f(t))\bigg|_{t=\theta^\ast}=0$, it holds for $t<\theta^\ast$
    \begin{align*}
        \frac{f^\prime(t)}{f(t)} = \frac{\partial}{\partial t} \log(f(t)) \geq -\gamma (t-t^\ast) \geq -\gamma (x-\theta^\ast).
    \end{align*}
    The bound for $B_+$ works analogously. 
\end{proof}

Based on the bound in~\Cref{lemma:Muckenhouptbound}, we prove \Cref{lemma:Hardyconditions} by lower bounding the value of $\kappa = \frac{2V'(\theta^\ast/2)}{\theta^\ast}$ based on the conditions required in \Cref{lemma:Hardyconditions}.

\begin{proof}[of \Cref{lemma:Hardyconditions}]
For $\Delta =F_n''(0)-\frac1{\beta} \leq -n^{-1/2}$, $V$ is log-concave with parameter $\frac{1}{\abs{\Delta}}$. In this case,
\begin{align*}
    \max\{B_-, B_+\}\leq \frac{1}{n\abs{\Delta}}.
\end{align*}

If $\abs{\Delta} \leq n^{-1/2}$, we have 
     \begin{align*}
         V''(\theta) &= -\frac{1}{\beta} + F_n''(\theta) = \Delta -F_n''(0) + F_n''(\theta) \geq - C \min\{\theta^2,1\}- n^{-1/2},\\
          V''(\theta) &= -\frac{1}{\beta} + F_n''(\theta) = \Delta -F_n''(0) + F_n''(\theta) \leq - c \min\{\theta^2,1\}+ n^{-1/2},\\
     \end{align*}
     Fix $\theta_c = \sqrt{\frac{2}{c}} n^{-1/4}$ such that $V''(\theta) \leq -n^{-1/2}$ for all $\theta \geq \theta_c$. Define
    \begin{align*}
        \bar{V}(\theta) \coloneqq \begin{cases}
            V(\theta_c) + (\theta-\theta_c)V'(\theta_c) + \frac{(\theta-\theta_c)^2}{2}V''(\theta_c), &\quad \theta \leq \theta_c,\\
            V(\theta), &\quad \text{otherwise.}
        \end{cases}
    \end{align*}
    By construction it holds that 
    \begin{align*}
        \|V - \bar{V}\|_\infty \leq \sup_{0 \leq \theta \leq \theta_c} \theta_c^2 \abs{V''(\theta)}  \leq  C \theta_c^4 + \theta_c^2 n^{-1/2} = \frac1n \lr{\frac{4C}{c^2} +\frac2c} 
    \end{align*}
    As $\bar{f}(\theta) \propto \exp\lr{n\bar{V}(\theta)}$ satisfies a Poincaré inequality with constant $ n^{-1/2} $, a standard Holley-Stroock argument yields Poincaré inequality for $f$ of the same order.
    
    Assume $\Delta \geq n^{-1/2}$ for the rest of the proof.
    The maximizer $\theta^\ast \geq 0$ is unique since $V'''<0$, which implies that $V'$ is concave, and $V'(0)=0$ by assumption.
    We lower bound $\kappa = \frac{2V'(\theta^\ast/2)}{\theta^\ast}$. 
    \begin{align*}
       V'(\theta ) = -\frac{\theta}{\beta} +F'(\theta) = \Delta \theta + \int_0^\theta \lr{F''(t)-F''(0)}\,d t
    \end{align*}
    Therefore, as $F''(t)-F''(0) \geq -Ct^2$, for every $\theta \geq 0$, it holds that
    \begin{align*}
        V'(\theta) \geq \Delta \theta  -\frac{C}{3}\theta^3.
    \end{align*}
     Let $\theta = \sqrt{\frac{3}{4C}\Delta} $. Then, $ V'(\theta) \geq \frac34 \Delta \theta.$ We will derive that $\theta \leq \frac{\theta^\ast}{2}$.
    By assumption on $F''(\theta)-F''(0)$, the maximizer of $V$ satisfies
    \begin{align*}
        \theta^\ast &= -\frac{1}{\Delta} \int_0^{\theta^\ast} \lr{F''(t)-F''(0)}\,dt \leq \frac{C}{\Delta} \int_0^{\theta^\ast} \min\{t^2,1\}\,dt ,\\
        \theta^\ast &= -\frac{1}{\Delta} \int_0^{\theta^\ast} \lr{F''(t)-F''(0)}\,dt \geq \frac{c}{\Delta} \int_0^{\theta^\ast} \min\{t^2,1\}\,dt .\\
    \end{align*}
    This implies
    \begin{align*}
        \sqrt{\frac{3\Delta}{C}}\leq \theta^\ast \leq\max\{1,\beta\} \sqrt{\frac{3\Delta}{c}}.
    \end{align*}
    The latter follows from the fact that $\theta^\ast = \beta F_n'(\theta^\ast)\leq \beta$.
    Hence, $\theta = \sqrt{\frac{3}{4C} \Delta} \leq \frac{\theta^\ast}{2}$.
    As $V'$ is concave, it holds that $V'(\theta^\ast/2) \geq \frac{V'(\theta)}{2}$, and therefore,
    \begin{align*}
        \frac{V'(\theta^\ast/2)}{\theta^\ast} \geq \frac{3}{8}\frac{ \Delta \theta}{\theta^\ast} \geq \frac{3}{16\max\{1,\beta\} }\sqrt{\frac{c}{C}} \Delta.
    \end{align*}
    Therefore, we conclude that
    \begin{align*}
        \kappa \geq \frac{3}{8\max\{1,\beta\} }\sqrt{\frac{c}{C}} \Delta.
    \end{align*}
\end{proof}

Next, we derive an equivalent to \Cref{lemma:Muckenhouptbound} for the measures defined in~\eqref{eq:modifiedpotential}.
\begin{proof}[of \Cref{lemma:Muckenhouptbound:ON}]
We first bound $B_-$ as before. 
The additional factor $(\theta/\theta')^{N-1}$ is at most one. Therefore,
\begin{align*}
    B_-&=\sup_{0<x<\theta^\ast}\int_0^x\int_x^{\theta^\ast}\lr{\frac{\theta}{\theta'}}^{N-1}e^{n(V_0(\theta)-V_0(\theta'))}\,d\theta'\,d\theta\\
    &\leq\sup_{0<x<\theta^\ast}\int_0^x\int_x^{\theta^\ast}e^{-n\kappa(\theta'-\theta)^2/4}\,d\theta'\,d\theta
    \leq\int_0^\infty t e^{-n\kappa t^2/4}\,dt=\frac{2}{n\kappa}.
\end{align*}

It remains to bound $B_+$. Although $V''\leq V_0''$ on $\R^+$, we cannot apply the previous right-sided log-concavity estimate directly. Instead, we use a similar double-integral argument as for $B_-$.

As before, for $\theta\geq\theta^\ast$,
\begin{align*}
    V_0''(\theta)\leq V_0''(\theta^\ast)\leq\frac{2(V_0'(\theta^\ast)-V_0'(\theta^\ast/2))}{\theta^\ast}=-\kappa.
\end{align*}
Since $V_0'(\theta^\ast)=0$, for $\theta'\geq\theta\geq\theta^\ast$ this gives
\begin{align*}
    V_0(\theta')-V_0(\theta)
    &\leq-\frac{\kappa}{2}\lr{(\theta'-\theta^\ast)^2-(\theta-\theta^\ast)^2} \leq-\frac{\kappa}{2}(\theta'-\theta)^2.
\end{align*}
Moreover,
\begin{align*}
    \lr{\frac{\theta'}{\theta}}^{N-1} =\lr{1+\frac{\theta'-\theta}{\theta}}^{N-1} \leq\lr{1+\frac{\theta'-\theta}{\theta^\ast}}^{N-1}.
\end{align*}
Consequently,
\begin{align*}
    B_+&=\sup_{x>\theta^\ast}\int_{\theta^\ast}^x\int_x^\infty
    \lr{\frac{\theta'}{\theta}}^{N-1}e^{n(V_0(\theta')-V_0(\theta))}\,d\theta'\,d\theta\\
    &\leq\sup_{x>\theta^\ast}\int_{\theta^\ast}^x\int_x^\infty\lr{1+\frac{\theta'-\theta}{\theta^\ast}}^{N-1}e^{-n\kappa(\theta'-\theta)^2/2}\,d\theta'\,d\theta\\
    &=\sup_{x>\theta^\ast}\int_0^\infty \min\{t, x- \theta^\ast\}\lr{1+\frac{t}{\theta^\ast}}^{N-1}e^{-n\kappa t^2/2}\,dt\\
    &\leq\int_0^\infty t\lr{1+\frac{t}{\theta^\ast}}^{N-1}e^{-n\kappa t^2/2}\,dt\\
    &=\frac1{n\kappa}\int_0^\infty t\lr{1+\frac{t}{\theta^\ast\sqrt{n\kappa}}}^{N-1}e^{-t^2/2}\,dt =\frac{K_N(\theta^\ast\sqrt{n\kappa})}{n\kappa}.
\end{align*}
The Poincaré bound follows from $C_f \leq 4\max\{B_-,B_+\}$. For $N=1$, $K_1(\theta^\ast\sqrt{n\kappa})=\int_0^\infty ue^{-u^2/2}\,du=1$.
\end{proof}

Similarly to \Cref{lemma:Hardyconditions}, we can derive an upper bound on the Poincar\'e constant for the measures defined in~\eqref{eq:modifiedpotential} under the same conditions as in \Cref{lemma:Hardyconditions}. The proof is based on the proof of \Cref{lemma:Hardyconditions}, combined with \Cref{lemma:Muckenhouptbound:ON}.
\begin{proof}[of \Cref{lemma:PoincarewithN}]
In the regime $\Delta\geq n^{-1/2}$, the estimates in the proof of \Cref{lemma:Hardyconditions} give
\begin{align*}
    (\theta^\ast)^2\geq\frac{3\Delta}{C},\qquad
     \kappa\geq c_0\Delta,\qquad c_0:=\frac{3}{8\max\{1,\beta\}}\sqrt{\frac cC}.
\end{align*}
Existence and uniqueness of the maximizer $\theta^\ast$ follow from $V_0'''<0$ and $V_0'(0)=0$.
Therefore,
\begin{align*}
    n\kappa(\theta^\ast)^2\geq\frac{3c_0}{C}n\Delta^2\geq\frac{3c_0}{C}.
\end{align*}
Thus $K_N(\theta^\ast \sqrt{n \kappa })$ is bounded independently of $n$, and \Cref{lemma:Muckenhouptbound:ON} yields $C_f\leq C'/(n\Delta)$.

The other two regimes follow by the same arguments as in \Cref{lemma:Hardyconditions}. If $\Delta\leq-n^{-1/2}$, then
\begin{align*}
    (\log f)''(\theta)=nV_0''(\theta)-\frac{N-1}{\theta^2}\leq-n|\Delta|.
\end{align*}

If $|\Delta|\leq n^{-1/2}$, we use the same quadratic approximation $\bar V_0$ of $V_0$, with cutoff $\theta_c=\sqrt{\frac{2}{c}} n^{-1/4}$ for sufficiently large $n$ and define
\begin{align*}
    \bar f(\theta)\propto\theta^{N-1}e^{n\bar V_0(\theta)}.
\end{align*}
Then  $\bar f$ is still log-concave with parameter $n^{1/2}$ and $\|V_0-\bar V_0\|_\infty\leq C_{c,C}/n$. Hence $\bar f$ has Poincaré constant at most $n^{-1/2}$, and a Holley-Stroock comparison gives the same order for $f$.

Consequently, the conclusion of \Cref{lemma:Hardyconditions} extends to $f(\theta)\propto\theta^{N-1}e^{nV_0(\theta)}$:
\begin{align*}
    C_f\leq C'\begin{cases}
        \dfrac{1}{n|\Delta|},&\Delta<-n^{-1/2},\\[4pt]
        \dfrac{1}{n^{1/2}},&|\Delta|\leq n^{-1/2},\\[4pt]
        \dfrac{1}{n\Delta},&\Delta>n^{-1/2}.
    \end{cases}
\end{align*}
Here $C'$ may depend on $N,c,C,\beta$, but not on $n$. For $N=1$, the radial factor disappears and the estimates reduce to those obtained before.
\end{proof}

For completeness we also give a proof of \Cref{lemma:LypunovPoincare}, based on the proofs in~\cite{bakrysimple2008} and \cite{cattiauxpoincare2013}.

\begin{proof}[of \Cref{lemma:LypunovPoincare}]
Let $\Omega = \bar H_k^+$.
    Without loss of generality assume that $\int_{K}f \,d \mu =0$, otherwise take $f - \frac{1}{\mu(K)}\int_{K}f \,d \mu$.
    By assumption, it holds that
    \begin{align*}
        \var_\mu(f) \leq \int_\Omega f^2 \,d \mu \leq \int_\Omega \frac{-L_AW}{\lambda W} f^2 \,d \mu +\lr{1+ \frac{b}{\lambda}} \int_K f^2\,d \mu .
    \end{align*}
    We bound each term separately.
    Integration by parts for the first term (first on compactly supported functions and then extended to smooth functions through $\frac{-L_AW}{ W} \geq -b$) yields
    \begin{align*}
         \int_\Omega \frac{-L_AW}{\lambda W} f^2 \,d \mu &= -\frac{1}{\lambda} \int_\Omega e^{-U}\lr{\operatorname{div}_H\lr{e^{U}A \nabla_H W}}\frac{f^2}{W}\,d \mu\\
         &= \frac{1}{\lambda}\int_\Omega  \ip{A \nabla_H W, \nabla_H \frac{f^2}{W}}\,d\mu - \frac{1}{\lambda} \int_{\partial \Omega} \frac{f^2}{W} \ip{\nu,A \nabla_HW} \frac{1}{Z}e^{U}\,d S\\
         &\leq \frac{1}{\lambda} \int_\Omega  \ip{A \nabla_H f, \nabla_H f}\,d\mu \\
         &\leq \frac{C}{\lambda} \int_\Omega \|\nabla_H f \|^2 \,d\mu,
    \end{align*}
    where we used the boundary assumption on $A \nabla_H W$ and completed the square.
    To bound the second term, we apply the Poincar\'e inequality on $K$ and obtain
    \begin{align*}
       \lr{1+\frac{b}{\lambda}} \int_K  f^2\,d \mu \leq C_K\lr{1+\frac{b}{\lambda}} \int_K \|\nabla_H f\|^2\,d \mu .
    \end{align*}
    Combining yields
    \begin{align*}
          \var_\mu(f) \leq \lr{\frac{C}{\lambda}+C_K \lr{1+\frac{b}{\lambda}}} \int_\Omega \|\nabla_H f\|^2\,d \mu = \lr{C_K + \frac{C+C_Kb}{\lambda}}\int_\Omega \|\nabla_H f\|^2\,d \mu .
    \end{align*}
\end{proof}

\section{Proof of~\Cref{lemma:globaldrop}}\label{sec:proofSK}
The goal of this section is to prove the quadratic drop of the free energy for the SK model, stated in~\Cref{lemma:globaldrop}.

We decompose the free energy into several terms:
\begin{align*}
    F_n(h) = F_n(h) - \bar F_n(h) + \bar F_n(h) - P_\eps(h) + P_\eps(h),
\end{align*}
where $\bar F_n(h) $ denotes the expected free energy over the disorder $W$ and $P_\eps(h)$ is the limiting free energy. 
The same decomposition applies to the derivatives.

We control the derivatives of $P_\eps$ in \Cref{lemma:negativeslope}. The error $\bar F_n(h) - P_\eps(h) $ vanishes in the limit $n \to \infty$ and is bounded in \Cref{lemma:finitevolume_comp}, based on an argument from~\cite{guerra2002quadratic}. The derivatives are controlled in \Cref{lemma:cavitymoments} and \Cref{lemma:negativeslope} respectively. The stochastic error term $F_n(h) - \bar F_n(h)$ and the derivatives are controlled by the variances in \Cref{lemma:varianceofderivatives} and \Cref{lemma:distancethirdderivative}.

We prove a local quadratic drop first, for a fixed $h_0>0$: With high probability over the disorder $W$, it holds
\begin{align}\label{eq:quadraticdroplocal:intro}
    \frac{h^2}{2} \leq \chi_n(0)-\chi_n(h) \leq \frac{3h^2}{2} \quad \forall \abs{h} \leq h_0
\end{align}
Establishing~\eqref{eq:quadraticdroplocal:intro} quantifies the quadratic decrease of $F_n''$ near $0$.
By symmetry, $\chi_n'(0)= 0$, and it suffices to bound $\chi_n''=F_n^{(4)}$ locally as follows.
\begin{lemma}\label{lemma:localdrop}
    There exists $h_0>0$, independent of $n$, such that
    \begin{align*}
        \PP_W\lr{-3 \leq F_n^{(4)}(h) \leq -1 \quad \forall \abs{h} \leq h_0} \to 1, \quad n \to \infty.
    \end{align*}
\end{lemma}
A proof follows from a Chebychev bound using \Cref{lemma:boundfourthderivativeexpectation}, \eqref{eq:boundonmiderivatives} and \Cref{lemma:varianceofderivatives}.
To prove \Cref{lemma:localdrop}, we introduce the following family
\begin{align}\label{eq:familiycavity}
    \mu_{n,\eps, h,\sigma}(x) \propto \exp\lr{\frac{\eps}{2}x^\top W x+ (h \mathbf{1}+\eta)^\top x},
\end{align}
where $\eta \sim \mathcal{N}(0,\sigma^2 I_{n \times n})$, independent of $W$. We study the objective
\begin{align*}
    m_i(h)= m_i^{n,\eps, h,\sigma}(h) \coloneqq \E_{\mu_{n,\eps, h,\sigma}}[X_i]
\end{align*}
and its derivatives. Note that $ m_i^{n,\eps, h,\sigma}$ is random in terms of $W$ and $\eta$. It holds that
\begin{align*}
    m_i^{n,\eps, h,\sigma}(h) = \tanh(h + \eta_i+ a_i(h)),
\end{align*}
where 
\begin{align*}
    a_i(h) \coloneqq \frac12 \log \lr{\frac{\sum_{u \in \{\pm 1\}^{n},u_i=1}\mu_{n,\eps, h,\sigma}(u)}{\sum_{u \in \{\pm 1\}^{n},u_i=-1}\mu_{n,\eps, h,\sigma}(u)}e^{-2(h+\eta_i)}} = \frac12 \log \lr{\frac{Z^{(i)}(h \1_{n-1}+\eta_{-i}+\eps W_{i,-i})}{Z^{(i)}(h \1_{n-1}+\eta_{-i}-\eps W_{i,-i})}}.
\end{align*}
Here, $Z^{(i)}(h \1_{n-1} + \eta_{-i} \pm \eps W_{i,-i})$ is the normalization constant of \eqref{eq:familiycavity}, when the $i$-th coordinate is removed and the external field is $h \1_{n-1} +\eta_{-i} \pm \eps W_{i,-i}$.
Define 
\begin{align*}
    m_j^{i,+} \coloneqq \E_{\mu_{n,\eps, h,\sigma}}[X_j \mid X_i= 1], \quad m_j^{i,-}\coloneqq \E_{\mu_{n,\eps, h,\sigma}}[X_j \mid X_i= -1].
\end{align*}

The bounds~\eqref{eq:globalboundsI} on $\chi_n(0)$ follows from first and second moment bounds:

\begin{lemma}\label{lemma:firstandsecondmoment}
For every $\eps<\frac14$
    \begin{align*}
        \E_W[\chi_n(0)]=1, &\quad \var_W(\chi_n(0)) \leq \frac{C\eps^2}{n}.
    \end{align*}
\end{lemma}

\begin{proof}
    Note that for $\sigma =0$, $a_i(0)=0$, and $m_i'(0) = 1+a_i'(0)$. It holds that $\E_W[a_i'(0)]=0$ and therefore,
    \begin{align*}
        \E_W[\chi_n(0)] = \frac1n \sum_{i=1}^n \E_W[m_i'(0)] = 1.
    \end{align*}
    The second statement follows from~\Cref{lemma:varianceofderivatives} with $k=2$. In particular, this is a consequence of the Gaussian Poincaré inequality and the boundedness of $\E_W\left[\abs{c_{ij}''(0)}^2\right]$, where $c_{ij} = \E_{\mu_{n, \eps, h, 0}}[X_i X_j]$. 
\end{proof}

We combine the bounds on $P_\eps'''$, $F_n'''-\bar F_n'''$ and $\bar F_n - P_\eps$ to finish the proof of~\Cref{lemma:globaldrop}.
\begin{proof}[of~\Cref{lemma:globaldrop}]
    The first statement follows from \Cref{lemma:firstandsecondmoment} where we establish
    \begin{align}
        \E_W[\chi_n(0)]=1, &\quad \var_W(\chi_n(0)) \leq \frac{C}{n}.
    \end{align}
    This gives $\frac12 \leq \chi_n(0) \leq 2$ with probability at least $1-\frac{C}{n}$.
    
    We will now establish $\chi_n'(h) <0$ for $h \geq h_0$; The negativity of  $\chi_n'(h)$ for $0 <h \leq h_0$ follows from \Cref{lemma:localdrop}.

    Let $q$ be the solution to $q = \E_Z \left[\tanh^2(h + \sqrt{q}\eps Z)\right]$, where $Z \sim \mathcal{N}(0,1)$. For this $q \in [0,1)$, define
    \begin{equation*}
        P_\eps(h) \coloneqq \E_Z \left[ \log\left(2 \cosh\lr{h + \sqrt{q}\eps Z}\right)\right] + \frac{\eps^2}{4}(1-q)^2. 
    \end{equation*}
    Lemma~\ref{lemma:finitevolume_comp} shows that $\bar{F}_n (h) \coloneqq \E_W\left[F_n (h)\right]$ converges uniformly to $P_\eps(h)$. In particular,
    \begin{align}
         \|\bar{F}_n -P_\eps\|_\infty \leq \frac{C}{n}
    \end{align}
    By \Cref{lemma:negativeslope}, it holds that 
    \begin{align}
         P_\eps'''(h) &\leq - ce^{-2h} \quad \forall h \geq h_0,\qquad \|P_\eps^{(6)}\|_\infty \leq C.
    \end{align}
    We will relate $F_n'''$ to $P_\eps'''$ through $\bar{F_n}'''$.
    The sixth derivative of $\bar{F}_n$ can be bounded via \Cref{lemma:cavitymoments}:
    \begin{align}
        \|\bar{F}_n^{(6)}\|_\infty \leq C.
    \end{align}

    For every $\delta>0$, it holds that
    \begin{align*}
        \|\bar{F}_n''' -P_\eps'''\|_\infty \leq C\lr{\delta^{-3} \|\bar{F}_n -P_\eps\|_\infty + \delta^3 \|\bar{F}_n^{(6)} -P_\eps^{(6)}\|_\infty} \leq C'\lr{\frac{\delta^{-3}}{n} + \delta^3}.
    \end{align*}
    Hence, with $\delta= n^{-1/6}$, we have $\|\bar{F}_n''' -P_\eps'''\|_\infty \leq C'n^{-1/2}$.
    Similarly, it holds that
    \begin{align*}
        \|\bar{F}_n^{(4)} -P_\eps^{(4)}\|_\infty \leq C\lr{\delta^{-4} \|\bar{F}_n -P_\eps\|_\infty + \delta^2 \|\bar{F}_n^{(6)} -P_\eps^{(6)}\|_\infty }\leq C' n ^{-1/3}.
    \end{align*}
    Hence, we established uniform convergence $\bar{F}_n^{(4)} \to P_\eps^{(4)}$ and $\bar{F}_n''' \to P_\eps'''$.
    
    In \Cref{lemma:bound3and4} it is established that
    \begin{align}
           \E_W\abs{F_n^{(4)}(h) + 2 F_n'''(h)} \leq Ce^{-4h}.
    \end{align}
    In particular, $\abs{\bar F_n^{(4)}(h) + 2 \bar F_n'''(h)} \leq Ce^{-4h}$.
    This yields
    \begin{align*}
       \abs{ \frac{\partial}{\partial h} \lr{e^{2h} \bar F_n'''(h)}} \leq Ce^{-2h}
    \end{align*}
    and by uniform convergence of both $\bar F_n'''$ and $\bar F_n^{(4)}$ to $P_\eps'''$ and $P_\eps^{(4)}$ respectively, we have
    \begin{align*}
         \abs{ \frac{\partial}{\partial h} \lr{e^{2h} P_\eps'''(h)}} \leq Ce^{-2h}.
    \end{align*}
    Therefore we obtain uniform convergence 
    \begin{align*}
        \sup_{h \geq h_0} e^{2h} \abs{\bar F_n'''(h)-P_\eps'''(h)} \leq \inf_{H \geq h_0} \lr{e^{2H} \|\bar F_n'''(h)-P_\eps'''(h)\|_\infty + Ce^{-2H}} \to 0, \quad \text{ as } n \to \infty,
    \end{align*}
    by taking $H \asymp \frac18\log(n)$.
    In particular, it holds that $\bar{F}_n'''(h) < -\frac{c}{2}e^{-2h}$ for every $h \geq h_0$.

    It remains to relate $F_n$ to $\bar F_n$.
    Let $U_n(h) \coloneqq e^{2h} \lr{F_n'''(h)-\bar{F}_n'''(h)}$. \Cref{lemma:distancethirdderivative} gives
    \begin{align*}
        \PP_W \left(\sup_{h \geq h_0} \abs{U_n(h)} \geq \frac{c}{8}\right) \leq \frac{C}{n}.
    \end{align*}
    Therefore, with probability at least $1-\frac{C}{n}$,
    \begin{align}\label{eq:negativederivative}
        \chi_n'(h) = F_n'''(h) \leq -\frac{c}{8}e^{-2h} <0 \quad \forall h \geq h_0.
    \end{align}

    The final bound~\eqref{eq:quadraticdrop} follows from \Cref{lemma:localdrop} and~\eqref{eq:negativederivative}.
\end{proof}
\begin{lemma}\label{lemma:cavitymoments}
    For $r=1,2,3,4,5$, there exist constants $C_r$ such that for $\eps_0 < 1/\pi$
    \begin{align*}
        \sup_{n, \sigma, h, 0 \leq \eps < \eps_0} \E_W\left[\abs{m_i^{(r)}}^{10/r}\right] \leq C_r.
    \end{align*}
In particular,
    \begin{align*}
        \|\bar{F}_n^{(6)}\|_\infty \leq C_5^{1/2}.
    \end{align*}
\end{lemma}

\begin{proof}
We start with a cavity method for bounding
\begin{align*}
    S_{r,n} \coloneqq \sup_{h, \sigma, i \in [n], \eps }\E_{W, \eta}\left[\abs{m_i^{(r)}(h)}^{p_r}\right]^{1/p_r}, \quad T_{r,n} \coloneqq \sup_{h, \sigma, i \in [n], \eps }\E_{W, \eta}\left[\abs{a_i^{(r)}(h)}^{p_r}\right] ^{1/p_r}
\end{align*}
for $p_r = 10/r$.

Note that for $\tilde W = \sqrt{n} W$, $ \tilde W_{ij}$ is standard Gaussian and
\begin{align*}
    \frac{\partial a_i(h)}{\partial \tilde W_{ij}} &= \frac{\eps}{2\sqrt{n}} \lr{m_j^{i,+}(h)+m_j^{i,-}(h)}\\
    \frac{\partial a_i^{(r)}(h)}{\partial \tilde W_{ij}} &= \frac{\eps}{2\sqrt{n}} \lr{(m_j^{i,+})^{(r)}(h)+(m_j^{i,-})^{(r)}(h)}
\end{align*}
Therefore, the Gaussian $L^p$ inequality gives
\begin{align*}
    \E_{W, \eta}\left[\abs{a_i^{(r)}(h)}^{p_r}\right]^{1/p_r} &\leq a_{p_r} \frac{\eps}{\sqrt{n}} \E_{W, \eta}\left[ \lr{\sum_{j \neq i} \lr{\frac{(m_j^{i,+})^{(r)}(h)+(m_j^{i,-})^{(r)}(h)}{2}}^2 }^{p_r/2}\right]^{1/p_r}\\
    &\leq a_{p_r}\frac{\eps}{\sqrt{n}}  \lr{\sum_{j \neq i} \lr{ \E_W\left[\abs{\frac{(m_j^{i,+})^{(r)}(h)+(m_j^{i,-})^{(r)}(h)}{2}}^{ p_r}\right]^{2/p_r}} }^{1/2}
\end{align*}
with $a_p \leq \pi$ for $p \leq 10$. The last inequality follows from Minkowski's inequality for $p_r \geq 2$, i.e. $r \leq 5$.

As $m_{j}^{i,+}$ is the expectation in an $n-1$-dimensional cavity model with $\eps \sqrt{\frac{n-1}{n}}$ and variance $\sigma^2 + \frac{\eps^2}{n}$, it follows for $r \leq 5$
\begin{align*}
    T_{r,n} \leq a_{p_r}\eps_0 \sqrt{\frac{n-1}{n}} S_{r,n-1} \leq a_{p_r}\eps_0 S_{r,n-1} ,
\end{align*}
with $a_{p_r} \leq \pi $.

Let $r =1$. By $m_i(h) = \tanh(h+ \eta_i + a_i(h))$, we have
\begin{align*}
    m_i'(h) = \lr{1-\tanh^2(h+ \eta_i + a_i(h))}(1+a_i'(h)).
\end{align*}
Therefore, there exists $\rho<1$
\begin{align*}
    S_{1,n} \leq 1+T_{1,n} \leq 1 + \rho S_{1,n-1} \implies S_{1,n} \leq C_1 \quad \forall n\geq 1.
\end{align*}
The proof proceeds by induction on $r$. Let $S_{r-1,n} \leq C_{r-1}$. Note that
\begin{align}
    m_i^{(r)}(h) &= \tanh'(h+ \eta_i + a_i(h))a_i^{(r)}(h) + R_{i,r-1},\\
     \abs{R_{i,r-1}} &\leq C \sup_{b_k \in \NN_0: \sum_{k=1}^{r-1} kb_k =r}{\abs{1+a_i'}^{b_1}\prod_{k=2}^{r-1} \abs{ a_i^{(k)}}^{b_k}}. \label{eq:remainderterm}
\end{align}
Here, let $q_i = \frac{10}{ib_i}$, for $b_i \neq 0$.

We apply the general Hölder inequality, which holds for $p \geq 1$ and $\frac{1}{p}= \sum_{i=1}^r \frac1{q_i}$:
\begin{align*}
    \left\|\prod_{i=1}^r X_i\right\|_p \leq  \prod_{i=1}^r \left\|X_i\right\|_{q_i} 
\end{align*}
This yields a bound on $R_{i,r-1}$, using the induction hypothesis:
\begin{align*}
    \E_{W, \eta}\left[\abs{R_{i,r-1}}^{p_r}\right]^{1/p_r}&\leq C \sup_{b_k \in \NN_0: \sum_{k=1}^{r-1} kb_k =r}{\E_W\left[\abs{1+a_i'}^{p_1}\right]^{b_1/p_1}\prod_{k=2}^{r-1} \E_W\left[ \abs{ a_i^{(k)}}^{p_k}\right]^{b_k/p_k}}\\
    &\leq C' \sup_{b_k \in \NN_0: \sum_{k=1}^{r-1} kb_k =r} \prod_{k=1}^{r-1} C_k^{b_k} \leq D_{r}<\infty,
\end{align*}
for a constant $D_r$ independent of $n$.
Therefore, we conclude, 
\begin{align*}
    S_{r,n} \leq T_{r,n} + D_r \leq \rho S_{r,n-1} + D_r \implies S_{r,n} \leq C_r \quad \forall n \geq 1.
\end{align*}

    The final statement follows because
        \begin{align*}
        \|\bar{F}_n^{(6)}\|_\infty&= \|\E_W[F_n^{(6)}]\|_\infty \\
        &\leq \sup_h \E_W \left[\abs{F_n^{(6)}(h)}\right]\\
        &= \frac1n \sup_h \E_W \left[\abs{\sum_{i=1}^n m_i^{(5)}(h)}\right]\\
        &\leq \frac1n \sum_{i=1}^n \sup_h \E_W \left[\abs{ m_i^{(5)}(h)}^2\right]^\frac{1}{2} \leq C_5^{1/2}.
    \end{align*}
\end{proof}

\begin{lemma}\label{lemma:boundfourthderivativeexpectation}
    It holds that
    \begin{align*}
       \bar F_n^{(4)}(0) \in [-\frac{12}5, -2].
    \end{align*}
\end{lemma}
\begin{proof}
    We derive a sharper bound for the first derivative than in~\Cref{lemma:cavitymoments}, using second moments:
    As
    \begin{align*}
        \bar F_n^{(4)}(0) = \frac{1}{n} \sum_{i=1}^n \E_W\left[m_i'''(0)\right] = \frac{1}{n}\sum_{i=1}^n  \E_W\left[-2\lr{1+a_i'(0)}^3+ a_i'''(0)\right]= \frac{-2}n \sum_{i=1}^n \lr{1+ \E_W\left[3\lr{a_i'(0)}^2\right]},  
    \end{align*}
    we have $  \bar F_n^{(4)}(0) \leq -2$ and we aim to upper bound $\E_W\left[\lr{a_i'(0)}^2\right]$.
    Define
    \begin{align*}
        V_n \coloneqq \sup_{i, \sigma, h, 0 \leq \eps \leq 1/4} \E_W\left[\abs{m_i'(h)}^2\right].
    \end{align*}
    Analogously to the previous proof, we can bound $V_n \leq \E_W\left[\lr{1 + a_i'(h)}^2\right]= 1+ \E_W\left[\lr{a_i'(h)}^2\right]$ and by the Gaussian Poincaré inequality,
    \begin{align*}
        \E_W\left[\lr{a_i'(h)}^2\right] \leq \eps^2 \frac{n-1}{n} V_{n-1} 
    \end{align*}
    As $V_{1} \leq 1$ and $\eps \leq \frac14$, this yields 
    \begin{align*}
        V_n \leq \frac{1}{1-\frac1{16}} \quad \forall n \in \NN, \quad \E_W\left[\lr{a_i'(h)}^2\right] \leq \frac{1}{15}.
    \end{align*}
    As $\eps < \frac14$, $\frac{\eps^2}{1-\eps^2} \leq \frac{1}{15}$, it holds that $\bar F_n^{(4)}(0) \geq -2 -6\frac{1}{15}= -\frac{12}{5} $.
\end{proof}

\begin{lemma}\label{lemma:varianceofderivatives}
There exists a constant $C>0$ such that for every $h \in \R$, $0 \leq \eps \leq 1/4$, $k \in [5]$ and $n \in \NN$,
    \begin{align*}
        \var\lr{F_n^{(k)}(h)} \leq C\frac{\eps^2}{n}.
    \end{align*}
\end{lemma}
\begin{proof}
We control the variance of $F_n^{(k)}(h)$ by the Gaussian Poincaré inequality. For this, note that
\begin{align}\label{eq:GaussianderivativeofFk}
    \frac{\partial }{\partial \tilde W_{ij}} F_n^{(k)}(h) = \frac{\eps}{n \sqrt{n}} c_{ij}^{(k)}(h)
\end{align}
where
\begin{align}
    c_{ij}(h) &= \E_{\mu_{\eps W,h}}\left[X_i X_j\right] = \E_{\mu_{\eps W, h}}[X_j \mid X_i = 1] \PP_{\mu_{\eps W, h}}[X_i=1] - \E_{\mu_{\eps W, h}}[X_j \mid X_i = -1] \PP_{\mu_{\eps W, h}}[X_i=-1]\nonumber\\
    &= m_{j}^{i,+}(h) \frac{1+m_i(h)}{2} - m_{j}^{i,-}(h) \frac{1-m_i(h)}{2} \label{eq:rewritecij}.
\end{align}
We establish a uniform bound on $\E_W\left[\abs{c_{i,j}^{(k)}}^2\right]$ for $k =1,2,3,4,5$.

By~\eqref{eq:rewritecij}, $c_{ij}^{(k)}$ consists of a finite sum of terms of 
\begin{align*}
    m_i^{(a)}(m_j^{i,+})^{(b)}, \quad  m_i^{(a)}(m_j^{i,-})^{(b)}, \qquad a+b \leq k.
\end{align*}
Let $\|\cdot\|_{L^p} = \E_W\left[\abs{\cdot}^p\right]^{1/p}$.
Hölder implies $\|m_i^{(a)}(m_j^{i,\pm})^{(b)}\|_{L^{10/k}} \leq \|m_i^{(a)}\|_{L^{10/a}}\|(m_j^{i,\pm})^{(b)}\|_{L^{10/b}}$ and by Lemma~\ref{lemma:cavitymoments}, all norms are bounded. In particular, as $k \leq 5$, $\|m_i^{(a)}(m_j^{i,\pm})^{(b)}\|_{L^{2}}$ is bounded. Hence, there exists a constant $C >0$ such that
\begin{align}\label{eq:boundderivativeofc}
    \E_W\left[\abs{c_{ij}^{(k)}}^2\right] \leq C
\end{align}
Gaussian Poincaré gives
\begin{align*}
    \var\lr{F_n^{(k)}(h)} \leq \frac{\eps^2}{n^3} \sum_{i < j} \E_W\left[\abs{c_{ij}^{(k)}(h)}^2\right]  \leq \frac{C \eps^2}{n}.
\end{align*}
\end{proof}

We are ready to prove \Cref{lemma:localdrop}.
\begin{proof}[of \Cref{lemma:localdrop}]
Let $\|\cdot \|_{L^2}$ denote the Gaussian $L^2$-norm, where the randomness is over $W$. For $0 \leq h \leq h_0$, we have
    \begin{align*}
        \left\|\sup_{0 \leq h \leq h_0} \abs{F_n^{(4)}(h) - \bar F_n^{(4)}(h)}\right\|_2  &\leq  \left\|F_n^{(4)}(0) - \bar F_n^{(4)}(0)\right\|_2 + \int_0^{h_0} \left\|F_n^{(5)}(u) - \bar F_n^{(5)}(u)\right\|_2 \, du\\
        &= \var_W(F_n^{(4)}(0))^{1/2} + \int_0^{h_0} \var_W (F_n^{(5)}(u) )^{1/2}\, du \leq \lr{1+h_0}C\frac{\eps}{\sqrt{n}}.
    \end{align*}
    By symmetry, we have 
    \begin{align*}
        \left\|\sup_{\abs{h} \leq h_0}\abs{F_n^{(4)}(h) - \bar F_n^{(4)}(h)}\right\|_2  \leq \lr{1+h_0}C\frac{\eps}{\sqrt{n}}.
    \end{align*}
    \Cref{lemma:boundfourthderivativeexpectation} and \Cref{lemma:cavitymoments} imply for $\abs{h} \leq h_0$  
    \begin{align*}
        \abs{\bar F_n^{(4)}(h) - \bar F_n^{(4)}(0)} \leq h_0 \| \bar F_n^{(5)}\|_\infty \leq  h_0 C_4^{2/5}.
    \end{align*}
    Choose $h_0 \coloneqq \frac{2}{5C_4^{2/5}}$. Then, Chebyshev's inequality gives
    \begin{align*}
        \PP\lr{-3 \leq F_n^{(4)}(h) \leq -1 \quad \forall \abs{h} \leq h_0} &\geq \PP\lr{\sup_{\abs{h} \leq h_0}\abs{F_n^{(4)}(h)- \bar F_n^{(4)}(h)} \leq \frac{1}{5}} \\
        &\geq 1-\frac{  \left\|\sup_{\abs{h} \leq h_0}\abs{F_n^{(4)}(h) - \bar F_n^{(4)}(h)}\right\|_2^2}{1/25} \\
        &\geq 1-\lr{1+h_0}^2C^2\frac{25 \eps^2}{n} \to 1, \quad \text{ as } n \to \infty.
    \end{align*}
\end{proof}

\begin{lemma}\label{lemma:bound3and4}
For $ k=3,4$, there exists a constant $C_{k}>0$ such that 
\begin{align*}
    \E_{W}\left[\abs{m_i^{(k)}(h) + 2m_i^{(k-1)}(h)}^2\right] \leq C_{k}^2e^{-8h} 
\end{align*}
In particular,
    \begin{align*}
         \E_W\abs{F_n^{(4)}(h) + 2 F_n'''(h)} \leq C_{3}e^{-4h}.
    \end{align*}
\end{lemma}
\begin{proof}
Consider the family defined in~\eqref{eq:familiycavity} with $\sigma \leq s$ with any fixed $s<\infty$ and $0 \leq \eps \leq 1/4$.
    We sharpen the inequalities from Lemma~\ref{lemma:cavitymoments}. The Gaussian $L^p$ inequality for $p \geq 2$ and Lemma~\ref{lemma:cavitymoments} yield 
    \begin{align}\label{eq:boundsonai}
   \sup_{i,n,\sigma} \E_W \left[\abs{a_i(h)}^{p}\right]^{1/p} \leq C \eps \sqrt{p},\quad 
         \sup_{i,n,\sigma}\E_W \left[\abs{a_i^{(r)}(h)}^{10/r}\right]^{r/10} \leq C_r \eps .
    \end{align}
    Let $\phi(x)=\tanh(x)$. As $\phi^{(r)}(x) \leq Ce^{-2x}$ for $r \geq 1$, Hölder implies for each $\sigma \leq1/4$
    \begin{align*}
        &\sup_{i,n}\E_{W, \eta}\left[\abs{m_i^{(r)}(h)}^{9/r}\right]^{r/9} \\
        &\quad = \sup_{ i,n}\E_{W, \eta}\left[\abs{ \phi'(h + \eta_i+a_i(h))a_i^{(r)} + R_{i,r-1}}^{9/r}\right]^{r/9}  \\
        &\quad \leq C_r' \sup_{i,n, b_1,\dots, b_r}\E_{W, \eta}\left[ \abs{\prod_{l=1}^{r}(h^{(l)}+a_i^{(l)}(h))^{b_l}}^{10/r}\right]^{r/10} \E_{W,\eta}\left[ \abs{e^{-2(h+\eta_i+a_i(h))}}^{90/r}\right]^{r/90} \\
        &\quad \leq C_r' \sup_{b_1,\dots, b_r}\prod_{l=1}^{r}\sup_{i,n}\E_{W, \eta}\left[\abs{(h^{(l)}+a_i^{(l)}(h))}^{10 /l}\right]^{b_l l/10} \E_{W,\eta}\left[ \abs{e^{-2(h+\eta_i+a_i(h))}}^{90/r}\right]^{r/90} .
    \end{align*}
    where $R_{i,r-1}$ is defined as in~\eqref{eq:remainderterm} and is a sum of products containing $\phi^{(k)}(h+\eta_i+a_i(h))$ and $(a_i^{(l)}(h))^{b_l}$ with $1 \leq \sum_{l}lb_l \leq r$ and $1 \leq l\leq r$. The constant $C_r'$ comes from taking a finite sum and bounding by the worst case.

    As $\eta_i$ is Gaussian with variance $\sigma^2$ and $a_i(h)$ has bounded moments for $p \geq 2$, we know that $$ \E_{W,\eta}\left[{e^{-180(h+\eta_i+a_i(h))/r}}\right]^{r/90} \leq C_r(\sigma,\eps)e^{-2h},$$ where $C_r(s, \eps)$ grows in $s$ and $\eps$ and is independent of $h$. 
    Therefore, there exists a constant $C>0$ such that for all $r =1,2,3,4$
    \begin{align}\label{eq:boundonmiderivatives}
        \sup_{i,n}\E_{W, \eta}\left[\abs{m_i^{(r)}(h)}^{9/r}\right]^{r/9} \leq C(s,\eps) e^{-2h}.
    \end{align}
    Therefore, by the Gaussian $L^p$ inequality, it holds for $\sigma' \leq  \sqrt{\sigma^2 + \eps^2} \leq \sqrt{\sigma^2 + \frac{1}{16}}=s'  $
    \begin{align}\label{eq:boundin9rnorm}
        \sup_{i,n}\E_W \left[\abs{a_i^{(r)}(h)}^{9/r}\right]^{r/9} &\leq C \eps  \sup_{i,n,\sigma' \leq s'} \E_{W, \eta}\left[\abs{m_i^{(r)}(h)}^{9/r}\right]^{r/9} \leq C \eps C(s',\eps)e^{-2h}
    \end{align}
    Now, for $k=3,4$ we have
    \begin{align*}
        &\E_W \left[\abs{\lr{\frac{\partial^k}{\partial h^k} + 2\frac{\partial^{k-1}}{\partial h^{k-1}}}\phi(h + a_i(h))}^{2}\right]^{1/2}
        \\
        &\leq  \E_W \left[\abs{\phi^{(k)}(h + a_i(h)) +2\phi^{(k-1)}(h+a_i(h))}^{2}\right]^{1/2} + \E_W \left[\abs{R_{i,k}+2R_{i,k-1}}^2\right]^{1/2}\\
    \end{align*}
    Since $\abs{\phi^{(k)}(x)+2\phi^{(k-1)}(x)}\leq Ce^{-4x}$, and $R_{i,k}$, $R_{i,k-1}$ both contain derivatives of $a_i(h)$ of order between $1$ and $k$ in each summand, we apply~\eqref{eq:boundin9rnorm} to these terms, and classical Hölder to the terms $\phi^{(k)}(x)+2\phi^{(k-1)}(x)$:
        \begin{align*}
        &\E_W \left[\abs{\lr{\frac{\partial^k}{\partial h^k} +2\frac{\partial^{k-1}}{\partial h^{k-1}}} \phi(h+a_i(h))}^{2}\right]^{1/2}\\
        &\leq C_1e^{-4h}\E_W\left[e^{-8a_i(h)}\right]^{1/2}\\
        &\quad+C_2\max_b \E_W\left[\abs{\prod_{l=1}^k \lr{a_i^{(l)}(h)}^{b_l}}^{9/k}\right]^{k/9} \E_W\left[e^{18(-2h-2a_i(h))/(9-2k)}\right]^{(9-2k)/18}\\
        &\leq C_ke^{-4h},\qquad h\geq0,
    \end{align*}
    where the maximum is over $b\in\mathbb N_0^k$ satisfying
    $1\leq\sum_{l=1}^k lb_l\leq k$.
    
    The bound on $F_n^{(4)}+ 2 F_n'''$ follows from the fact that $F_n' = \frac1n \sum_{i=1}^n m_i$.
\end{proof}

\begin{lemma}\label{lemma:distancethirdderivative}
Let $U_n(h)= e^{2h}\lr{F_n'''(h)-\bar F_n'''(h)}$. Then, there exist constants $c,C>0$ such that
        \begin{align*}
        \PP_W \left(\sup_{h \geq h_0} \abs{U_n(h)} \geq \frac{c}{8}\right) \leq \frac{C}{n}.
    \end{align*}
\end{lemma}

\begin{proof}
    We sharpen the inequalities from \Cref{lemma:varianceofderivatives}. Recall from~\eqref{eq:GaussianderivativeofFk} and~\eqref{eq:rewritecij}
    \begin{align*}
        \frac{\partial }{\partial \tilde W_{ij}} F_n^{(k)}(h) = \frac{\eps}{n \sqrt{n}} c_{ij}^{(k)}(h), \quad c_{ij}(h) = m_{j}^{i,+}(h) \frac{1+m_i(h)}{2} - m_{j}^{i,-}(h) \frac{1-m_i(h)}{2}.
    \end{align*}
    It is sufficient to bound $\E_W\left[U_n^2(h)\right] \leq C/n$  and $\E_W\left[(U_n'(h))^2\right] \leq Ce^{-4h}/n$. The fundamental Theorem of Calculus and Markov's inequality then finish the proof. By the Gaussian Poincaré inequality, we have 
    \begin{align*}
        \E_W\left[\abs{U_n(h)}^2\right]^{1/2} &\leq \frac{C \eps}{n\sqrt{n}}  e^{2h} \E_W\left[\sum_{i<j}\lr{c_{ij}^{(3)}(h)}^2\right]^{1/2},
        \\
        \E_W\left[\abs{U_n'(h)}^2\right]^{1/2} &\leq \frac{C \eps}{n\sqrt{n}}  e^{2h} \E_W\left[\sum_{i<j}\lr{c_{ij}^{(4)}(h)+2c_{ij}'''(h)}^2\right]^{1/2}.
    \end{align*}
    Recall that $c_{ij}^{(k)}$ consists of a finite sum of terms of $m_i^{(a)}(m_j^{i,+})^{(b)}$ and $m_i^{(a)}(m_j^{i,-})^{(b)}$, when $a+b \leq k$. 
    Hence, applying~\eqref{eq:boundonmiderivatives}, \eqref{eq:boundin9rnorm} and $\abs{\tanh^{(4)}(x) +2\tanh'''(x)} \leq Ce^{-4x}$ yields
    \begin{align*}
        \E_W\left[\lr{c_{ij}^{(4)}(h)+2c_{ij}{'''}(h)}^2\right] \leq Ce^{-8h}.
    \end{align*}
    This is because terms in which both magnetization factors are differentiated are bounded by $Ce^{-4h}$ using Hölder and the weighted derivative estimates, since each factor contributes $e^{-2h}$. Terms with all derivatives on one factor are first grouped into $m^{(4)}+2m'''$ and controlled by the single-site cancellation estimate, including its cavity-model version, while the undifferentiated factor is bounded by 1.
    Therefore,
    \begin{align*}
        \E_W\left[\abs{U_n(h)}^2\right]^{1/2} \leq \frac{C}{\sqrt{n}}, \quad \E_W\left[\abs{U_n'(h)}^2\right]^{1/2} \leq \frac{C}{\sqrt{n}}e^{-2h}
    \end{align*}
    and
    \begin{align*}
        \E_W\left[\sup_{h \geq h_0} \abs{U_n(h)}^2\right]^{1/2} \leq \E_W\left[ \abs{U_n(h_0)}^2\right]^{1/2} + \int_{h_0}^\infty \E_W\left[\abs{U_n'(h)}^2\right]^{1/2} dh \leq C/\sqrt{n}.
    \end{align*}
    An application of Markov's inequality yields the result.
\end{proof}

\begin{lemma}\label{lemma:finitevolume_comp}
    It holds uniformly over $n \geq 1$ and $h \in \R$ that for $0 \leq \eps < \frac1{\sqrt{2}}$ there exists a constant $C>0$ such that
    \begin{align*}
        0 \leq  P_\eps(h)-\E_W\left[F_n (h)\right] \leq C/n.
    \end{align*}
\end{lemma}

\begin{proof}
    This follows from an interpolation introduced by Guerra and Toninelli~\cite{guerra2002quadratic}. For $0 \leq \gamma \leq \eps^2$, define for $x \in \{\pm 1\}^n$
    \begin{align*}
        H_{\gamma}^{W,Z,h}(x) \coloneqq \frac{\sqrt{\gamma}}{2} x^\top W x + (h \1_n + \sqrt{(\eps^2-\gamma)q(h)}Z)^\top x,
    \end{align*}
    where $Z \sim \mathcal{N}(0,I)$ is drawn independently of $W$. Consider the random measures 
    \begin{align*}
        \mu_{W,Z, h}^{\gamma}(x) \propto \exp\lr{H_{\gamma}^{W,Z,h}(x)}
    \end{align*}
    and the quenched free energies
    \begin{align*}
        \bar F_n(\gamma,h) \coloneqq \frac1n \E_{W,Z} \left[\log\lr{\sum_{x \in \{\pm1\}^n} \exp\lr{H_{\gamma}^{W,Z,h}(x)}}\right].
    \end{align*}
    It holds that
    \begin{align*}
        \bar F_n(0,h) = \E_{\tilde Z} \left[ \log\left(2 \cosh\lr{h + \sqrt{q}\eps \tilde Z}\right)\right], \tilde Z \sim \mathcal{N}(0,1), \quad \bar F_n(\eps^2,h) = \bar F_n(h).
    \end{align*}
    If we define $d_n(\gamma,h) \coloneqq \bar F_n(0,h) - \bar F_n(\gamma,h) + \frac{\gamma}{4}(1-q(h))^2$, we have for all $h \in \R$
    \begin{align*}
        d_n(\eps^2,h) =P_\eps(h) -  \bar F_n(h) , \quad d_n(0,h) = 0.
    \end{align*}
    Therefore, it suffices to bound the growth of $d_n(\gamma,h)$ for $0 \leq \gamma \leq \eps^2<\frac12$ uniformly in $h$.
    Equation 13 in~\cite{guerra2002quadratic} gives by applying Gaussian integration by parts
    \begin{align*}
        \frac{\partial}{\partial \gamma} d_n(\gamma,h) = \frac14 \E_{W,Z} \left[ \E_{X,X' \sim \mu_{W,Z, h}^{\gamma}}\left[\lr{\frac{1}{n} \sum_{i=1}^n X_iX_i' -q(h)}^2\right]\right],
    \end{align*}
    where $X,X' \sim \mu_{W,Z, h}^{\gamma}$ are drawn independently.
    Guerra and Toninelli~\cite{guerra2002quadratic} prove for $\gamma \leq \frac12$ 
    \begin{align*}
        \frac{\partial}{\partial \gamma} d_n(\gamma,h) \leq \frac{1}{1/2-\gamma} \lr{B_n+d_n(\gamma,h)},
    \end{align*}
    where $B_n$ is defined (cf.~\cite{guerra2002quadratic}, Equation 28) uniformly over all $h$ as
    \begin{align}\label{eq:definitionBn}
        B_n \coloneqq  \frac{1}{2n}\sup_{h \in \R} \E_{Z} \left[\log\lr{\E_{X,X' \sim \mu_{W,Z, h}^{0}}\left[\exp\lr{\frac14 T_n^2(X,X')}\right]}\right],
    \end{align}
    where $T_n(X,X') \coloneqq \frac{1}{\sqrt{n}} \sum_{i=1}^n \lr{X_iX_i'-q(h)}$.
    Since integration yields $d_n(\eps^2,h) \leq \frac{B_n}{1/2-\eps^2}$, it suffices to bound $B_n \leq C/n$. 
    Note that $X_i X_i' \in [-1,1]$ for every $i \in [n]$, they are mutually independent from $X_j X_j'$, conditioned on $Z$, for all $j \neq i$. As $q(h) = \E_{Z}\left[\E_{X,X' \sim \mu_{W,Z, h}^{0}}\left[X_iX_i'\right]\right]$, we have for every $ \lambda \in \R$
    \begin{align*}
        \E_Z\left[\E_{X,X' \sim \mu_{W,Z, h}^{0}}\left[\exp\lr{\lambda T_n(X,X')}\right]\right] &= \E_Z\left[\prod_{i=1}^n  \E_{X,X' \sim \mu_{W,Z, h}^{0}}\left[\exp\lr{\lambda \frac{X_iX_i'-q(h)}{\sqrt{n}}} \bigg\vert Z_i\right] \right] \\
        &= \prod_{i=1}^n \E_{Z_i}\left[  \E_{X_i,X_i' \sim \mu_{W,Z, h}^{0}}\left[\exp\lr{\lambda \frac{X_iX_i'-q(h)}{\sqrt{n}}} \bigg\vert Z_i\right] \right] \\
        &= \prod_{i=1}^n \E_{Z_i, X_i,X_i'} \left[\exp\lr{\lambda \frac{X_iX_i'-q(h)}{\sqrt{n}}} \right] \\
        &\leq \prod_{i=1}^n \E_{Z_i, X_i,X_i'} \left[\exp\lr{ \frac{\lambda^2}{2n}}\right]\\
        &= \exp\lr{ \frac{\lambda^2}{2}}.
    \end{align*}
    Moreover, for $Z' \sim \mathcal{N}(0,1)$ independent of $Z$, it holds by the tower property
    \begin{align*}
        \E_Z\left[\E_{X,X' \sim \mu_{W,Z, h}^{0}}\left[\exp\lr{\frac14 T_n(X,X')^2}\right]\right] 
        &= \E_{Z,Z'}\left[\E_{X,X' \sim \mu_{W,Z, h}^{0}}\left[\exp\lr{\frac{Z'}{\sqrt{2}} T_n(X,X')}\right]\right] \\
        &\leq  \E_{Z'}\left[\exp\lr{\frac{(Z')^2}{4} }\right] = \sqrt{2}.
    \end{align*}
    Now, apply Jensen's inequality to~\eqref{eq:definitionBn} to obtain
    \begin{align*}
        B_n \leq \frac1{2n} \sup_{h \in \R}\log\lr{\E_Z\left[\E_{X,X' \sim \mu_{W,Z, h}^{0}}\left[\exp\lr{\frac14 T_n(X,X')^2}\right]\right] } \leq \frac{\log(2)}{4n}.
    \end{align*}
\end{proof}

We use the following bound on the slope of the limiting susceptibility:
\begin{lemma}\label{lemma:negativeslope}
    Let $h_0>0$ be fixed. There exists a constant $c>0$ such that for all $0 \leq \eps \leq \frac14$
    \begin{align*}
        -\frac1c e^{-2h} \leq P_\eps'''(h) \leq -c e^{-2h} \quad \forall h \geq h_0>0.
    \end{align*}
    and all derivatives $P_\eps^{(k)}$ are bounded on $\R$ for $1 \leq k \leq 6$.
\end{lemma}
\begin{proof}
    Let $q=q(h)$ be the solution to $q = \E_Z \left[\tanh^2(U(q,h))\right]$, where $U(q,h) =h + \eps\sqrt{q}Z$ and $Z \sim \mathcal{N}(0,1)$. We write $U(q,h)$ or $U$ when the context is clear. Recall that
    \begin{align*}
        P_\eps(h) = \E_Z \left[ \log\left(2 \cosh\lr{h + \sqrt{q}\eps Z}\right)\right] + \frac{\eps^2}{4}(1-q)^2 = \E_Z \left[ \log\left(2 \cosh\lr{U(q,h)}\right)\right] + \frac{\eps^2}{4}(1-q)^2. 
    \end{align*}
    We aim to bound $P_\eps'''$ uniformly over $h \geq h_0$.
    We apply Gaussian integration by parts to obtain the first derivative
    \begin{align*}
        P_\eps'(h) &= \E_Z \left[ \tanh(U(q(h),h))\right] + \frac{\eps q'(h)}{2\sqrt{q(h)}} \E_Z \left[ \tanh(U(q(h),h))Z\right] + \frac{\eps^2q'(h)}{2}(q(h)-1)\\
        &=  \E_Z \left[ \tanh(U(q(h),h))\right] + \frac{\eps^2 q'(h)}{2} \E_Z \left[ 1-\tanh^2(U(q(h),h))\right] + \frac{\eps^2q'(h)}{2}(q(h)-1)\\
        &=  \E_Z \left[ \tanh(U(q(h),h))\right] +  \frac{\eps^2 q'(h)}{2} (1-q(h)) + \frac{\eps^2q'(h)}{2}(q(h)-1)\\
        &=  \E_Z \left[ \tanh(U)\right]. 
    \end{align*}
    Analogously, we obtain for the second derivative
    \begin{align*}
        P_\eps''(h) &= \E_Z \left[\lr{ 1-\tanh(U(q(h),h))^2} \lr{1+\frac{\eps q'(h)}{2\sqrt{q(h)}}Z}\right]\\
        &= 1-q(h)  + \frac{\eps q'(h)}{2\sqrt{q(h)}} \E_Z\left[Z\right] -\frac{\eps q'(h)}{2\sqrt{q(h)}} \E_Z\left[\tanh^2(U(q(h),h))Z\right]\\
        &= 1-q(h) -\eps^2 q'(h) \E_Z\left[\tanh(U(q(h),h))\sech^2(U(q(h),h))\right]. 
    \end{align*}
    Consequently, for 
    \begin{align*}
        A(h) \coloneqq \E_Z\left[\tanh(U)\sech^2(U)\right] = \frac{1}{ \eps \sqrt{2\pi q}}\int_0^\infty \tanh(z)\sech^2(z)\lr{e^{-\frac{(z-h)^2}{2\eps^2q}}-e^{-\frac{(z+h)^2}{2\eps^2q}} }\,d z, 
    \end{align*}
    which is non-negative for $h \geq 0$,
    we have
    \begin{align*}
        P_\eps'''(h) = -q'(h) -\eps^2 q''(h)A(h) - \eps^2q'(h)A'(h) = -q'(h) \lr{1+\eps^2 A'(h) + \eps^2 \frac{A(h)}{q'(h)}q''(h)}.
    \end{align*}
    We first upper and lower bound $\eps^2 A'(h) + \eps^2 \frac{A(h)}{q'(h)}q''(h)$. Note that implicit differentiation yields
    \begin{align*}
        q'(h) = 2\E_Z\left[\sech^2(U)\tanh(U(q(h),h))\lr{1+\frac{\eps q'(h)}{2\sqrt{q(h)}}Z}\right] = 2A(h) + \frac{\eps^2}2 q'(h) \E_Z\left[f''(U(q(h),h))\right]
    \end{align*}
    where we define $f(x)=\tanh^2(x)$. Therefore,
    \begin{align}
         q'(h) &= \frac{2A(h)}{1-\frac{\eps^2}2  \E_Z\left[f''(U)\right]}, \label{eq:rewriteq'}\\
         \frac{A(h)}{q'(h)} &= \frac{1-\frac{\eps^2}2  \E_Z\left[f''(U)\right]}{2}.
    \end{align}
    Note that $q'(h)>0$ for $h>0$ as $A(h)>0$ when $h>0$.
    Furthermore, this yields
    \begin{align*}
         q''(h) =\frac{\E_Z\left[f''(U)\right] + \eps^2q'(h)\E_Z\left[f'''(U)\right] + (q'(h))^2\frac{\eps^4}{4} \E_Z\left[f^{(4)}(U)\right]}{\lr{1-\frac{\eps^2}2 \E_Z\left[f''(U)\right]}}.
    \end{align*}
    Moreover, as $\|f''\|_\infty \leq 2$, $q'$ is bounded by
    \begin{align}
        \|q'\|_\infty \leq \frac{2}{1-\eps^2}. \label{eq:boundonq'}
    \end{align}
    We can bound $A'(h)$ by
    \begin{align*}
        \abs{A'(h)}&= \abs{\frac12 \E_Z\left[f''(U) \lr{1+\eps \frac{q'(h)}{2\sqrt{q(h)}}Z}\right]}\\
        &= \abs{\frac12 \E_Z\left[f''(U)\right] +\frac{\eps^2}{4} q'(h) \E\left[f'''(U)\right]} \\
        &\leq \frac{1}{2}2+ 16\frac{\eps^2}{4} \frac{2}{1-\eps^2} \leq 2.
    \end{align*}
    as $\|f'''\|_\infty \leq 16$. Analogously, we have for $q''$
    \begin{align*}
        \abs{\frac{A(h)}{q'(h)}q''(h) } \leq \frac{1}{2} \lr{2 +32 \frac{\eps^2}{1-\eps^2} + 16  \frac{\eps^4}{\lr{1-\eps^2}^2}} < \frac{5}{2}.
    \end{align*}
    Hence, we have
    \begin{align*}
        -q'(h) \lr{1+ 2\eps^2 + \frac{5 \eps^2}{2}} \leq P_\eps'''(h) \leq -q'(h) \lr{1- 2\eps^2 - \frac{5 \eps^2}{2}}.
    \end{align*}
    As $\eps^2 \leq 1/16$ and $q'(h)>0$ for $h >0$, the upper and lower bound are both negative. It remains to bound $q'(h)$. By~\eqref{eq:rewriteq'}, it suffices to bound $A(h)$. By the standard bound $\tanh(x)\sech^2(x) \leq 4e^{-2x} + 16e^{-4x}$, we have 
    \begin{align*}
        A(h) & \leq \E\left[4e^{-2U(q,h)} + 16e^{-4U(q,h)}\right] = 4e^{-2h}\E\left[e^{-2\eps \sqrt{q}Z}\right] +  16e^{-4h}\E\left[e^{-4\eps \sqrt{q}Z}\right] \\
        &=  4e^{-2h + 2 \eps^2 q} +  16e^{-4h + 8 \eps^2 q}
        \leq 4e^{-2h}e^{1/8} +  16e^{-4h }e^{1/2}.
    \end{align*}
    Hence, $q'(h) \leq \frac{2}{1-\eps^2} \lr{4e^{-2h}e^{1/8} +  16e^{-4h }e^{1/2}}$.
    Analogously it holds that $\tanh(x)\sech^2(x) \geq 4e^{-2x} - 16e^{-4x}$ and
    \begin{align*}
        A(h) & \geq \E\left[4e^{-2U(q,h)} - 16e^{-4U(q,h)}\right] = 4e^{-2h}\E\left[e^{-2\eps \sqrt{q}Z}\right] -  16e^{-4h}\E\left[e^{-4\eps \sqrt{q}Z}\right] \\
        &=  4e^{-2h + 2 \eps^2 q} -  16e^{-4h + 8 \eps^2 q}
        \geq 4e^{-2h} -  16e^{1/2}e^{-4h }.
    \end{align*}
 Therefore, $q'(h) \geq \frac{2}{1+\eps^2} \lr{4e^{-2h} -  16e^{1/2}e^{-4h }}$. 
 Combining with $q'(h)> \frac{A(h)}{1+\eps^2} >0$, it holds that $q'(h) \asymp e^{-2h}$ for all $h \geq h_0$ for $h_0>0$ fixed.

It remains to bound the derivatives of $P_\eps$. For $f(x)=\tanh^2(x)$ define
    \[
        G(q,h)\coloneqq\E_Z[f(h+\eps\sqrt q\,Z)],  \qquad (q,h)\in[0,1]\times\R.
    \]
Since $q(h)= G(q(h),h)$ and $P_\eps'(h) = \E\left[\tanh(h + \eps \sqrt{q(h)}Z)\right]$, it is sufficient to bound all mixed derivatives of $G$ and all derivatives of $q$, up to order $r \leq 5$.

For $q>0$, repeated Gaussian integration by parts gives
\begin{align}\label{eq:boundmixedderivatives}
    \partial_h^a\partial_q^bG(q,h) = \left(\frac{\eps^2}{2}\right)^b \E_Z[f^{(a+2b)}(h+\eps\sqrt q\,Z)], \qquad a,b\geq0,\quad a+b\leq5.
\end{align}
    
Since all derivatives of $f$ are bounded, these mixed derivatives are uniformly bounded in $(q,h,\eps)$. By dominated convergence, they extend continuously to $q=0$. 

For $1\leq r \leq 5$, differentiating $q(h)=G(q(h),h)$ yields
\[
    \bigl(1-\partial_qG(q(h),h)\bigr)q^{(r)}(h)=R_r(h),
\]
where $R_1(h)=\partial_hG(q(h),h)$, and $R_r$ is a finite sum of products of mixed derivatives of $G$ of total order at most $r$ and derivatives $q',\ldots,q^{(r-1)}$. 
In particular,
\[
    \abs{R_r(h)} \leq C_r\left(1+\sum_{j=1}^{r-1}|q^{(j)}(h)|\right)^r.
\]

Moreover, by~\eqref{eq:boundmixedderivatives} we have
\begin{align*}
    \abs{\partial_q G(q,h)}\leq\eps^2\leq\frac1{16},
    \qquad
    1-\partial_q G(q,h)\geq\frac{15}{16}, 
\end{align*}
which implies
\[
    \|q^{(r)}\|_\infty < \infty, \quad \forall 1 \leq r \leq 5.
\]
   
Applying the chain rule through order five to the identity $P_\eps'(h)$, proves that
\begin{align*}
        \sup_{0\leq\eps\leq1/4} \max_{1\leq k\leq6}\|P_\eps^{(k)}\|_\infty<\infty.
\end{align*}
\end{proof}

\end{document}